\documentclass[a4paper,11pt]{amsart}
\usepackage[utf8]{inputenc}
\usepackage[T1]{fontenc}
\usepackage{lmodern}
\usepackage[english]{babel}
\usepackage{microtype}
\usepackage{amsmath,amssymb,amsfonts,amsthm}
\usepackage{cases}
\usepackage{mathtools}
\IfFileExists{accents.sty}{\usepackage{accents}}{}
\usepackage{mathrsfs}
\usepackage{aliascnt}
\usepackage{bm}
\IfFileExists{bbm.sty}{\usepackage{bbm}}{}
\usepackage[dvipsnames]{xcolor}
\usepackage{tikz}
\usepackage[bottom]{footmisc}
\usepackage{verbatim}
\usepackage{enumerate}
\usepackage{tikz-cd}
\usepackage{fullpage}
\usepackage[citecolor=blue,colorlinks,linkcolor=red]{hyperref}
\hypersetup{pdftitle={Einstein metrics on the four-sphere from Kerr},
  pdfauthor={Mingyang Li and Song Sun}}

\makeatletter
\g@addto@macro\@floatboxreset\centering
\makeatother

\makeatletter
\def\newaliasedtheorem#1[#2]#3{
  \newaliascnt{#1@alt}{#2}
  \newtheorem{#1}[#1@alt]{#3}
  \expandafter\newcommand\csname #1@altname\endcsname{#3}
}
\makeatother

\newtheorem{theorem}{Theorem}[section]
\newtheorem{lemma}[theorem]{Lemma}
\newtheorem{corollary}[theorem]{Corollary}
\newtheorem{proposition}[theorem]{Proposition}

\theoremstyle{definition}

\newtheorem{remark}[theorem]{Remark}

\numberwithin{equation}{section}
\numberwithin{figure}{section}

\newcommand{\C}{\mathbb{C}}

\newcommand{\R}{\mathbb{R}}

\DeclareMathOperator{\diam}{diam}

\DeclareMathOperator{\Id}{Id}

\DeclareMathOperator{\Sc}{Scal}

\DeclareMathOperator{\Ric}{Ric}

\DeclareMathOperator{\diag}{diag}

\DeclareMathOperator{\tr}{tr}

\DeclareMathOperator{\Vol}{Vol}

\DeclareMathOperator{\AF}{AF}
\DeclareMathOperator{\AFa}{AF_\beta}

\usetikzlibrary{decorations.pathreplacing,arrows.meta}

\newcommand{\Z}{\mathbb{Z}}
\newcommand{\eps}{\epsilon}

\newcommand{\secmark}[1]{\par\medskip\noindent\textbf{#1.}\enspace\ignorespaces}

\title{Einstein metrics on the four-sphere from Kerr}

\author[Mingyang Li]{Mingyang Li\textsuperscript{*}}
\thanks{\setlength{\parindent}{\footnotemargin}%
\makebox[1em][l]{\textsuperscript{*}}%
Simons Center for Geometry and Physics, Stony Brook University;
\href{mailto:mingyang.li@scgp.stonybrook.edu}
{\nolinkurl{mingyang.li@scgp.stonybrook.edu}}}

\author[Song Sun]{Song Sun\textsuperscript{\dag}}
\thanks{\makebox[1em][l]{\textsuperscript{\dag}}%
Institute for Advanced Study in Mathematics, Zhejiang University;
\href{mailto:songsun@zju.edu.cn}
{\nolinkurl{songsun@zju.edu.cn}}}

\begin{document}
\begin{abstract}
We construct positive Einstein metrics on the standard smooth four-sphere  collapsing to intervals of any prescribed length at most  $\frac43\arctan\sqrt{\frac35}$ and bubbling off Kerr. In particular, such metrics can have arbitrarily small diameter, and the moduli space of positive Einstein metrics on the four-sphere has infinitely many connected components.
\end{abstract}
\maketitle

\section{Introduction}\label{sec:introduction}

In this note we demonstrate a new phenomenon about Einstein metrics in four dimensions. Throughout this paper, by a \emph{positive Einstein metric} we mean a Riemannian metric $g$ with $\Ric_g=3g$. We denote
    $$T_*=\frac23\arctan\sqrt{\frac35}.$$

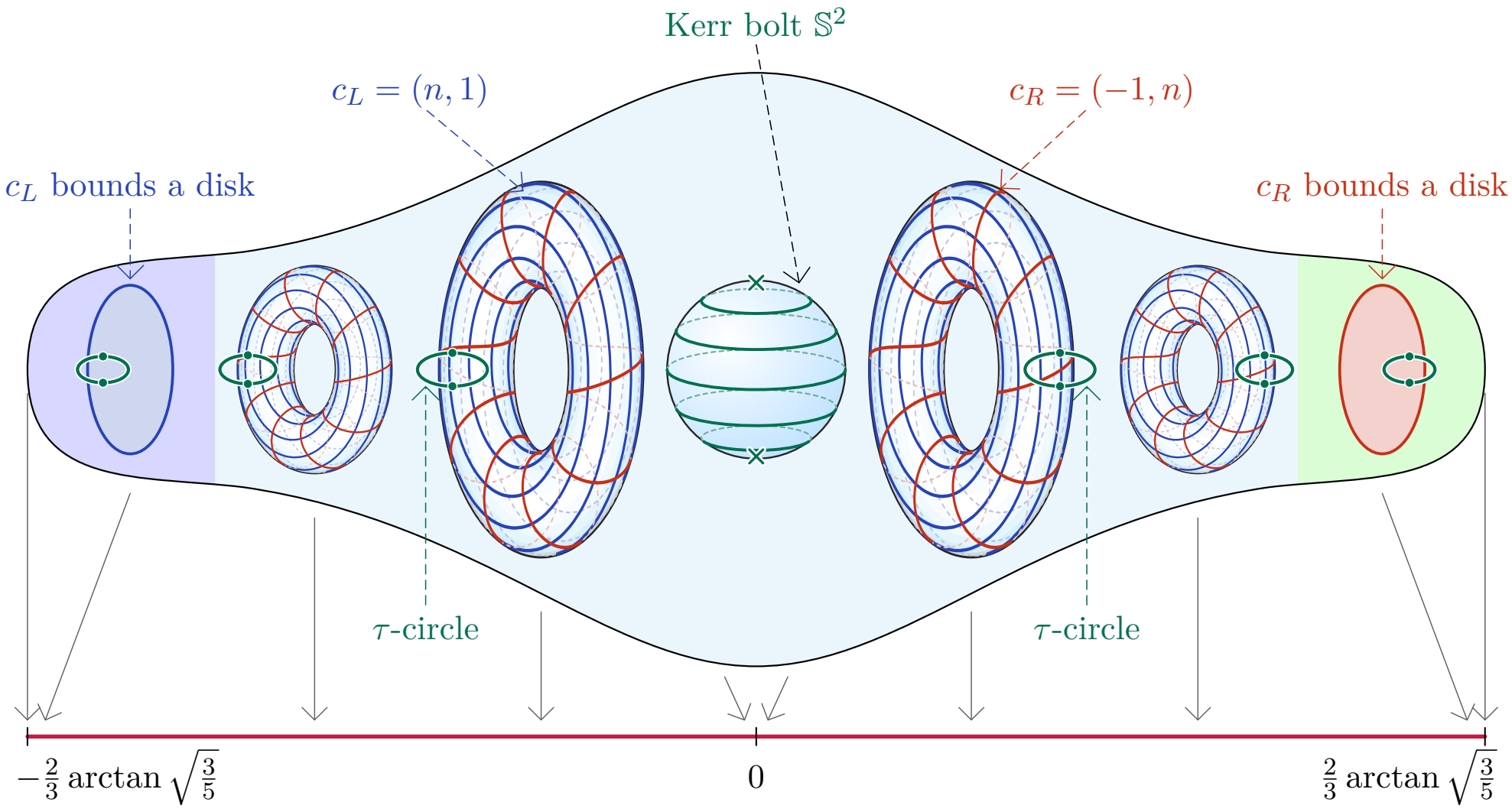
\begin{figure}[!b]
\centering
\definecolor{leftCurve}{RGB}{38,68,183}
\definecolor{rightCurve}{RGB}{200,48,23}
\definecolor{tauCircle}{RGB}{0,112,79}
\definecolor{interval}{RGB}{191,28,64}
\definecolor{middle}{RGB}{235,246,252}
\definecolor{leftEnd}{RGB}{215,215,255}
\definecolor{rightEnd}{RGB}{218,253,214}
\newsavebox{\torusdrawing}
\sbox{\torusdrawing}{\begin{tikzpicture}[line cap=round,line join=round]
    \path[use as bounding box] (-1.09,-1.41) rectangle (1.09,1.41);
    \foreach \width/\shade in {.803/black!85,.77/cyan!14!black!18,.715/cyan!14,
                               .62/cyan!9,.49/cyan!5,.34/cyan!2,.16/white}
      \draw[\shade,line width=\width cm] (0,0) ellipse (.68 and 1);
    \newcommand{\drawslope}[4]{\def\projectedX{.68*(1+.385*cos(#3))*cos(#2)-.28229*sin(#3)}\def\projectedY{(1+.385*cos(#3))*sin(#2)}\draw[#1!32,line width=.40pt,dash pattern=on .95pt off 1.2pt]
        plot[smooth,variable=\ang,domain=0:360,samples=451] ({\projectedX},{\projectedY});
      \foreach \first/\last/\countpoints in {#4}
        \draw[#1,line width=.7pt]
          plot[smooth,variable=\ang,domain=\first:\last,samples=\countpoints] ({\projectedX},{\projectedY});
    }
    \drawslope{leftCurve}{10*\ang}{\ang}{
      24.5/140.088/146,149.722/171.771/29,189.935/204.5/20,
      320.088/329.722/14,351.771/369.935/24}
    \drawslope{rightCurve}{-\ang}{10*\ang}{
      31.748/50.559/25,69.973/90/27,110.027/129.441/26,148.252/166.637/24,
      184.706/202.489/24,219.957/237.04/23,253.685/270/22,286.315/302.96/22,
      320.043/337.511/23,355.294/373.363/24}
  \end{tikzpicture}}
\resizebox{.82\linewidth}{!}{\begin{tikzpicture}[line join=round,line cap=round,
  every node/.style={inner sep=1pt},
  pointer/.style={densely dashed,line width=.38pt,-{Straight Barb[length=1.55mm]}},
  projection/.style={black!62,line width=.36pt,-{Straight Barb[length=1.45mm]}}]
  \def\outline{(0,3.38)
    .. controls (1.70,3.38) and (3.10,1.74) .. (5.84,1.34)
    .. controls (7.00,1.20) and (8.30,1.37) .. (8.30,0)
    .. controls (8.30,-1.37) and (7.00,-1.20) .. (5.84,-1.34)
    .. controls (3.10,-1.74) and (1.70,-3.38) .. (0,-3.38)
    .. controls (-1.70,-3.38) and (-3.10,-1.74) .. (-5.84,-1.34)
    .. controls (-7.00,-1.20) and (-8.30,-1.37) .. (-8.30,0)
    .. controls (-8.30,1.37) and (-7.00,1.20) .. (-5.84,1.34)
    .. controls (-3.10,1.74) and (-1.70,3.38) .. (0,3.38) -- cycle}
  \begin{scope}
    \clip \outline;
    \fill[middle] (-8.4,-3.5) rectangle (8.4,3.5);
    \fill[leftEnd] (-8.4,-1.5) rectangle (-6.17,1.5);
    \fill[rightEnd] (6.17,-1.5) rectangle (8.4,1.5);
  \end{scope}
  \draw[line width=.55pt] \outline;
  \foreach \side in {-1,1}{
    \node[inner sep=0pt] at (2.45*\side,0)
      {\resizebox{2.37cm}{4.33cm}{\usebox{\torusdrawing}}};
    \node[inner sep=0pt] at (5.03*\side,0)
      {\resizebox{1.79cm}{2.40cm}{\usebox{\torusdrawing}}};
  }
  \begin{scope}[rotate=90]
    \def\boltRadius{1.015}
    \begin{scope}
      \clip (0,0) circle (\boltRadius);
      \shade[inner color=white,outer color=cyan!55!blue!25] (.35,.31) circle (1.50);
    \end{scope}
    \draw[black!85,line width=.59pt] (0,0) circle (\boltRadius);
    \foreach \lat in {-52,-26,0,26,52}{
      \pgfmathsetmacro{\offset}{\boltRadius*sin(\lat)*cos(13)}
      \pgfmathsetmacro{\height}{\boltRadius*cos(\lat)}
      \pgfmathsetmacro{\width}{\height*sin(13)}
      \pgfmathsetmacro{\rim}{acos(-tan(\lat)*tan(13))}
      \begin{scope}[shift={(\offset,0)}]
        \draw[tauCircle!57,line width=.53pt,dash pattern=on 1.4pt off 1.25pt]
          (0,0) ellipse [x radius=\width cm,y radius=\height cm];
        \draw[tauCircle,line width=.96pt]
          ({-\width*cos(\rim)},{\height*sin(\rim)})
          arc[start angle={180-\rim},end angle={180+\rim},x radius=\width cm,y radius=\height cm];
      \end{scope}
    }
    \foreach \side in {-1,1}{
      \begin{scope}[shift={({\side*\boltRadius*cos(13)},0)}]
        \draw[tauCircle,line width=.82pt,preaction={draw=white,line width=2.05pt}]
          (-.078,-.078)--(.078,.078) (-.078,.078)--(.078,-.078);
      \end{scope}
    }
  \end{scope}
  \node[text=tauCircle] at (0,3.96) {Kerr bolt $\mathbb S^2$};
  \draw[pointer] (0,3.70)--(.49,.98);
  \node[leftCurve] at (-3.94,3.17) {$c_L=(n,1)$};
  \node[rightCurve] at (3.94,3.17) {$c_R=(-1,n)$};
  \draw[leftCurve,pointer] (-3.75,2.95)--(-2.65,2.03);
  \draw[rightCurve,pointer] (3.75,2.95)--(2.78,2.06);
  \foreach \side/\tone/\index in {-1/leftCurve/L,1/rightCurve/R}{
    \begin{scope}[shift={(\side*7.13,0)}]
      \filldraw[draw=\tone,fill=\tone!22,line width=.93pt]
        (0,0) ellipse (.485 and .96);
      \node[text=\tone] at (0,2.08) {$c_{\index}$ bounds a disk};
      \draw[pointer,\tone] (0,1.83)--(0,1.025);
    \end{scope}
  }
  \foreach \side in {-1,1}{
    \begin{scope}[xscale=\side]
      \foreach \pos/\rx/\ry in {3.46/.398/.19,5.79/.318/.163,7.44/.29/.15}{
        \draw[tauCircle,line width=1.04pt,preaction={draw=white,line width=2pt}]
          (\pos,0) ellipse [x radius=\rx cm,y radius=\ry cm];
        \foreach \height in {-\ry,\ry}
          \filldraw[draw=white,line width=.4pt,fill=tauCircle]
            (\pos,\height) circle (.053);
      }
      \node[text=tauCircle] at (3.765,-2.94) {$\tau$-circle};
      \draw[pointer,tauCircle] (3.765,-2.68)--(3.765,-.185);
    \end{scope}
  }
  \foreach \side in {-1,1}{
    \draw[projection] (\side*8.30,-.27)--(\side*8.30,-4.00);
    \draw[projection] (\side*7.13,-1.41)--(\side*8.10,-4.00);
    \draw[projection] (\side*5.03,-1.69)--(\side*5.03,-4.00);
    \draw[projection] (\side*2.45,-2.76)--(\side*2.45,-4.00);
    \draw[projection] (\side*.36,-3.50)--(\side*.13,-4.00);
  }
  \draw[line width=1.3pt,interval] (-8.3,-4.18)--(8.3,-4.18);
  \foreach \x in {-8.3,0,8.3}
    \draw[line width=.52pt] (\x,-4.08)--(\x,-4.28);
  \node[anchor=base west,text depth=0pt] at (-8.48,-4.76) {$-\frac23\arctan\sqrt{\frac35}$};
  \node[anchor=base] at (0,-4.76) {$0$};
  \node[anchor=base east,text depth=0pt] at (8.48,-4.76) {$\frac23\arctan\sqrt{\frac35}$};
\end{tikzpicture}}
\caption{Collapsing behavior when $T=T_*$.}\label{fig:collapse}
\end{figure}

\begin{theorem}\label{thm:main}
For any $T\in(0,T_*]$, there exists a sequence of positive Einstein metrics $g_n$ on the standard four-sphere $\mathbb S^4$ with the following properties (see Figure \ref{fig:collapse} for $T=T_*$)
\begin{itemize}
\item Each $g_n$ is invariant under the circle action on $\mathbb S^4\subset\C^2\oplus\R$ given by  
    $$\lambda\cdot(z_1,z_2,x)=(\lambda z_1,\lambda^2z_2,x).$$

\item We have
$$\left(\mathbb S^4,g_n,\frac{dV_{g_n}}{\Vol_{g_n}(\mathbb S^4)}\right)
\xrightarrow[n\to\infty]{\mathrm{mGH}}
\left([-T,T],du^2,
\frac{3\sin\big(3(T-|u|)\big)}{2(1-\cos(3T))}\,du\right).$$

\item Outside any fixed neighborhood of $u=0$, the collapsing is with  bounded curvature.

\item Up to scaling, the only non-flat four-dimensional rescaled limit is a Kerr metric on $\mathbb S^2\times\R^2$ of Asymptotic Type $\AF_{1/2}$ in the sense of \cite{LiSun2025}.
\end{itemize}
\end{theorem}

\

 By \cite[Corollary 12.52]{Bes} we immediately get the following corollary, which is related to a folklore question (see \cite[Question 12.62]{Bes}, \cite[Problem 4, p. 268]{Yau}, \cite[p. 466]{Yau2} and \cite[\S 8]{LeB}).

\begin{corollary}
	The moduli space of  positive Einstein metrics on $\mathbb S^4$ has infinitely many connected components.
\end{corollary}

\begin{remark}
It is interesting to compare this  with the rigidity phenomena for Einstein four-manifolds with nonpositive Einstein constant.
Every Einstein metric on $K3$ is hyperk\"ahler \cite{Hit}, and every Einstein metric on $\mathbb T^4$ is flat.
In both cases the moduli space of Einstein metrics is connected (see \cite[Theorems 2.1-2.2]{LeB}). Moreover, on a closed real hyperbolic four-manifold \cite{BCG} or complex hyperbolic four-manifold \cite{LeB95}, the standard metric is the unique Einstein metric up to scaling and diffeomorphism. On the other hand,  it is known that a positive Einstein metric on $\mathbb S^4$ must be round if it is toric \cite{LSb,BL} or has nonnegative sectional curvature \cite{OAI}. 
\end{remark}

Another immediate consequence is 

\begin{corollary}\label{cor:small-diameter}
    There are positive Einstein metrics on $\mathbb S^4$  with arbitrarily small diameter.
\end{corollary}

\begin{remark}
    Motivated by the AdS/CFT correspondence, it was conjectured in \cite[Conjecture 1]{CJVXY} that for closed Einstein $d$-manifolds with Einstein constant $d-1$, the diameter admits a positive lower bound and the first positive eigenvalue of the Laplacian admits an upper bound, both depending only on $d$. In dimension four, a lower bound for the diameter on $\mathbb S^4$ in terms of the ADM mass of the conformal blow-up was obtained in \cite[Theorem 1.10]{GM}, and a uniform lower bound in the toric case was proved in \cite[Proposition 3.6]{LSb}. Recently, counterexamples to the conjecture in dimension seven were announced in \cite{AAB}. The above corollary gives counterexamples in dimension four, even on the standard $\mathbb S^4$.
\end{remark}

The collapsing behavior above is similar to the case of Calabi-Yau metrics for small complex structure degenerations (see \cite{SZ, HSVZ}).
Notice that a crucial ingredient in \cite{HSVZ} is the construction of an incomplete hyperk\"ahler neck region using the Gibbons--Hawking ansatz. In our case, the neck region is only approximately Einstein, which is analogous to the construction using Green currents in \cite{SZ}.	

\

The proof of Theorem~\ref{thm:main} consists of two gluing constructions In both constructions our idea is to glue a (rescaled) Kerr space to two incomplete positive Einstein manifolds through a collapsing neck.
The difference lies in the conformal structure of the two-torus in the neck.
In the first construction we take a square torus, and the matching condition determines the length of the limiting interval to be $2T_*$. In the second construction we allow the conformal structure of the torus to degenerate.
This leads to an intermediate region modeled on a Ricci-flat \emph{Kasner} metric, which allows us to prescribe the length of
   the limiting interval.

We will first present in detail the simpler construction for $T=T_*$ in Section \ref{sec:T=T*}, which already contains most of the main ideas of the proof.
In Section~\ref{sec:small-diameter} we discuss the more complicated case $0<T<T_*$, focusing on the additional analytic difficulties arising from the degeneration of the two-torus.

\

\textbf{Acknowledgements.} We thank Ruobing Zhang for many previous discussions on related topics. 
 
\

\textbf{AI Usage Statement.}
The main result arose unexpectedly from our failed  AI experiment to prove compactness of the moduli space of Einstein metrics in certain settings. The authors had long wondered whether Kerr metrics could arise as bubbles of compact Einstein manifolds, but had never imagined that this could happen on the four-sphere. The key discovery was made by AI: it first obtained some positive compactness statements, modulo a few cases which it can not rule out, then it switched to the gluing construction presented in this paper. The technical steps were then overcome by AI, and the possible extensions were suggested by AI in response to our questions.  The proof was subsequently restructured in a more geometric way by us.

In the Pre-AI era, the understanding of Einstein metrics in dimension four was quite limited. Much of the research had focused on the algebraically special case, in which $W^+$ or $W^-$ has generically repeated eigenvalues, owing in part to its close connection with complex geometry. The algebraically general case seemed considerably more elusive. For instance, even the construction of algebraically general asymptotically flat gravitational instantons in \cite{LiSun2025} was the culmination of a long term effort by the authors. The advent of AI has  changed our sense of what is within reach and opened up a vast new landscape for exploration.

\section{The case \texorpdfstring{$T=T_*$}{T = T*}}\label{sec:T=T*}
We begin by describing the main building blocks for the gluing construction to prove Theorem \ref{thm:main} when $T=T_*$.
\subsection{The three building blocks.}
\label{subsec:building blocks for first construction}

\

\secmark{(1). The Kerr space} We will use a particular Kerr metric $g_*$, which  is a complete Ricci-flat metric on $\mathbb S^2\times\R^2$ of Asymptotic Type $\AF_{1/2}$ up to scaling, in the sense of \cite{LiSun2025}.
In coordinates $(t,z,\tau)\in\R\times\C\times\R$, its end is asymptotic to the flat quotient given by
$$
 (t,z,\tau)\longmapsto(t,-z,\tau+L),
$$
where $L=2\pi(2+\sqrt3)$. More explicitly, this Kerr metric $g_*$ is given by taking $m=1$ and $a=1/\sqrt3$ in \cite[Example 3.20]{LiSun2025}. Write $\varphi=\arg z$ and define
$$
R_\pm=\sqrt{|z|^2+(t\pm 2/\sqrt3)^2},\qquad \xi=1+\frac{R_++R_-}{2},\qquad \mu=\frac{t}{\xi-1},\qquad \Sigma=\xi^2-\tfrac{1}{3}\mu^2,
$$
then this Kerr metric is
\begin{equation}\label{eqn:g_*}
    g_*=\frac{\Sigma}{R_+R_-}\big(dt^2+(d|z|)^2\big)+d\tau^2 +(\xi^2-\tfrac{1}{3})(1-\mu^2)d\varphi^2 -\frac{2\xi}{\Sigma}\big(d\tau+\tfrac{1}{\sqrt3}(1-\mu^2)d\varphi\big)^2.
\end{equation}
Translations in the $\tau$ direction have period $2L$, and the corresponding circle action preserves the bolt $\mathbb S^2\times\{0\}=\{|z|=0,\ |t|\le 2/\sqrt3\}$ and fixes precisely its two poles at $t=\pm 2/\sqrt3$. The metric $g_*$ is invariant under the $\mathbb T^2$-action given by $\partial_\tau$ and $\partial_\varphi$, where an integral lattice is given by   
$$\partial_{\varphi},\qquad \tfrac{L}{2\pi}\partial_\tau+\tfrac{1}{2}\partial_\varphi.$$
Under \eqref{eqn:g_*}, the coordinates $(|z|,t)$ are the \emph{Weyl-Papapetrou coordinates} on the quotient by the $\mathbb T^2$-action, where $t$ is normalized to vanish at the midpoint of the finite rod corresponding to the bolt (see \cite[Example 3.20]{LiSun2025}).
Writing $R^2=t^2+|z|^2,$ we have
$$
 g_*=g_0+\frac{2}{R}Q+O_\infty(R^{-2}),
$$
where
\begin{equation}\label{eqn:g_0 and Q}
    g_0=dt^2+|dz|^2+d\tau^2, \qquad  Q=dt^2+|dz|^2-d\tau^2.
\end{equation}
Here $O_\infty(R^p)$ denotes a term whose derivatives of order $j$ are in $O(R^{p-j})$ for all $j$. We denote 
\begin{equation}\ell=\frac{\alpha\eps^2}{4\pi},
\end{equation}
where $\epsilon, \alpha>0$ will be determined below (see  \eqref{eqn:periods} and \eqref{eqn:parameters}). We will rescale the Kerr metric to $\ell^2g_*$ and multiply the coordinates $(t,z,\tau)$ by $\ell$. We continue to denote the rescaled coordinates by $(t,z,\tau)$, so the new radius is $r=\sqrt{t^2+|z|^2}=\ell R$ and the new $\tau$-period is $2L\ell$.

\secmark{(2). The neck}
We denote $X_\eps:=\R\times(\R^2/\eps\Z^2)$. On $X_\eps\times(\R/2L\ell\Z)$ we use the same notation $(t,z,\tau)$ for the coordinates as on the rescaled Kerr end, with $t\in\R$, $z\in\R^2\simeq\C$ modulo $\eps\Z^2$, and $\tau\in\R$  modulo $2L\ell$. The flat metric $g_0$ and the symmetric two-tensor $Q$ defined in \eqref{eqn:g_0 and Q} descend to this product. We denote by $r$ the distance to the origin in $X_\eps$. For $r<\eps/2$, we take the unique lift of $z$ with $|z|<\eps/2$, so that $r^2=t^2+|z|^2$. Let $U$ be the Green function on $X_\eps$ with a pole at the origin and singularity $2\ell/r$. We normalize $U$ by imposing that $U+\alpha|t|\to 0$ as $|t|\to\infty$. This is the unique solution on $X_\eps$ of
$$\Delta U=-8\pi\ell\delta_0,\qquad U+\alpha|t|\to 0\quad\text{as }|t|\to\infty,$$
where $\Delta:=\operatorname{div}\nabla$ and $\delta_0$ is the Dirac mass at the origin.  Then the average of $U$ over the torus $\R^2/\eps\Z^2$ is the piecewise linear function $-\alpha|t|$, and all other Fourier modes of $U$ decay exponentially in $|t|/\eps$.

Let $(e_L,e_R)$ be an orthonormal basis of the $z$-plane, which we will make a particular choice below. Writing $z=z_1+iz_2$, we denote by $e\cdot dz$ the one-form $e_1dz_1+e_2dz_2$ for $e=(e_1,e_2)\in\R^2$. Since these one-forms are invariant under translations, they descend to $X_\eps\times(\R/2L\ell\Z)$. We define the symmetric two-tensors
$$P_L:=(e_L\cdot dz)^2,\qquad P_R:=(e_R\cdot dz)^2.$$
On the region
$$\widetilde{\mathcal N}_\eps=\{(t,z,\tau)\in X_\eps\times(\R/2L\ell\Z): r\ge\eps^{3/2},\ |t|\le 2\eps^{1/2}\}$$
we define the metric $$g_{\mathcal N}:=g_0+UQ+2\alpha t(P_L-P_R).$$
It is positive definite for $\eps>0$ sufficiently small. We define the neck $\mathcal N_\eps$ to be the quotient of $(\widetilde{\mathcal N}_\eps,g_{\mathcal N})$ by the involution $(t,z,\tau)\mapsto(t,-z,\tau+L\ell)$. This quotient is needed in order to match the Kerr asymptotic.

\secmark{(3). The two ends}
For $T\in(0,\pi/3)$ to be determined below, we consider the product $D_T^2\times\R^2$, where $D_T^2$ is the closed disk in $\R^2$ of radius $T$. In polar coordinates $(s,\theta)$ on $D_T^2$ and the standard coordinates $(y,\tau)$ on $\R^2$, we look for a positive Einstein metric of the form
$$g=ds^2+a(s)^2d\theta^2+b(s)^2(dy^2+d\tau^2).
$$
These metrics are locally Kottler metrics in the sense of \cite[Remark~18.11]{Der}. To ensure that $g$ is smooth at $s=0$, we need $a$ and $b$ to extend smoothly as odd and even functions, respectively, with $a'(0)=1$ and $b(0)>0$. The Einstein equation becomes an ODE in $s$. Solving it under the normalization $b(T)=1$, we obtain
\begin{equation}\label{eqn:a and b}
    a(s)=\frac{2\sin(3s/2)}{3(\cos(3s/2))^{1/3}},\qquad b(s)=\left(\frac{\cos(3s/2)}{\cos(3T/2)}\right)^{2/3}.
\end{equation}
We denote $$B=2\pi a(T).$$
For any integer $n\ge 0$, we take the quotient $\mathcal E_n$ of $D_T^2\times\R^2$ by the group generated by
\begin{align}
&(s,\theta,y,\tau)\longmapsto
\left(s,\theta-\frac{2\pi n}{n^2+1},y+\frac{B}{n^2+1},\tau\right),\label{eqn:first identification}\\
&(s,\theta,y,\tau)\longmapsto
(s,-\theta,-y,\tau+L\ell).\label{eqn:second identification}
\end{align}
The boundary of $\mathcal E_n$ has a double cover which is isometric to the product of a square flat torus of side $B/\sqrt{n^2+1}$ and a circle of length $2L\ell$. We call the image in $\partial \mathcal E_n$ of the $\theta$-circle at $s=T$ with $y$ and $\tau$ fixed a \emph{meridian}. Each meridian bounds an embedded disk in $\mathcal E_n$ and has fixed length $B$, even though the diameter of the square torus tends to zero as $n\to\infty$.

In the above quotient, \eqref{eqn:first identification} is chosen so that the torus collapses, and \eqref{eqn:second identification} is chosen to be compatible with the quotient on the neck.

\subsection{The gluing construction} 
\label{subsec:gluing construction for first construction}

We first describe how to glue the three building blocks to obtain a smooth four-manifold $M_n$. We then compare the metrics on the overlap regions and construct an approximate Einstein metric $\bar g_n$ on $M_n$.

We take two copies of $\mathcal E_n$, referred to as the left and right ends, and set
\begin{equation}\label{eqn:periods}
\eps=\frac{B}{\sqrt{n^2+1}},\qquad
e_L=\frac{(n,1)}{\sqrt{n^2+1}},\qquad
e_R=\frac{(-1,n)}{\sqrt{n^2+1}}.
\end{equation}
For $n$ sufficiently large, we truncate each copy of $\mathcal E_n$ at $s=T-\eps^{1/2}+\frac{\alpha}{4}\eps$ and identify the region
$$
T-2\eps^{1/2}+\alpha\eps\le s\le T-\eps^{1/2}+\frac{\alpha}{4}\eps
$$
in the left and right ends with the regions $-2\eps^{1/2}\le t\le-\eps^{1/2}$ and $\eps^{1/2}\le t\le 2\eps^{1/2}$ in $\mathcal N_\eps$, respectively. On the universal covers of these overlap regions we use coordinates $(s,x,y,\tau)$ on the ends, where $x=a(T)\theta$, and $(t,z,\tau)$ on the neck. The identifications are given by
\begin{equation}\label{eqn:identification neck and ends}
    s=T-|t|+\frac{\alpha}{4}t^2,\qquad z=\begin{cases}
xe_L+ye_R &\text{on the left},\\
xe_R-ye_L &\text{on the right},
\end{cases}
\end{equation}
while keeping $\tau$ fixed. We then check the identifications descend to the ends $\mathcal E_n$ and neck $\mathcal N_\epsilon$. Going once around a meridian corresponds, on the universal cover of the overlap region, to increasing $x$ by $B$ while keeping $y$ and $\tau$ fixed. Thus the two meridians correspond to translations by $Be_L=\eps c_L$ and $Be_R=\eps c_R$, where $c_L=(n,1)$ and $c_R=(-1,n)$. Under both gluing maps, the first generator defining $\mathcal E_n$ corresponds to translation by $-\eps(1,0)$ on the left of the neck and $-\eps(0,1)$ on the right of the neck. On each side the two translation vectors form a basis of $\eps\Z^2$ in the definition of the neck. The second generator defining $\mathcal E_n$ acts in the neck coordinates by $(t,z,\tau)\mapsto(t,-z,\tau+L\ell)$. Hence these identifications descend to diffeomorphisms of the overlap regions.

We next truncate the Kerr space rescaled by $\ell$ at $r=2\eps^{3/2}$ and identify the region
\begin{equation}\label{eqn:Kerr identification region}
    \eps^{3/2}\le r\le 2\eps^{3/2}
\end{equation}
on the rescaled Kerr end with the corresponding region in $\mathcal N_\eps$. Since $\ell\ll\eps^{3/2}\ll\eps$, the region \eqref{eqn:Kerr identification region} lies far out in the original Kerr space, and on the neck we may take the unique lift of $z$ with $|z|<\eps/2$. On the universal covers of these overlap regions we use the coordinates $(t,z,\tau)$ on both sides and identify them by the identity map. Since the deck transformation groups on both sides are generated by
$$
(t,z,\tau)\longmapsto(t,-z,\tau+L\ell),
$$
this identification descends to a diffeomorphism of the overlap regions. This completes the construction of the smooth four-manifold $M_n$.

\secmark{Gluing the ends to the neck}
We then compare the metrics on the ends and the metric on the neck. The two overlap regions are given by $\eps^{1/2}\le |t|\le 2\eps^{1/2}$. On this set the Green function $U$ differs from the piecewise linear function $-\alpha|t|$ by an exponentially small term. We shall determine the parameters $T$ and $\alpha$ by requiring that the metrics agree to first order in $t$.

We define  $s:=T-|t|+\frac{\alpha}{4}t^2$ as in \eqref{eqn:identification neck and ends}, then $$ds^2=(1-\alpha|t|+O(t^2))dt^2.$$
It suffices to consider the left end. Since $z=a(T)\theta e_L+ye_R$ on the left, we have $P_L=a(T)^2d\theta^2$ and $P_R=dy^2$. For fixed $s$, the metric on the left end is given by 
$$ \frac{a(s)^2}{a(T)^2}P_L+b(s)^2(P_R+d\tau^2). $$
For fixed $t<0$,  the neck metric is approximated by
$$ (1+3\alpha t)P_L+(1-\alpha t)(P_R+d\tau^2),$$
where we replaced $U$ by $\alpha t$. Since $s=T+t+O(t^2)$, for the coefficients of $t$ to match we need
\begin{equation}\label{eqn:matching ends}
    \frac{a'(T)}{a(T)}=\frac{3\alpha}{2},\qquad
\frac{b'(T)}{b(T)}=-\frac{\alpha}{2}.
\end{equation}
Using the explicit formulas for $a$ and $b$, we obtain
\begin{equation}\label{eqn:parameters}
T=T_*=\frac23\arctan\sqrt{\frac35},\qquad
\alpha=2\sqrt{\frac35}.
\end{equation}
Under this choice of $T$ and $\alpha$, it follows that the two metrics differ by $O(\eps)$ in the gluing region.

\secmark{Gluing in Kerr}
Here we compare the Kerr metric and the metric on the neck. 
By the expansion of $g_*$ at infinity and the estimates $U=2\ell/r+O(\eps)$ and $|t|\le r$, we have
$$\ell^2g_*=g_0+\frac{2\ell}{r}Q+O_\infty(\ell^2/r^2),$$ 
and 
$$g_{\mathcal N}=g_0+\frac{2\ell}{r}Q+O(\eps).$$
Since $\ell^2/r^2=O(\eps)$, the two metrics again differ by $O(\eps)$.

\

Fix a smooth cutoff function $\chi:\R\to[0,1]$ such that $\chi=0$ on $(-\infty,1]$ and $\chi=1$ on $[2,\infty)$. We denote by $g_{\mathcal E}$ the metric on each end $\mathcal E_n$ and use the same notation for its lifts to covering spaces. On the two overlap regions with the ends we set
$$\bar g_n=g_{\mathcal N}+\chi(|t|/\eps^{1/2})(g_{\mathcal E}-g_{\mathcal N}),$$
and on the overlap region with Kerr we set
$$\bar g_n=\ell^2g_*+\chi(r/\eps^{3/2})(g_{\mathcal N}-\ell^2g_*).$$
Elsewhere we keep the original metrics on the respective building blocks. This defines a smooth approximate Einstein metric $\bar g_n$ on $M_n$. The metric   $\bar g_n$ is invariant under translations in $\tau$ and the map
$$J(t,z,\tau)=(-t,iz,\tau).$$
To see this, since $ie_L=e_R$ and $ie_R=-e_L$, the map $J$ interchanges the two ends and preserves the neck metric. One can see that it also extends to an isometry of Kerr.
These symmetries are then preserved due to our choice of the cutoff function. We denote by $G$ the compact group generated by the $\tau$-circle and $J$.

\subsection{Topology of $M_n$}
\label{subsec:topology of M_n}

In suitable product coordinates on the truncated Kerr space $\mathbb S^2\times D^2$, which is contained in $M_n$ as a subdomain, the circle action given by $\partial_\tau$ takes the form
\begin{equation}\label{eqn:tau action on Kerr}
    \lambda\cdot((v,x),w)=((\lambda v,x),\lambda^2w),
\end{equation}
where $\lambda\in S^1\subset\mathbb C$,
$(v,x)\in\mathbb S^2\subset\mathbb C\oplus\mathbb R$
and $w\in D^2\subset\mathbb C$.

\begin{proposition}\label{prop:topology}
For even $n$, the manifold $M_n$ with the $\tau$-circle action is equivariantly diffeomorphic to $\mathbb S^4\subset\C^2\oplus\R$ with the linear circle action
$$\lambda\cdot(z_1,z_2,x)=(\lambda z_1,\lambda^2 z_2,x).$$
\end{proposition}

\begin{proof}
We first compute the fundamental group of $M_n$. Unwrapping $z$ and $\tau$ on the neck, we obtain the product of $\R$ with a slab in $\R^3$ with disjoint open balls removed. This space is simply-connected. The deck transformation group is generated by the two lattice translations in $z$ and $\gamma\cdot(t,z,\tau)=(t,-z,\tau+L\ell)$, which conjugates each translation to its inverse. Gluing in the two ends kills the meridians $c_L,c_R$, while gluing in Kerr kills $\gamma$. By van Kampen's theorem,
$$\pi_1(M_n)=\Z^2/\langle c_L,c_R,2\Z^2\rangle.$$
This group is trivial since $n$ is even.  The $\tau$-circle action has exactly two fixed points, so $\chi(M_n)=2$. 

We now claim that the fixed point set of $-1\in S^1$ is a smooth two-sphere. The element $-1$ acts by translation by $L\ell$ in the $\tau$ direction, which is equivalent to $z\mapsto-z$ on the neck and $(\theta,y)\mapsto(-\theta,-y)$ on each end. On the neck its fixed points satisfy $2z=0$ modulo $\eps\Z^2$, so their images in the orbit space before excision form four arcs indexed by
$$z=\frac{\eps}{2}(i,j),\qquad i,j\in\{0,1\}.$$
The excision cuts the arc indexed by $(0,0)$ into two subarcs, which we denote $(0,0)_-$ and $(0,0)_+$.

For fixed $\tau$ modulo $L\ell$, the corresponding slice of each end is a solid torus with product coordinates
$$\left(se^{i(\theta+2\pi ny/B)},e^{2\pi i(n^2+1)y/B}\right)\in D_{T_*}^2\times S^1.$$
These coordinates are invariant under \eqref{eqn:first identification}. By \eqref{eqn:second identification}, the element $-1$ acts by complex conjugation on both factors and fixes two diameters of meridian disks. The endpoints of each diameter have the same $y$ and differ by $\pi$ in $\theta$, hence by $B/2$ in $x$. By \eqref{eqn:identification neck and ends}, their $z$ coordinates differ by $\frac{\eps}{2}(n,1)$ on the left and $\frac{\eps}{2}(-1,n)$ on the right. Since $n$ is even, the left end pairs arcs differing in the second index and the right end pairs arcs differing in the first. Thus the four diameters join the five arcs into a single interval in the orbit space,
$$(0,0)_-\xrightarrow{L}(0,1)\xrightarrow{R}(1,1)\xrightarrow{L}(1,0)\xrightarrow{R}(0,0)_+,$$
where each arrow represents a diameter in the corresponding end.

The preimage of this interval is a cylinder, since it is a principal $S^1/\{\pm1\}$-bundle over an interval. By \eqref{eqn:tau action on Kerr}, the fixed point set of $-1$ in Kerr consists of two disks, one over each pole of the bolt. These disks cap off the cylinder to form a smooth sphere $\Sigma$, on which the circle acts by rotation with weight two. Since all the quotient identifications change $\tau$ by an integer multiple of $L\ell$, and the circle action on the bolt is free away from the poles, the action is free on $M_n\setminus\Sigma$.

We next identify an invariant tubular neighborhood of $\Sigma$. Since $b_2(M_n)=0$, the sphere $\Sigma$ has self-intersection zero and hence trivial normal bundle. We choose an invariant normal metric and flat $\mathrm{SO}(2)$-connection which are both $S^1$ invariant. Since $\Sigma$ is simply connected, we can use parallel transport from the north pole to obtain an equivariant trivialization of the normal bundle. At the pole the normal plane is tangent to the Kerr bolt, so the circle acts on it with weight one by \eqref{eqn:tau action on Kerr}. So we see that  an invariant tubular neighborhood of $\Sigma$ is equivariantly diffeomorphic to a tubular neighborhood of $\{z_1=0\}\subset\mathbb S^4$ in the linear model.

We first show that $M_n/S^1$ is homeomorphic to $\mathbb S^3$.
The orbit space of each end is the quotient of $D^2\times S^1$ by complex conjugation on both factors.
Topologically identifying $D^2$ with the square $[-1,1]^2$ with conjugation acting by $(a,b)\mapsto(a,-b)$, we see that the map
$$
(a,b,e^{i\theta})\longmapsto(a,\cosh(b+i\theta))
$$
identifies this quotient with the product of an interval and a closed elliptical disk.
Thus each end has orbit space a $3$-ball.
Since the orbit space of the neck before excision is the product of an interval with $T^2/\{\pm1\}\simeq\mathbb S^2$, the total orbit space before excision is homeomorphic to $\mathbb S^3$.

The excision removes a $3$-ball from the orbit space, since the quotient of a $3$-ball by $(t,z)\mapsto(t,-z)$ is again a $3$-ball.
We claim that the orbit space of the truncated Kerr space is also a $3$-ball.
Indeed, dividing the sphere factor into two hemispheres, we obtain two copies of $D^2\times D^2$ with the linear circle action of weights $(1,2)$.
The quotient of each copy is homeomorphic to the cone over $\mathbb S^3/S^1\simeq\mathbb S^2$, and the two quotients are glued along a disk, namely the quotient of $S^1\times D^2$.
Thus the Kerr filling replaces a $3$-ball by another $3$-ball.
Since every homeomorphism of $\mathbb S^2$ extends over $D^3$, we conclude that $M_n/S^1$ is homeomorphic to $\mathbb S^3$.

Now we denote by $F$ the complement of the open tubular neighborhood of $\Sigma$.
By the above discussion we know $\partial F/S^1$ is a two-sphere, which is locally flat in $M_n/S^1$ since the circle action is free near $\partial F$.
By the Schoenflies theorem, $F/S^1$ is homeomorphic to $D^3$ and hence diffeomorphic to $D^3$ by uniqueness of smooth structures in dimension three.
Since every principal circle bundle over $D^3$ is trivial, $F$ is equivariantly diffeomorphic to $S^1\times D^3$, as in the linear model.

Finally, every equivariant diffeomorphism of $S^1\times\mathbb S^2$ has the form
$$(\lambda,p)\longmapsto(\lambda f(p),\phi(p)),$$
where $f:\mathbb S^2\to S^1$ is smooth and $\phi$ is a diffeomorphism of $\mathbb S^2$. Since $f$ extends smoothly over $D^3$ and $\phi$ is isotopic to an orthogonal map, the boundary diffeomorphism extends equivariantly over $S^1\times D^3$. This completes the proof.
\end{proof}

\subsection{The multiscale collapsing picture}
\label{subsec:multiscale collapsing}

For even $n\gg1$ we will perturb $\bar g_n$ to an Einstein metric $g_n$ on $\mathbb S^4$, with 
\begin{equation}\label{eqn:closeness}
\|g_n-\bar g_n\|_{C^0(\bar g_n)}=O(n^{-1/2}).	
\end{equation}
In particular, $g_n$ and $\bar g_n$ have the same pointed Gromov-Hausdorff limits at every scale.

At the original scale $(\mathbb S^4,g_n)$ collapses to the interval $[-T_*,T_*]$. By a straightforward computation and \eqref{eqn:closeness}, we obtain 
\begin{equation}\label{eqn:asymptotics}
\begin{aligned}
&\diam_{g_n}(\mathbb S^4)=2T_*+O(n^{-1/2}),\\
&\Vol_{g_n}(\mathbb S^4)=\frac{L\alpha^2 B^4}{12\pi(n^2+1)^2}\big(1+O(n^{-1/2})\big).
\end{aligned}
\end{equation}
The volume is of order $n^{-4}$ because the fibers collapse at two different scales.
Away from the endpoints and the midpoint, the two periods in the $z$-plane have length of order $n^{-1}$, while the $\tau$-circle has length of order $n^{-2}$.
On each end the volume density is given by
$$a(s)b(s)^2=\frac{\sin(3s)}{3\cos^{4/3}(3T_*/2)}.$$
The neck and the truncated Kerr space together have volume $O(\eps^{9/2})$, which is negligible compared with the total volume. Since $s=T_*-|u|$ in the limit and
$$2\int_0^{T_*}\sin(3s)ds=\frac23(1-\cos(3T_*))=\frac12,$$
it follows from \eqref{eqn:closeness} that the normalized volume measures converge to
$$2\sin(3(T_*-|u|))du$$
on the interval $[-T_*,T_*]$.

We now take either of the two fixed points of the $\tau$-circle action on the Kerr bolt as the base point. For the rescaled metrics $\eps^{-2}g_n=(n^2+1)B^{-2}g_n$, we rescale the neck coordinates $(t,z,\tau)$ by $\eps^{-1}$. The lattice $\eps\Z^2$ in the $z$-plane becomes $\Z^2$, while the $\tau$-period becomes $2L\ell/\eps\to0$. The neck involution thus reduces to $z\mapsto-z$ on the unit square torus $T^2=\R^2/\Z^2$. Hence the pointed Gromov--Hausdorff limit is $\R\times(T^2/\{\pm1\})$. The quotient $T^2/\{\pm1\}$ is a flat sphere with four cone points of angle $\pi$, corresponding to the four fixed points of $z\mapsto-z$. The Kerr region, including both poles of the bolt, shrinks to the point $(0,[0])$ on one of the four singular lines of the limit. If $n^2\rho_n\to\infty$ and $n\rho_n\to0$, the pointed limit of $\rho_n^{-2}g_n$ is the tangent cone $\R\times(\R^2/\{\pm1\})$ at $(0,[0])$. Finally, for $\ell=\alpha B^2/(4\pi(n^2+1))$, the metrics $\ell^{-2}g_n$ converge smoothly on compact sets to the Kerr metric $g_*$.

By the Gau{\ss}-Bonnet-Chern formula, we have
$$
\int_{\mathbb S^4}|\mathrm{Rm}_{g_n}|^2 dV_{g_n}
=\int_{\mathbb S^2\times\R^2}|\mathrm{Rm}_{g_*}|^2 dV_{g_*}=16\pi^2.
$$
So there are no other non-flat four-dimensional bubbles.

\subsection{The main analytic ingredients}
\label{subsec:analytic technicals}

We write $\bar g=\bar g_n$ and write
$$
E=\Ric_{\bar g}-3\bar g,\qquad L_{\bar g}=\nabla^*\nabla-2\mathring R_{\bar g}.
$$
We always work with $G$-invariant symmetric two-tensors on $M_n$, where we recall that $G$ is the group generated by $\tau$-circle action and $J$. For $g=\bar g+h$ we consider the gauged Einstein equation
$$\mathcal F_n(h)=\Ric_g-3g+\frac12\mathcal L_{X_h}g=0, \qquad
g(X_h,\cdot)=B_{\bar g}(h),$$
where $B_{\bar g}(h):=-\operatorname{div}_{\bar g}h+\frac12 d\operatorname{tr}_{\bar g}h$ is the Bianchi operator. 
By the standard variation formula, we have $\mathcal F_n(0)=E$ and
$$D\mathcal F_n(0)h=\frac12L_{\bar g}h+\frac12(E\circ h+h\circ E),$$
where $\circ$ denotes contraction with respect to $\bar g$.

\secmark{The weighted H\"older norms}
To define the weighted H\"older norms (see for example \cite[Definition 4.35]{SZ}), we first specify a regularity scale $\rho(p)$ and a weight $w(p)$ at each point $p\in M_n$. We fix $R_0$ sufficiently large and $t_1>0$ sufficiently small, independently of $n$. We use \eqref{eqn:identification neck and ends} to extend the neck coordinates $(t,z,\tau)$ into the two ends up to $|t|=t_1$.

We take the fixed regions to be $\{R\le 2R_0\}$ on Kerr and the parts of the two ends extending from the axes $s=0$ to $|t|=t_1/2$. On these \emph{fixed regions} we set $w=1$ and take $\rho=\ell$ on Kerr and $\rho=1$ on the two ends. Between the fixed regions we distinguish three \emph{intermediate regions}, on which we choose $\rho$ and $w$ as follows.
\begin{center}
\begin{tabular}{lccc}
Location & Region & $\rho$ & $w$ \\ \hline
From Kerr into the neck & $R_0\ell\le r\le\eps/8$ & $r$ & $r+\ell/r$ \\
Central part of the neck & $|t|\le 3\eps,\quad r\ge\eps/10$ & $\eps$ & $\eps$ \\
From the neck into the two ends & $2\eps\le |t|\le t_1$ & $|t|$ & $|t|+\ell/|t|$
\end{tabular}
\end{center}
On the overlaps of these regions we may use either choice, since the corresponding regularity scales and weights are uniformly comparable independently of $n$.

We fix $\beta\in (0,1)$ and  small constant $c>0$.
At each point $p$ in an intermediate region we pass to local covers by unwrapping the $\tau$-circle and, for $\rho>\eps$, also the two periods in the $z$-plane. For a symmetric two-tensor $h$ we define
$$|h|_{k,\beta;p}=\left(\sum_{j=0}^k\rho^j\sup_B|\partial^j h|+\rho^{k+\beta}\sup_{\substack{x,y\in B\\x\ne y}}\frac{|\partial^k h(x)-\partial^k h(y)|}{|x-y|^\beta}\right),$$
where $B$ is the flat coordinate ball of radius $c\rho(p)$ centered at a lift of $p$, and the derivatives are taken componentwise in the flat coordinates.
On the fixed part of Kerr we define $|h|_{k,\beta;p}$ to be the ordinary $C^{k,\beta}$ norm of $\ell^{-2}h$ pulled back to the unscaled Kerr space.
On the fixed parts of the two ends we define $|h|_{k,\beta;p}$ to be the ordinary $C^{k,\beta}$ norm of $h$ before taking the quotients.

It follows from the asymptotic expansion of the Kerr metric, the estimates for the Green function $U$ and the explicit formulas for the metrics on the two ends that on each intermediate region we have
$$|\bar g-g_0|_{k,\beta;p}\le C_k w(p).$$
Now we define two norms suited for our purpose. Notice that a symmetric two-tensor $h$ may be close to a nonzero constant matrix throughout the neck. We lift $h$ to the double cover $\widetilde{\mathcal N}_\eps$ of the neck and write its components in the flat coordinates $(t,z,\tau)$ as $h_{ij}(t,z)$, which are independent of $\tau$ by the circle invariance. We define the constant symmetric matrix $D_n(h)$ by averaging these components over the two bands $\eps<|t|<2\eps$,
$$(D_n(h))_{ij}=\frac{1}{2\eps^3}\int_{\eps<|t|<2\eps}\int_{\R^2/\eps\Z^2}h_{ij}(t,z)dzdt,$$
where $dz$ denotes the Euclidean area measure.
We denote by $X$ and $Y$ the spaces of $G$-invariant symmetric two-tensors of class $C^{2,\beta}$ and $C^{0,\beta}$, respectively, with norms
\begin{align}
    &\|h\|_X=|D_n(h)|+\sup_{p\in\mathrm{intermediate}}w^{-3/4}|h-D_n(h)|_{2,\beta;p}
    +\sup_{p\in\mathrm{fixed}}|h|_{2,\beta;p},\label{eqn:weighted norm X in part 1}\\
    &\|F\|_Y=\sup_{p\in M_n}\frac{\rho(p)^2}{w(p)}|F|_{0,\beta;p}+\frac{1}{\Vol_{\bar g}(M_n)}\int_{M_n}|F|_{\bar g} dV_{\bar g}.\label{eqn:weighted norm X in part 2}
\end{align}
The exponent $3/4$ can be replaced by any $\delta\in(1/2,1)$.
The condition $\delta<1$ ensures removability of singularities and sublinear growth in the rescaling argument on the neck.
The condition $\delta>1/2$ comes from the nonlinear estimate below, where we lose a factor of $\eps^{\delta-1}$ and need $\eps^{\delta-1}\|E\|_Y\to0$.
 The integral term in $\|F\|_Y$ is used to control the integral of the equation across the neck.
We introduce the weighted measure
$$
d\mu_n=\frac{w}{\rho^2}\frac{dV_{\bar g}}{\Vol_{\bar g}(M_n)}.
$$
For any $\delta>0$ and $b>0$, we have
\begin{equation}\label{eqn:weight-integral}
\int_{\{w\le b\}}w^\delta d\mu_n\le C_\delta b^\delta,
\qquad
\int_{M_n}w^{-\delta} d\mu_n\le C_\delta\eps^{-\delta}.
\end{equation}
Both estimates follow by direct integration, since on the two
regions where $\rho$ varies, the measure $d\mu_n$ is comparable
to $\rho^{-1}d\rho$ after integration over the level sets of $\rho$,
while the remaining regions have uniformly bounded $\mu_n$-measure.

Our main analytic result is the following.

\begin{theorem}\label{thm:uniform-linear}
For $n$ large,  the operator $L_{\bar g_n}\colon X\longrightarrow Y$ is an isomorphism, and there exists $C$ independent of $n$ such that 
$$\|h\|_X\le C\|L_{\bar g_n}h\|_Y.$$
\end{theorem}
We now deduce Theorem~\ref{thm:main} in the case $T=T_*$ from Theorem~\ref{thm:uniform-linear}.
\begin{proof}[Proof of Theorem \ref{thm:main} when $T=T_*$]
By the comparison between the metrics before, we have
$$|\ell^2g_*-g_{\mathcal N}|_{2,\beta;p}\le C\eps$$
on the gluing region with Kerr and
$$|g_{\mathcal E}-g_{\mathcal N}|_{2,\beta;p}\le C\eps$$
on the two gluing regions with the ends. It follows that $\rho^2|E|_{0,\beta;p}\le C\eps$ on these regions, where $w$ is comparable to $\eps^{1/2}$. On the portion of the neck between the gluing regions, we have
$$\bar g-g_0=UQ+2\alpha t(P_L-P_R),$$
where $g_0$ is the flat metric defined in \eqref{eqn:g_0 and Q}. This tensor solves the linearized Ricci-flat equation at $g_0$, so in $\Ric_{\bar g}$ we only have quadratic terms in $\bar g-g_0$. Hence we have $\rho^2|E|_{0,\beta;p}\le Cw^2$.
On the region $\{r\le\eps^{3/2}\}$, we have $\bar g=\ell^2g_*$ and $\rho^2/w\le C\eps^{5/2}$. Since the Kerr metric has cubic volume growth, we have
$$\frac{\Vol_{\bar g}(\{r\le\eps^{3/2}\})}{\Vol_{\bar g}(M_n)}=O(\eps^{5/2}).$$
Since $E=-3\bar g$ on $\{r\le\eps^{3/2}\}$ and $E=0$ on the two ends outside the gluing regions, using the above estimates and \eqref{eqn:weight-integral} for $\delta=1$, we get
$$\|E\|_Y\le C\eps^{1/2}.$$
By the definition of the $X$-norm, we have $\sup_{p\in M_n}|h|_{0,\beta;p}\le C\|h\|_X$. Hence  we get
$$\left\|\left(D\mathcal F_n(0)-\frac12L_{\bar g_n}\right)h\right\|_Y=\frac12\|E\circ h+h\circ E\|_Y\le C\|E\|_Y\|h\|_X\le C\eps^{1/2}\|h\|_X.$$
By Theorem \ref{thm:uniform-linear}, $D\mathcal F_n(0)$ is invertible for all sufficiently large $n$, with
$$\|(D\mathcal F_n(0))^{-1}\|\le C.$$
For the nonlinear remainder $Q_n(h)=\mathcal F_n(h)-E-D\mathcal F_n(0)h$, we have
$$\rho^2|Q_n(h)|_{0,\beta;p}\le Cw^{3/4}\|h\|_X^2.$$
Since $w\ge c\eps$, by \eqref{eqn:weight-integral} with $\delta=1/4$ we obtain
$$\|Q_n(h)\|_Y\le C\left(\sup_{M_n}w^{-1/4}+\int_{M_n}w^{-1/4}d\mu_n\right)\|h\|_X^2\le C\eps^{-1/4}\|h\|_X^2.$$
Similarly, for $\|h_1\|_X$ and $\|h_2\|_X$ sufficiently small, we have
$$\|Q_n(h_1)-Q_n(h_2)\|_Y\le C\eps^{-1/4}(\|h_1\|_X+\|h_2\|_X)\|h_1-h_2\|_X.$$
For $C_0$ fixed sufficiently large and $n$ large, the map $h\mapsto h-(D\mathcal F_n(0))^{-1}\mathcal F_n(h)$ therefore maps the ball $\|h\|_X\le C_0\eps^{1/2}$ into itself with Lipschitz constant $O(\eps^{1/4})$.
By the standard contraction argument (see for example \cite[Lemma~5.1]{SZ}) and elliptic regularity we obtain a smooth solution $g=\bar g+h$ with $$\Ric_g-3g+\frac12\mathcal L_{X_h}g=0.$$
To remove the gauge term we can apply Theorem~\ref{thm:uniform-linear} again, to $E_g=\Ric_g-3g$.
By the contracted Bianchi identity we have $B_g(E_g)=0$.
Hence by the first variation formula and diffeomorphism invariance,
we obtain
$$
L_gE_g+2E_g\circ E_g
=2\delta E_g(E_g)
=-\delta E_g(\mathcal L_{X_h}g)
=-\mathcal L_{X_h}E_g,
$$
Since $D_n(h)$ is constant in the flat coordinates, on the intermediate regions we have
$$\rho|\partial h|_{0,\beta;p}+\rho^2|\partial^2h|_{0,\beta;p}\le C|h-D_n(h)|_{2,\beta;p}\le C\eps^{1/2}w^{3/4}.$$
On the fixed regions we have $w=1$ and $|h|_{2,\beta;p}\le C\eps^{1/2}$. It follows from the definition of $X_h$  that on $M_n$ we have
$$\rho|X_h|_{0,\beta;p}+\rho^2|\nabla^g X_h|_{0,\beta;p}+\rho^2|E_g|_{0,\beta;p}\le C\eps^{1/2}w^{3/4}.$$
Applying the previous bound to one factor of $E_g\circ E_g$ and using \eqref{eqn:weight-integral} with $\delta=1/4$ to estimate $(L_g-L_{\bar g})E_g$ and $\mathcal L_{X_h}E_g$, we obtain
$$\|E_g\|_X\le C\|L_{\bar g}E_g\|_Y\le C'\eps^{1/4}\|E_g\|_X.$$
So $E_g=0$ for $n$ large. By Proposition \ref{prop:topology} we obtain an Einstein metric $g_n=g$ on $\mathbb S^4$, with $\|g_n-\bar g_n\|_{C^0(\bar g_n)}\le C\eps^{1/2}$. The  collapsing behavior of $g_n$ follows from the discussion in Section \ref{subsec:multiscale collapsing}.
\end{proof}

We now deduce Theorem \ref{thm:uniform-linear} from four propositions that we state below and prove later in this section. Suppose the uniform estimate fails. Then there exist a sequence of integers $n\to\infty$ and tensors $h_n\in X$ such that
$$\|h_n\|_X=1,\qquad \|L_{\bar g_n}h_n\|_Y\longrightarrow0.$$
We write $D_n=D_n(h_n)$. Since $|D_n|\le 1$, we may pass to a subsequence such that $D_n\to D$. By the symmetry $J$, in the coordinates $(t,z,\tau)$ we have
$$D=d_0dt^2+d_1|dz|^2+d_3d\tau^2.$$

On the Kerr space the rescaled tensors $\ell^{-2}h_n$ converge along a subsequence to a $G$-invariant solution $k$ of
$$L_{g_*}k=0,\qquad k-D=O_\infty(R^{-3/4}).$$
Now we study the solutions to this equation on Kerr. We denote $K=\partial_\tau$. Recall that the Kerr metric is given by \eqref{eqn:g_*} and the Weyl-Papapetrou coordinate $t$ is a smooth harmonic function on the Kerr space. Denote
$$P_D=\frac14\big((d_0-d_3)t^2+(d_1-d_3)|z|^2\big),$$
and
$$c_D=\Delta_{g_0}P_D=\frac12(d_0+2d_1-3d_3).$$

\begin{proposition}\label{prop:analytic-kerr}
The space of smooth symmetric two-tensors $h$ on Kerr satisfying
\begin{equation}\label{eqn:Kerr linearization}
    L_{g_*}h=0,\qquad \mathcal L_Kh=0,\qquad
h-D=O_\infty(R^{-3/4})
\end{equation}
is given by
$
k_D+\R\cdot 2\nabla_{g_*}^2t,
$
where $k_D$ is $G$-invariant and admits the expansion
$$
k_D=d_3g_*+2\nabla_{g_*}^2(P_D+c_DR)
+O_\infty(R^{-2}).
$$
\end{proposition}
\begin{remark}
This is closely related to the deformation rigidity of Kerr proved by Biquard-Gauduchon-LeBrun \cite{BGL} and the  work of Andersson-Araneda \cite{AA} on infinitesimal rigidity. The key point is that Kerr is conformally K\"ahler with respect to both orientations, and this property is preserved under infinitesimal Ricci-flat deformations with suitable decay. This induces two foliations by totally umbilic surfaces on the three-dimensional quotient by the $\tau$-circle, which allows us to reconstruct the metric to first order, using the uniqueness argument of Simon \cite{Simon}. For our gluing construction we also need a precise description of the asymptotic expansion of infinitesimal deformations with a prescribed constant term at infinity, and we will give a self-contained proof.
\end{remark}
In particular, if $D=0$, then  $k$ is a multiple of $2\nabla^2t$. Since $J^*t=-t$ and $J^*k=k$, it follows that $k=0$.

To show $D=0$, we need to study the limits of $h_n$ on the two ends. We denote by $g_{\mathcal E}$ the metric
$$g_{\mathcal E}=ds^2+a(s)^2d\theta^2+b(s)^2(dy^2+d\tau^2)$$
on $D_{T_*}^2\times\R^2$ before taking the quotient. On each end $\mathcal E_n$ we lift $h_n$ to its universal cover $D_{T_*}^2\times\R^2$. By the interior Schauder estimates, after passing to a subsequence we obtain limits $h_L$ and $h_R$ on $\{s<T_*\}$ satisfying
\begin{equation}\label{eqn:L limit equation}
    L_{g_{\mathcal E}}h_L=L_{g_{\mathcal E}}h_R=0.
\end{equation}
Both tensors extend smoothly across the axes $s=0$. Since the periods in the $z$-plane tend to zero and $h_n$ is $\tau$-invariant, the components of $h_L$ and $h_R$ depend only on $s$. Thus \eqref{eqn:L limit equation} reduces to a system of ODEs with smooth coefficients near $s=T_*$.

We now use the gluing coordinates $(t,z,\tau)$ to compare $h_L$ and $h_R$ near $s=T_*$. By the definition of the $X$-norm, $\|h_n\|_X=1$ implies that $|h_n-D_n|\le Cw^{3/4}$ on the intermediate regions. For fixed $s<T_*$ sufficiently close to $T_*$, we have $w\to |t|$ as $n\to\infty$, where $|t|$ is comparable to $T_*-s$. Passing to the limit in the above estimate, we obtain
$$|h_j(s)-D|\le C(T_*-s)^{3/4},\qquad j=L,R.$$
In particular,
$$h_L(T_*)=h_R(T_*)=D.$$
The remaining difficulty is to determine how the first derivatives of $h_L$ and $h_R$ are related at $s=T_*$. On the intermediate region $2\eps\le |t|\le t_1$, the definition of the $X$-norm only leads to
$$
|\nabla_{g_0}h_n|\le C\rho^{-1}w^{3/4}\le C|t|^{-1/4},
$$
which is not enough for passing to the limit in the first derivatives at $s=T_*$.  Instead, we integrate the equation for $h_n$ across the neck. An important point is that the contribution from Kerr does not disappear in the limit, since the scale $\ell$ of Kerr is comparable to the area $\eps^2$ of the collapsing torus. To compute this contribution we need to determine the coefficient of $R^{-1}$ in the expansion of $k$ at infinity.

We denote by $h'_j(T_*)$ the covariant derivative of $h_j$ in the direction of increasing $s$, which points toward the neck on both ends, and denote
$$S=2dt^2-Q=dt^2-|dz|^2+d\tau^2.$$
Recall that we have chosen $\alpha=2\sqrt{3/5}$. We will derive the following matching identity. 

\begin{proposition}\label{prop:analytic-match}
We have
\begin{equation}\label{eqn:matching}
h'_L(T_*)+h'_R(T_*)=-\alpha\langle S,D\rangle S. 
\end{equation}
\end{proposition}
\begin{remark}
\eqref{eqn:matching} has the following geometric interpretation. We view $h_n$ as an infinitesimal deformation of $\bar g_n$. On the central part of the neck, we have $|\bar g_n-g_0|\le C\eps$ and $|h_n-D_n|\le C\eps^{3/4}$. Since $D_n\to D$, we may therefore regard $D$ as an infinitesimal deformation of the flat background metric $g_0$. To understand how this deformation affects the matching of the two ends, we consider the family of flat metrics
$$\gamma_\lambda=e^{\lambda d_0}dt^2+e^{\lambda d_1}|dz|^2+e^{\lambda d_3}d\tau^2,$$
so that $\gamma_0=g_0$ and $\dot\gamma_0=D$. Since the scale of Kerr is determined by the length of the $\tau$-circle at infinity, under $\gamma_\lambda$ it becomes $e^{\lambda d_3/2}\ell$, while the area of the collapsing torus becomes $e^{\lambda d_1}\eps^2$. As the distance in the $t$-direction is multiplied by $e^{\lambda d_0/2}$, the average of the corresponding Green function over the $z$-torus $\R^2/\eps\Z^2$ becomes $-\alpha_\lambda|t|$, where
$$\alpha_\lambda=\frac{4\pi\ell}{\eps^2}e^{\lambda(d_0-2d_1+d_3)/2}=\alpha e^{\lambda\langle S,D\rangle/2}.$$
We denote by $g_L$ and $g_R$ the two copies of $g_{\mathcal E}$ written in the common coordinates $(s,z,\tau)$ via the left and right gluing identifications, respectively. Let $\top$ denote restriction to the hypersurfaces of constant $s$. Differentiating the tangential components of $g_L$ and $g_R$ at $s=T_*$ and using the matching conditions \eqref{eqn:matching ends}, we obtain
\begin{equation}\label{eqn:matching condition in remark}
    \partial_s g_L^\top(T_*)+\partial_s g_R^\top(T_*)=2\alpha(P_L+P_R-d\tau^2)=2\alpha Q^\top.
\end{equation} 
Consider the variations $g_L+\lambda h_L$ and $g_R+\lambda h_R$ of the two end metrics. Since $h_L(T_*)=h_R(T_*)=D=\dot\gamma_0$, requiring that \eqref{eqn:matching condition in remark} hold to first order in $\lambda$ with $\alpha$ replaced by $\alpha_\lambda$, in the $\gamma_\lambda$-orthonormal tangential frame, gives
$$(h'_L(T_*)+h'_R(T_*))^\top=2\dot\alpha_0Q^\top=-\alpha\langle S,D\rangle S^\top.$$
Thus the tangential part of \eqref{eqn:matching} is precisely the linearization of \eqref{eqn:matching condition in remark}. Moreover, integrating the trace of the equation for $h_n$ across the neck yields
$$\tr\big(h'_L(T_*)+h'_R(T_*)\big)=0.$$
Since $S$ is trace-free and the mixed components of $h'_L(T_*)+h'_R(T_*)$ vanish by the symmetry $J$, we recover the full identity \eqref{eqn:matching}.
\end{remark}
Using this, we will further show 
\begin{proposition}\label{prop:analytic-ends}
We have $h_L=h_R=0$.
\end{proposition}
\begin{remark}
    The underlying idea of the proof is as follows. Each end admits infinitesimal Einstein deformations obtained by varying the flat metric on the $(y,\tau)$-plane. We will first show that $h_L$ and $h_R$ are trace-free. We will then show by integration by parts that the boundary term $\langle h'_j(T_*),h_j(T_*)\rangle$ is nonnegative on each end (see \eqref{eqn:DtoN non-negative}), with equality precisely for infinitesimal area-preserving deformations of this flat metric. On the other hand, the matching identity \eqref{eqn:matching} implies that the sum of the two boundary terms is nonpositive. Thus equality holds on both ends. Since the two ends have different meridian directions under the gluing identifications, such deformations can satisfy $h_L(T_*)=h_R(T_*)$ only if $h_L=h_R=0$.
\end{remark}
Therefore we have  $D=0$, and hence $k=0$ by
Proposition~\ref{prop:analytic-kerr}. So $h_n$ can not concentrate on the Kerr region. 
It remains to rule out concentration at scales where $w$ tends to zero.

\begin{proposition}\label{prop:analytic-scales}
If $k=0$ and $h_L=h_R=0$, then
$$
\sup_{\mathrm{intermediate}}w^{-3/4}|h_n-D_n|_{g_0}\longrightarrow0.
$$
\end{proposition}

On the intermediate regions, since $D_n$ has constant components in the flat coordinates $(t,z,\tau)$ and $|\bar g_n-g_0|_{2,\beta;p}\le Cw$, we have
$$\rho^2|L_{\bar g_n}D_n|_{0,\beta;p}\le Cw|D_n|.$$
Consequently,
$$w^{-3/4}\rho^2|L_{\bar g_n}(h_n-D_n)|_{0,\beta;p}\le Cw^{1/4}(\|L_{\bar g_n}h_n\|_Y+|D_n|)\longrightarrow0$$
uniformly on the intermediate regions. By Proposition \ref{prop:analytic-scales} and the interior Schauder estimates at the regularity scale $\rho(p)$, we obtain
$$\sup_{p\in\mathrm{intermediate}}w^{-3/4}|h_n-D_n|_{2,\beta;p}\longrightarrow0.$$
On the fixed regions, since $k=h_L=h_R=0$, the same estimates applied directly to $h_n$ give
$$\sup_{p\in\mathrm{fixed}}|h_n|_{2,\beta;p}\longrightarrow0.$$
Together with $D_n\to0$, this implies that $\|h_n\|_X\to0$, contradicting the normalization $\|h_n\|_X=1$. This proves the uniform estimate. Since $L_{\bar g_n}$ is formally self-adjoint and commutes with the action of $G$, surjectivity on the $G$-invariant tensors follows from the Fredholm alternative. This completes the proof of Theorem \ref{thm:uniform-linear}.

\subsection{Proof of Proposition \ref{prop:analytic-kerr}} 
We divide the proof into several steps

\secmark{Step 1. Construction of $k_D$}
Recall that $D$ is a constant symmetric two-tensor in the flat coordinates $(t,z,\tau)$ on the Kerr end and hence satisfies $L_{g_0}D=0$. We first construct a smooth $G$-invariant symmetric two-tensor $k_D$ on the Kerr space satisfying
$$L_{g_*}k_D=0,\qquad k_D-D=O_\infty(R^{-3/4}).$$
Since
$$D=d_3g_0+2\nabla_{g_0}^2P_D,$$
we look for $k_D$ of the form
$$k_D=d_3g_*+2\nabla_{g_*}^2\zeta,$$
where $\zeta$ is a smooth $G$-invariant function on the Kerr space. Since $g_*$ is Ricci-flat, we have
$$L_{g_*}g_*=0,\qquad L_{g_*}\nabla_{g_*}^2\zeta=-\nabla_{g_*}^2\Delta_{g_*}\zeta.$$
Thus $L_{g_*}k_D=0$ provided that $\Delta_{g_*}\zeta=c_D$.
The existence of $\zeta$ follows from weighted Fredholm theory. Here we construct $\zeta$ explicitly. Using the coordinates of the unscaled Kerr metric \eqref{eqn:g_*}, we set
$$x=\xi-1=\frac{R_++R_-}{2},\qquad b_*=\frac{2}{\sqrt3}.$$
Then $x\ge b_*$, $|\mu|\le1$, and
$$R_\pm=x\pm b_*\mu,\qquad t=x\mu,\qquad |z|^2=(x^2-b_*^2)(1-\mu^2).$$
For functions of $x$ and $\mu$, it follows from \eqref{eqn:g_*} that
$$\mathscr D:=\Sigma\Delta_{g_*}=\partial_x\big((x^2-b_*^2)\partial_x\big)+\partial_\mu\big((1-\mu^2)\partial_\mu\big),$$
where $\Sigma=(x+1)^2-\frac13\mu^2$. A direct computation gives
$$\mathscr D P_D=c_D(x^2-b_*^2\mu^2),\qquad \mathscr D x=2x,\qquad \mathscr D\log(x+b_*)=1,\qquad \mathscr D\mu^2=2-6\mu^2.$$
Since $b_*^2=4/3$, the function
$$\zeta=P_D+c_D\left(x+\frac43\log(x+b_*)-\frac16\mu^2\right)$$
satisfies $\mathscr D\zeta=c_D\Sigma$ and hence $\Delta_{g_*}\zeta=c_D$.
The functions $x$ and $\mu$ extend smoothly across the bolt and the axes, and $J$ acts by $(x,\mu)\mapsto(x,-\mu)$. Thus $\zeta$ is smooth and $G$-invariant. Since
$$R^2=x^2-b_*^2(1-\mu^2),$$
we have $x-R=O_\infty(R^{-1})$. In the flat coordinates $(t,z,\tau)$, the derivatives of order $j\ge1$ of $\log(x+b_*)$ and $\mu^2$ are $O(R^{-j})$. Consequently,
$$\nabla_{g_*}^2(\zeta-P_D-c_DR)=O_\infty(R^{-2}),$$
and hence
$$k_D=d_3g_*+2\nabla_{g_*}^2(P_D+c_DR)+O_\infty(R^{-2}),$$
as desired.

Now, to prove the proposition, it remains to show that  the difference of any two such solutions is a multiple of $\nabla_{g_*}^2t$. In the following we assume $h$ satisfies that 
$$ L_{g_*}h=0,\qquad \mathcal L_Kh=0,\qquad h=O_\infty(R^{-3/4}),$$
and we will show $h$ is a multiple of $\nabla^2_{g_*}t$. 

\secmark{Step 2. Improvement on the decay}
We show that $h=O_\infty(R^{-7/4})$. Since $g_*$ is Ricci-flat, taking the trace of $L_{g_*}h=0$ and linearizing the contracted Bianchi identity $B_g\Ric_g=0$ at $g_*$ in the direction $h$ give
$$\Delta_{g_*}\tr_{g_*}h=0,\qquad \nabla^*\nabla(B_{g_*}h)=0.$$
Since both $\tr_{g_*}h$ and $B_{g_*}h$ decay at infinity, the maximum principle applied to their squared norms implies that both vanish. Hence $\operatorname{div}_{g_*}h=0$ and $\delta\Ric_{g_*}(h)=0$. On the universal cover of the Kerr end, the components $h_{ij}$ in the flat coordinates $(t,z,\tau)$ are independent of $\tau$. Since $g_*-g_0=O_\infty(R^{-1})$ and $h=O_\infty(R^{-3/4})$, the equation $L_{g_*}h=0$ implies
$$\Delta_{\R^3}h_{ij}=O_\infty(R^{-15/4}).$$
By the asymptotic expansion on $\R^3$ we obtain
$$h=AR^{-1}+O_\infty(R^{-7/4})$$
for some constant symmetric matrix $A$. Comparing the leading terms in $\operatorname{div}_{g_*}h=0$ and $\tr_{g_*}h=0$, we obtain
$$A(\partial_R,\cdot)=0,\qquad \tr_{g_0}A=0.$$
Since $A$ is constant and $\partial_R$ ranges over all unit vectors in the $\R^3$ factor, the first identity implies that $A$ is a multiple of $d\tau^2$. The second identity then implies $A=0$, proving the desired decay.

For the next three steps we consider the variation $g_\lambda=g_*+\lambda h$ for $\lambda$ sufficiently small. Since $\delta\Ric_{g_*}(h)=0$, we have $\Ric_{g_\lambda}=O(\lambda^2)$. All subsequent identities involving $g_\lambda$ are understood to hold to first order in $\lambda$.

\secmark{Step 3. Conformal K\"ahler structure}
Recall that the Kerr metric $g_*$ is conformally K\"ahler with respect to both orientations (see e.g. \cite[Proof of Theorem B]{BGL}). We show that $g_\lambda$ is also conformally K\"ahler with respect to both orientations to first order in $\lambda$.

For each orientation, we write the simple positive eigenvalue of $W^\pm(g_\lambda)$ as $2p_\pm^{-3}$. At $\lambda=0$, the other two eigenvalues are both $-p_\pm^{-3}$ and $p_\pm/R\to 1$ as $R\to\infty$. We define the conformal metrics
$$\widehat g_\pm:=p_\pm^{-2}g_\lambda$$
and denote by $\widehat\omega_\pm$ the eigenforms corresponding to $2p_\pm^{-3}$, normalized by $|\widehat\omega_\pm|_{\widehat g_\pm}^2=2$. We denote by $I_\pm$ the almost complex structures determined by
$$\widehat\omega_\pm(\cdot,\cdot)=\widehat g_\pm(I_\pm\cdot,\cdot).$$
We show that $\widehat\nabla_\pm I_\pm=0$ to first order in $\lambda$, where $\widehat\nabla_\pm$ denotes the Levi-Civita connection of $\widehat g_\pm$. This follows from \cite[Lemma 3.3]{AA}, but we include a direct proof for completeness. Let $P_\pm$ be the orthogonal projection of $\Lambda^\pm$ onto the span of $\widehat\omega_\pm$. We define
$$A_\pm:=p_\pm W^\pm(\widehat g_\pm),\qquad B_\pm=A_\pm-3P_\pm+\Id.$$
Since $A_\pm\widehat\omega_\pm=2\widehat\omega_\pm$, $B_\pm$ vanishes on $\widehat\omega_\pm$ and is trace-free on $\widehat\omega_\pm^\perp$. At $\lambda=0$, the metrics $\widehat g_\pm$ are K\"ahler, so $B_\pm=0$, $\widehat\nabla_\pm P_\pm=0$ and $\Sc_{\widehat g_\pm}=12p_\pm^{-1}$.
Since $g_\lambda$ is Ricci-flat to first order, the contracted Bianchi identity and conformal covariance give $\operatorname{div}_{\widehat g_\pm}A_\pm=0$ to first order. By the Weitzenb\"ock formula (see \cite[(3)--(4)]{BGL}), we obtain
$$\widehat\nabla_\pm^*\widehat\nabla_\pm A_\pm+\frac{\Sc_{\widehat g_\pm}}2 A_\pm-6p_\pm^{-1}A_\pm^2+2p_\pm^{-1}|A_\pm|^2\Id=0$$
to first order. We restrict this equation to $\widehat\omega_\pm^\perp$ and take the trace-free part. On $\widehat\omega_\pm^\perp$, we have $A_\pm=-\Id+B_\pm$, so the trace-free part of $A_\pm^2$ is $-2B_\pm+O(\lambda^2)$. Moreover, the restriction of $\widehat\nabla_\pm^*\widehat\nabla_\pm P_\pm$ to $\widehat\omega_\pm^\perp$ is quadratic in $\widehat\nabla_\pm P_\pm$ and hence is $O(\lambda^2)$. Differentiating at $\lambda=0$, we obtain
$$\widehat\nabla_\pm^*\widehat\nabla_\pm\dot B_\pm+18p_\pm^{-1}\dot B_\pm=0.$$
By \textbf{Step 2}, we have $h=O_\infty(R^{-7/4})$ and hence $\dot W^\pm=O_\infty(R^{-15/4})$. Since $A_\pm=p_\pm^3W^\pm(g_\lambda)$ and $W^\pm(g_*)$ is a scalar multiple of the identity on $\widehat\omega_\pm^\perp$, taking the trace-free part on $\widehat\omega_\pm^\perp$ gives
$$|\dot B_\pm|\le Cp_\pm^3|\dot W^\pm|=O(R^{-3/4}).$$
Thus $|\dot B_\pm|^2$ is subharmonic and tends to zero at infinity. By the maximum principle, $\dot B_\pm=0$.

Thus $A_\pm=3P_\pm-\Id$ and hence $\operatorname{div}_{\widehat g_\pm}P_\pm=0$ to first order. Substituting $P_\pm=\frac12\widehat\omega_\pm\otimes\widehat\omega_\pm$ and projecting the last two indices onto $\widehat\omega_\pm^\perp$, we obtain
$$(\widehat\omega_\pm)_{ab}\widehat\nabla_\pm^a(\widehat\omega_\pm)_{cd}=0.$$
Since $\widehat\omega_\pm$ is nondegenerate, it follows that $\widehat\nabla_\pm I_\pm=0$ to first order, as desired.

We next show that, with suitable choices of signs for $I_\pm$, the vector fields
$$X_\pm=I_\pm\nabla_{g_\lambda}p_\pm$$
satisfy $X_\pm=K+O(\lambda^2)$.
Since $g_\lambda$ is Ricci-flat and $\widehat g_\pm$ are K\"ahler to first order, the conformal transformation formula for the Ricci tensor implies that $\widehat\nabla_\pm^2(p_\pm^{-1})$ is $I_\pm$-invariant to first order. Thus $X_\pm=-I_\pm\nabla_{\widehat g_\pm}(p_\pm^{-1})$ are Killing fields for $\widehat g_\pm$ to first order. Since $X_\pm(p_\pm)=0$, we also have
$$\mathcal L_{X_\pm}g_\lambda=O(\lambda^2).$$
At $\lambda=0$, we can choose the signs of $I_\pm$ so that both $X_\pm$ agree with $K$. Differentiating the Killing equation at $\lambda=0$ and using the $\tau$-invariance of $h$, we obtain
$$\mathcal L_{\dot X_\pm}g_*=-\mathcal L_Kh=0.$$
Since $\dot W^\pm=O_\infty(R^{-15/4})$ and the two distinct eigenvalues of $W^\pm(g_*)$ differ by $3p_\pm^{-3}$, differentiating the eigenvalue equation gives
$$\dot p_\pm=O_\infty(R^{1/4}),\qquad \dot I_\pm=O_\infty(R^{-3/4}).$$
It follows that $\dot X_\pm=O(R^{-3/4})$. Since $\dot X_\pm$ are Killing fields on the Ricci-flat Kerr space, the Bochner formula implies that $|\dot X_\pm|^2$ is subharmonic. The maximum principle then gives $\dot X_\pm=0$, as desired.

\secmark{Step 4. Geometry of the quotient}
We now study the three-dimensional quotient by the $\tau$-circle action. Our goal is to derive the Hessian identities \eqref{eqn:hessian identities} for $p_\pm$ on the quotient, which we will use in \textbf{Step 5} to recover the metric locally. Recall that throughout the following argument we work to first order in $\lambda$ and omit the $O(\lambda^2)$ terms.

Let $V=|K|_{g_\lambda}^2$. Away from the zeros of $K$, we write
$$g_\lambda=V^{-1}\gamma+V\eta^2,\qquad \eta=V^{-1}K^\flat,$$
where $\gamma$ is $V$ times the quotient metric induced by $g_\lambda$. Since $K$ is Killing for $g_\lambda$ and $\Ric_{g_\lambda}=O(\lambda^2)$, the one-form $\iota_K{*}dK^\flat$ is closed to first order in $\lambda$. Since the Kerr space is simply connected, we may define the twist potential $\omega$ to first order by
$$d\omega=\iota_K{*}dK^\flat+O(\lambda^2),\qquad \omega\to 0\quad\text{as }R\to\infty.$$
We first express $V$ and $\omega$ in terms of $p_\pm$. By \textbf{Step 3}, $K=I_\pm\nabla_{g_\lambda}p_\pm$, so $K^\flat=-dp_\pm\circ I_\pm$. Since $\widehat g_\pm$ are K\"ahler with scalar curvature $12p_\pm^{-1}$ to first order, the conformal scalar curvature formula gives $\widehat\Delta_\pm p_\pm=2$. By the K\"ahler identities, we obtain
$$(dK^\flat)^\pm=\frac12(\widehat\Delta_\pm p_\pm)\widehat\omega_\pm=\widehat\omega_\pm.$$
Since $dV=-\iota_KdK^\flat$ by Cartan's formula, we have
$$d(V\mp\omega)=-2\iota_K\widehat\omega_\pm=2p_\pm^{-2}dp_\pm.$$
Integrating from infinity, where $V\to 1$ and $\omega\to 0$, we obtain
$$p_\pm=\frac{2}{1-V\pm\omega},$$
or equivalently,
$$V=1-\frac1{p_+}-\frac1{p_-},\qquad \omega=\frac1{p_+}-\frac1{p_-}.$$
At either pole of the bolt, the norms of $(dK^\flat)^\pm$ are determined by the weights of the circle action, which are independent of $\lambda$. Since
$$|(dK^\flat)^\pm|_{g_\lambda}^2=2p_\pm^{-4},$$
after differentiating with respect to $\lambda$ we conclude that $\dot p_\pm=0$ at both poles.

We next show that $p_\pm$ have unit gradient and totally umbilic level sets with respect to $\gamma$. The first assertion follows from
$$|dp_\pm|_\gamma^2=V^{-1}|dp_\pm|_{g_\lambda}^2=V^{-1}|K|_{g_\lambda}^2=1.$$
For the second, since
$$K=-I_\pm\nabla_{\widehat g_\pm}(p_\pm^{-1})$$
is Killing for $\widehat g_\pm$, the Hessian of $p_\pm^{-1}$ with respect to $\widehat g_\pm$ is $I_\pm$-invariant. Its restriction to the two-plane perpendicular to $K$ and $\nabla_{g_\lambda}p_\pm$ is therefore a multiple of the metric. This two-plane is precisely the horizontal lift of the tangent plane to a level set of $p_\pm$ on the quotient. Thus the level sets are totally umbilic with respect to the quotient metric induced by $\widehat g_\pm$, and hence also with respect to $\gamma$ by conformal invariance of umbilicity.

We write $\Xi=Vp_+p_-=p_+p_--p_+-p_-$. By the conformal scalar curvature formula, we have
$$\Delta_{g_\lambda}(p_\pm^{-1})=-2p_\pm^{-4}.$$
Using $\Delta_{g_\lambda}p_\pm=V\Delta_\gamma p_\pm$ and $|dp_\pm|_{g_\lambda}^2=V$, we obtain
$$\Delta_\gamma p_\pm=\frac{2(1+Vp_\pm)}{Vp_\pm^2}=\frac{2(p_\mp-1)}{\Xi}.$$
Since $p_\pm$ have unit gradient and totally umbilic level sets, we conclude that
\begin{equation}\label{eqn:hessian identities}
\nabla_\gamma^2p_\pm=\frac{p_\mp-1}{\Xi}(\gamma-dp_\pm^2).
\end{equation}

\secmark{Step 5. Local recovery of the metric}
Following the proof of \cite[Lemma 2]{Simon}, we construct $\lambda$-dependent local coordinates in which the coefficients of $g_\lambda$ have zero first variation.

Set $c=\langle dp_+,dp_-\rangle_\gamma$. A direct computation using \eqref{eqn:hessian identities} shows that
$$\Xi(1-c)+\frac12(p_+-p_-)^2$$
is constant to first order. At either pole of the bolt, both $\Xi$ and $\Xi c=p_+p_-\langle dp_+,dp_-\rangle_{g_\lambda}$ vanish. Since $\dot p_\pm=0$ there, this constant has zero first variation. Recalling that $\Xi=p_+p_--p_+-p_-$, we see that $c$ is, to first order, a $\lambda$-independent function of $p_+$ and $p_-$.

At $\lambda=0$, on Kerr we have $p_\pm=\xi\pm\mu/\sqrt3$ up to interchange (see \cite[(5)]{Simon}). Thus $dp_+$ and $dp_-$ are linearly independent on a nonempty open set for sufficiently small $\lambda$. As in \cite[Lemma 2]{Simon}, \eqref{eqn:hessian identities} implies that the vector field $W$ on the quotient defined by
$$\gamma(W,\cdot)=\Xi{*}_\gamma(dp_+\wedge dp_-)$$
is Killing and hypersurface-orthogonal to first order. Hence the one-form $|W|_\gamma^{-2}\gamma(W,\cdot)$ is closed to first order. We may choose a local function $y$ such that $dy=|W|_\gamma^{-2}\gamma(W,\cdot)+O(\lambda^2)$. Then $(p_+,p_-,y)$ form local coordinates on the quotient, in which to first order in $\lambda$
$$\gamma=\frac{dp_+^2-2c dp_+dp_-+dp_-^2}{1-c^2}+\Xi^2(1-c^2)dy^2.$$
In these coordinates, $c$ and $\Xi$ have zero first variation, and hence so do the coefficients of $\gamma$. By \textbf{Step 4}, the same holds for $V$ and $\omega$.

Writing $\eta=d\tau+\theta$ locally, the twist equation
$$d\theta=-V^{-2}{*}_\gamma d\omega$$
implies that $d\dot\theta=0$. Thus $\dot\theta=db$ for some locally defined function $b$. Replacing $\tau$ by $\tau+\lambda b$, we conclude that all the coefficients of $g_\lambda$ have zero first variation in the resulting coordinates.

Therefore $h=\mathcal L_Zg_*$ locally for some vector field $Z$. Since $g_*$ and $h$ are analytic by elliptic regularity and the Kerr space is simply-connected, $Z$ extends globally by \cite[Theorem 9]{AH}.

\secmark{Step 6. Determining the vector field}
We show that $Z$ is a multiple of $\nabla t$ modulo Killing fields. Since both $g_*$ and $h$ are $\tau$-invariant, averaging $Z$ over the $\tau$-circle preserves the equation $\mathcal L_Zg_*=h$, which changes $Z$ at most by a Killing field. We may therefore assume that $Z$ is $\tau$-invariant. Since $B_{g_*}h=0$ and $g_*$ is Ricci-flat, we have $\nabla^*\nabla Z=0$. Differentiating $\mathcal L_Zg_*=h$, commuting covariant derivatives and using the improved decay of $h$, we obtain
\begin{equation}\label{eqn:estimates on Z}
|\nabla^2Z|\le CR^{-3}|Z|+CR^{-11/4}.
\end{equation}

Integrating along rays, we obtain $|Z|=O(R)$ and $|\nabla Z|=O(1)$. Thus $\partial^2Z=O(R^{-2})$ in the lifted flat coordinates $(t,z,\tau)$, and hence
$$\partial Z=N+O(R^{-1})$$
for some constant matrix $N$. The decay of $h=\mathcal L_Zg_*$ implies that $N$ is skew-symmetric. By $\tau$-invariance and the identification $(t,z,\tau)\sim(t,-z,\tau+L)$, the linear vector field corresponding to $N$ generates a rotation in the $z$-plane.

Subtracting the corresponding multiple of the Killing field $\partial_\varphi$ from $Z$, we have $\partial Z=O(R^{-1})$ and hence $Z=O(\log R)$. Applying \eqref{eqn:estimates on Z} again gives $\partial^2Z=O(R^{-11/4})$. Integrating twice, we conclude that $Z$ tends to a constant vector, which by the same identification must be a linear combination of $K$ and $\partial_t$.

Since $K$ and $\nabla t$ are harmonic and $\nabla t$ is asymptotic to $\partial_t$, subtracting a suitable linear combination of $K$ and $\nabla t$ from $Z$ gives a decaying harmonic vector field. Its squared norm is subharmonic, so it vanishes by the maximum principle. Thus $h$ is a multiple of $\mathcal L_{\nabla t}g_*=2\nabla^2t$. Conversely, since $t$ is harmonic, $2\nabla^2t$ lies in the kernel of $L_{g_*}$ and is $\tau$-invariant with decay $O_\infty(R^{-2})$.

\subsection{Proof of Proposition \ref{prop:analytic-match}}
Recall that $h_n$ satisfies
\begin{equation}\label{eqn:equation for hn}
L_{\bar g_n}h_n=F_n,
\end{equation}
with $\|F_n\|_Y\to0$. We will integrate this equation across the neck to relate the normal derivatives of $h_L$ and $h_R$ to the asymptotic behavior of $k$ on Kerr.

On the double cover, the coordinates $(t,z,\tau)$ extend into both ends and the asymptotic region of Kerr. By $\tau$-invariance, it suffices to integrate over the three-dimensional domain
    $$\Omega_n(R_1,d):=\{(t,z)\in X_\eps:|t|\le d,\ r\ge R_1\ell\},$$
where $R_1\ge R_0$ and $0<d<t_1$ are fixed independently of $n$. For large $n$, its boundary consists of two tori at $t=\pm d$ in the two ends and a sphere at $r=R_1\ell$ in the rescaled Kerr region.

\secmark{Step 1. An integral identity}
Our goal is to relate the boundary fluxes across the two tori and the inner sphere by writing \eqref{eqn:equation for hn} in divergence form, up to an error whose normalized integral tends to zero. Since $J$ interchanges the two ends, the sum $h'_L(T_*)+h'_R(T_*)$ is $J$-invariant and hence diagonal in the coordinate $(t,z,\tau)$. It therefore suffices to consider the diagonal components of \eqref{eqn:equation for hn}.

Write $\sigma=\bar g_n-g_0$ and let $A_n$ be the matrix of $\bar g_n$ in the coordinate frame
$$(e_0,e_1,e_2,e_3)=(\partial_t,\partial_{\operatorname{Re}z},\partial_{\operatorname{Im}z},\partial_\tau).$$
Then $e_i^o=\sum_{j=0}^3(A_n^{-1/2})_{ji}e_j$ form a $\bar g_n$-orthonormal frame. We denote by $h_n^o$ and $F_n^o$ the matrices of $h_n$ and $F_n$ in this frame. Since $D_n$ is diagonal, $[A,D_n]_{ii}=0$ for any matrix $A$. Writing $(\omega_a)_{ij}=\bar g_n(\nabla_{e_a}e_j^o,e_i^o)$, we have
$$(\nabla_{e_a}h_n)^o=\partial_a h_n^o+[\omega_a,h_n^o].$$
Differentiating once more and using $[\partial_a\omega_a,D_n]_{ii}=0$, we obtain
$$(\nabla^*\nabla h_n)^o_{ii}=-\Delta_{g_0}(h_n^o)_{ii}+O(w^{7/4}\rho^{-2}).$$

Throughout $\Omega_n(R_1,d)$, we have
$$|\sigma|_{2,\beta;p}\le Cw(p),\qquad |h_n^o-D_n|_{2,\beta;p}\le Cw(p)^{3/4}.$$ Expanding the curvature tensor of $\bar g_n=g_0+\sigma$ at $g_0$ and using the above estimates, we obtain
$$-2(\mathring R_{\bar g_n}h_n)^o_{ii}=\sum_{j=0}^3(D_n)_{jj}(\partial_j^2\sigma_{ii}+\partial_i^2\sigma_{jj}-2\partial_i\partial_j\sigma_{ij})+O(w^{7/4}\rho^{-2}).$$
Combining this with the expansion of $(\nabla^*\nabla h_n)^o_{ii}$ and writing the resulting expression in divergence form, we obtain
$$(F_n^o)_{ii}=\operatorname{div}_0\mathcal P_i+O(w^{7/4}\rho^{-2}),\qquad i=0,1,2,3,$$
where, writing $d_{n,j}=(D_n)_{jj}$, the vector field $\mathcal P_i$ on $\Omega_n(R_1,d)$ has components
$$\mathcal P_i^a=-\partial_a(h_n^o)_{ii}+d_{n,a}\partial_a\sigma_{ii}+\delta_{ai}\sum_{j=0}^3d_{n,j}(\partial_i\sigma_{jj}-2\partial_j\sigma_{ij}),\qquad 0\le a\le2.$$

We define the normalized fluxes across the inner sphere and the two outer tori by
$$I_{n,i}(R_1)=\frac1{\eps^2}\int_{r=R_1\ell}\langle\mathcal P_i,\partial_r\rangle_0 dA_0,\qquad O_{n,i}(d)=\frac1{\eps^2}\sum_{\eta=\pm1}\int_{t=\eta d}\eta\mathcal P_i^0 dA_0.$$ 
By the divergence theorem,
$$O_{n,i}(d)-I_{n,i}(R_1)=\frac1{\eps^2}\int_{\Omega_n(R_1,d)}\operatorname{div}_0\mathcal P_i dV_0.$$
Since $w\le C(R_1^{-1}+\eps+d)$ on $\Omega_n(R_1,d)$, applying \eqref{eqn:weight-integral} with $\delta=3/4$ gives
$$\frac1{\eps^2}\int_{\Omega_n(R_1,d)}{w^{7/4}}\rho^{-2}dV_0\le C(R_1^{-3/4}+\eps^{3/4}+d^{3/4}).$$
Moreover, by $\tau$-invariance and the integral term in the definition of the $Y$-norm,
$$\frac1{\eps^2}\int_{\Omega_n(R_1,d)}|F_n|_{\bar g_n}dV_0\le C\|F_n\|_Y.$$
Combining these estimates, we obtain
$$|O_n(d)-I_n(R_1)|\le C\big(\|F_n\|_Y+R_1^{-3/4}+\eps^{3/4}+d^{3/4}\big),$$
where $I_n(R_1)$ and $O_n(d)$ are the diagonal matrices with entries $I_{n,i}(R_1)$ and $O_{n,i}(d)$, respectively.

\secmark{Step 2. The contribution from the two ends}
For fixed $d>0$ and sufficiently large $n$, the two tori at $t=\pm d$ lie in the two ends. Since $\sigma$ depends only on $t$ there, we have
$$\mathcal P_i^0=-\partial_t(h_n^o)_{ii}+d_{n,0}\partial_t\sigma_{ii}+\delta_{i0}\partial_t(\langle D_n,\sigma\rangle-2d_{n,0}\sigma_{00}).$$
The orthonormal frame $\{e_i^o\}$ is parallel along the $s$-coordinate lines. Moreover, by \eqref{eqn:identification neck and ends}, at $t=\eta d$ we have
$$-\eta\partial_t=\left(1-\frac{\alpha d}{2}\right)\partial_s.$$
Thus, by the convergence of $h_n$ on the two ends,
$$\lim_{d\to0}\lim_{n\to\infty}\frac1{\eps^2}\sum_{\eta=\pm1}\int_{t=\eta d}-\eta\partial_t(h_n^o)_{ii}dA_0=(h'_L(T_*)+h'_R(T_*))_{ii}.$$
By the matching conditions \eqref{eqn:matching ends}, we have
$$\sigma=-\alpha|t|Q+2\alpha t(P_L-P_R)+O(t^2),$$
and hence
$$\partial_t\sigma|_{t=d}-\partial_t\sigma|_{t=-d}=-2\alpha Q+O(d).$$
Since $D_n\to D$, the last two terms in $\mathcal P_i^0$ therefore contribute
$$-2\alpha\big(d_0Q+(\langle Q,D\rangle-2d_0)dt^2\big)$$
to the limiting outer flux. Recalling that $S=2dt^2-Q$, we conclude that
$$\lim_{d\to0}\lim_{n\to\infty}O_n(d)=h'_L(T_*)+h'_R(T_*)-\alpha\langle Q,D\rangle Q+\alpha\langle S,D\rangle S.$$

\secmark{Step 3. The contribution from Kerr}
By Proposition \ref{prop:analytic-kerr}, we have
    $$k=d_3g_*+\mathcal L_Zg_*+O_\infty(R^{-2}),\qquad Z=\nabla_{g_*}(P_D+c_DR).$$
On the unscaled Kerr end, write $(x^0,x^1,x^2,x^3)=(t,\operatorname{Re}z,\operatorname{Im}z,\tau)$ and denote by
    $$\nu=\partial_R=\sum_{i=0}^2\frac{x^i}{R}\partial_{x^i}$$
the radial unit vector with respect to $g_0$. Thus $\nu_i=x^i/R$ for $i=0,1,2$ and $\nu_3=0$. Set $d_i=D_{ii}$ and
    $$C_i=\langle Q,D\rangle-2d_i,\qquad i=0,1,2,\qquad C_3=0.$$
Since $g_*=g_0+2R^{-1}Q+O_\infty(R^{-2})$, we obtain
$$Z^i=\frac12(d_i-d_3)x^i+\frac12 C_i\nu_i+O_\infty(R^{-1}),\qquad i=0,1,2.$$
Denote by $k^o$ the matrix of $k$ in the $g_*$-orthonormal frame constructed as in \textbf{Step 1}. Then we have
    $$\begin{aligned}
(k^o)_{ii}&=d_3+2\partial_i Z^i-\frac{2Q_{ii}}{R^2}\langle Z,\nu\rangle_0+O_\infty(R^{-2})\\
&=d_i+\frac{Q_{ii}}{R}\big(d_3-\langle D\nu,\nu\rangle\big)+\frac{C_i}{R}(1-\nu_i^2)+O_\infty(R^{-2}).
\end{aligned}$$
Under the rescaling $r=\ell R$, the sphere $r=R_1\ell$ corresponds to $R=R_1$. By the convergence of $\ell^{-2}h_n$ to $k$ on Kerr and the formula for $\mathcal P_i$ in \textbf{Step 1}, we obtain on this sphere
$$\begin{aligned}
\lim_{n\to\infty}\ell\langle\mathcal P_i,\nu\rangle_0
&=-\left.\partial_R(k^o)_{ii}\right|_{R=R_1}-\frac{2}{R_1^2}\big(Q_{ii}\langle D\nu,\nu\rangle+C_i\nu_i^2\big)+O(R_1^{-3})\\
&=\frac1{R_1^2}\big(Q_{ii}(d_3-3\langle D\nu,\nu\rangle)+C_i(1-3\nu_i^2)\big)+O(R_1^{-3}).
\end{aligned}$$
By integrating over the sphere we get
    $$\lim_{n\to\infty}I_n(R_1)=-\alpha\langle Q,D\rangle Q+O(R_1^{-1}).$$
Combining this with \textbf{Steps 1} and \textbf{Step 2}, we conclude that
    $$0=\lim_{\substack{R_1\to\infty\\d\to0}}\lim_{n\to\infty}\big(O_n(d)-I_n(R_1)\big)=h'_L(T_*)+h'_R(T_*)+\alpha\langle S,D\rangle S.$$
This proves Proposition \ref{prop:analytic-match}.

\subsection{Proof of Proposition \ref{prop:analytic-ends}}
We first show that $h_L$ and $h_R$ are trace-free. Since $J$ interchanges the two ends and preserves $s$, we may write
$$f(s)=\tr_{g_{\mathcal E}}h_L=\tr_{g_{\mathcal E}}h_R.$$
By the smoothness at $s=0$ we get $f'(0)=0$. Taking the trace of \eqref{eqn:matching} and using $\tr_{g_0}S=0$, we obtain $2f'(T_*)=0$. Since $\Ric_{g_{\mathcal E}}=3g_{\mathcal E}$, taking the trace of \eqref{eqn:L limit equation} it follows that
$$-f''-Hf'=6f,\qquad H=(\log(ab^2))'=3\cot(3s).$$
Differentiating this equation and integrating by parts, we obtain
$$\int_0^{T_*}\big((f'')^2+(-H'-6)(f')^2\big)ab^2 ds=0.$$
Since $-H'=9/\sin^2(3s)\ge9$, we have $f'=0$ and hence $f=0$.

Let $h$ denote either $h_L$ or $h_R$ and $\nabla$ the Levi-Civita connection of $g_{\mathcal E}$. For $s>0$ the orthonormal frame
$$E_0=\partial_s,\qquad E_1=a^{-1}\partial_\theta,\qquad E_2=b^{-1}\partial_y,\qquad E_3=b^{-1}\partial_\tau$$
satisfies $\nabla_{E_0}E_i=0$ for $0\le i\le3$. Write $h'=\nabla_{E_0}h$. Taking the inner product of $L_{g_{\mathcal E}}h=0$ with $h$ and integrating by parts, using $a(0)=0$ and $b(T_*)=1$, we obtain
\begin{equation}\label{eqn:DtoN non-negative}
\int_0^{T_*}\big(|h'|^2+\mathcal Q(h)\big)ab^2 ds=a(T_*)\langle h'(T_*),h(T_*)\rangle,
\end{equation}
where
$$\mathcal Q(h)=\sum_{i=1}^3|\nabla_{E_i}h|^2-2\langle\mathring R_{g_{\mathcal E}}(h),h\rangle.$$
Regard $h$ as a symmetric endomorphism in this frame and set
$$u=a'/a,\qquad v=b'/b,\qquad H=u+2v,\qquad A=\diag(-H,u,v,v).$$
We claim that
\begin{equation}\label{eqn:sum of square}
\mathcal Q(h)=|[A,h]|^2+2\langle A,h\rangle^2+24|h(E_0)|^2.
\end{equation}
Write $(u_0,u_1,u_2,u_3)=(-H,u,v,v)$, $h_{ij}=h(E_i,E_j)$ and $M_{ij}=h_{ii}h_{jj}-h_{ij}^2$. For $1\le i,j\le3$ we have
$$\nabla_{E_i}E_0=u_iE_i,\qquad \nabla_{E_i}E_j=-\delta_{ij}u_iE_0.$$
Since the components of $h$ depend only on $s$, it follows that
$$|\nabla_{E_i}h|^2=2u_i^2\big(|h(E_0)|^2+|h(E_i)|^2-2M_{0i}\big),\qquad 1\le i\le3.$$
By the Gauss and Codazzi equations and the Einstein equation, the curvature operator is diagonal in the basis $E_i\wedge E_j$, with sectional curvatures
$$K_{ij}=-u_i u_j\quad(1\le i<j\le3),\qquad K_{0i}=3+Hu_i-u_i^2\quad(1\le i\le3).$$
Using $\sum_{i=1}^3K_{0i}=3$ and $\tr h=0$, we obtain
$$\sum_{i=1}^3u_i^2-H^2=6,\qquad \sum_{i=1}^3M_{0i}=-|h(E_0)|^2.$$
Substituting into the definition of $\mathcal Q$, we find
$$\begin{aligned}
\mathcal Q(h)&=\sum_{i=1}^3|\nabla_{E_i}h|^2-4\sum_{0\le i<j\le3}K_{ij}M_{ij}\\
&=2\sum_{i=0}^3u_i^2|h(E_i)|^2+4\sum_{0\le i<j\le3}u_i u_j M_{ij}+24|h(E_0)|^2.
\end{aligned}$$
The first two terms in the last line equal $|[A,h]|^2+2\langle A,h\rangle^2$. This proves \eqref{eqn:sum of square}.

Adding \eqref{eqn:DtoN non-negative} on the two ends and using $h_L(T_*)=h_R(T_*)=D$ and \eqref{eqn:matching}, we obtain
$$0\le\sum_{j=L,R}\int_0^{T_*}\big(|h'_j|^2+\mathcal Q(h_j)\big)ab^2 ds=-\alpha a(T_*)\langle S,D\rangle^2\le0.$$
Thus on each end $h'=0$, $h(E_0)=0$, $[A,h]=0$ and $\langle A,h\rangle=0$. Since $\tr h=0$, we have
$$(u-v)h_{11}=\langle A,h\rangle=0,\qquad (u-v)h_{1i}=[A,h]_{1i}=0\quad(i=2,3).$$
As $u-v=3/\sin(3s)>0$, we see $h(E_1)=0$. Since $h'=0$ and the frame $\{E_i\}$ is parallel along the $s$-coordinate lines, the components $h_{ij}$ are constant. Recalling that $E_2=b^{-1}\partial_y$ and $E_3=b^{-1}\partial_\tau$, we obtain $h=b^2C$ for some constant trace-free symmetric two-tensor $C$ on the $(y,\tau)$-plane. At $s=T_*$, the two meridian directions correspond to $e_L$ and $e_R$ by \eqref{eqn:identification neck and ends}. Thus $D$ annihilates $\partial_t$ and the entire $z$-plane, so $D$ is a multiple of $d\tau^2$. Since $\tr_{g_0}D=0$, we have $D=0$. Finally, $h'_L=h'_R=0$ and $h_L(T_*)=h_R(T_*)=0$ imply $h_L=h_R=0$.

\subsection{Proof of Proposition \ref{prop:analytic-scales}}
We argue by rescaling on local covers (see \cite[Sections 4.3 and 5.3]{SZ}). Suppose the conclusion fails. For a subsequence, choose $p_n$ in the intermediate regions and a fixed component $u_n=(h_n-D_n)_{ij}$ in the flat coordinates such that
$$w_n^{-3/4}|u_n(p_n)|\ge c>0,\qquad \rho_n=\rho(p_n),\qquad w_n=w(p_n).$$
Since $k=h_L=h_R=0$ and $D_n\to0$, it follows from local convergence on Kerr and the two ends that $\ell/\rho_n\to0$ and $\rho_n\to0$. So $w_n\le C(\rho_n+\ell/\rho_n)\to0$.

On the double cover, $u_n$ depends only on $(t,z)$. Notice that $\|h_n\|_X=1$ and $\|F_n\|_Y\to0$.  Since $D_n$ is constant and $|\bar g_n-g_0|_{2,\beta;p}\le Cw$, we see that
$$|u_n|_{2,\beta;p}\le Cw^{3/4},\qquad \rho^2|\Delta_{\R^3}u_n|\le\rho^2|(F_n)_{ij}|+Cw|h_n|_{2,\beta;p}\le Cw.$$
For the scales $\lambda_n$ chosen below, we will denote $\widetilde u_n(t,z)=w_n^{-3/4}u_n(\lambda_nt,\lambda_nz)$. On each compact subset of the limiting domain, it holds that $\rho(\lambda_nt,\lambda_nz)\ge C^{-1}\lambda_n$ and $w(\lambda_nt,\lambda_nz)\le Cw_n$. Hence $\widetilde u_n$ are locally bounded in $C^{2,\beta}$ and $\Delta_{\R^3}\widetilde u_n=O(w_n^{1/4})$. Passing to a subsequence, we obtain a harmonic limit $u$ in $C^2_{\mathrm{loc}}$.

If $\rho_n/\eps\to0$, then we  take $\lambda_n=\rho_n$ and the rescaled $z$-periods tend to infinity. Since $\rho_n^2/\ell\to0$, we have $|u(t,z)|\le C|(t,z)|^{-3/4}$ on $\R^3\setminus\{0\}$. Then the singularity is removable and since $u$ decays at infinity we obtain $u=0$.

If $\rho_n/\eps$ tends to a positive finite limit, we take $\lambda_n=\eps$. On $(\R\times\mathbb T^2)\setminus\{(0,0)\}$ we have $|u|\le C(r+r^{-1})^{3/4}$, where $\mathbb T^2=\R^2/\Z^2$ and $r$ is the distance to the origin. After removing the singularity, the lift of $u$ to $\R^3$ is harmonic with sublinear growth and hence is a constant. By the definition of $D_n$, each $\widetilde u_n$ has zero average over $\{1<|t|<2\}\times\mathbb T^2$, so $u=0$.

If $\rho_n/\eps\to\infty$, we take $\lambda_n=\rho_n$ and unwrap the $z$-periods. Since the rescaled periods tend to zero, $u$ is independent of $z$. Thus $u''=0$ and $|u(t)|\le C|t|^{3/4}$ for $t\ne0$. The bounds at zero and infinity then force $u=0$ on each half-line.

Since $C^{-1}\le r(p_n)/\lambda_n\le C$, the nearest lifts of the rescaled points to the origin stay in a compact subset of the limiting domain. This contradicts the lower bound at $p_n$.

\section{The case \texorpdfstring{$T<T_*$}{T< T*}}\label{sec:small-diameter}

We now prove Theorem~\ref{thm:main} for $0<T<T_*$ by modifying the gluing construction in Section \ref{sec:T=T*}.
We shall use the same Kerr space and the same family of metrics on the two ends.
The main difference is that we now allow the conformal structure of the two-torus in the neck to degenerate, so that its two periods are of very different orders.
Between these two scales we insert a Ricci-flat \emph{Kasner metric}.
The key observation is that although the quadratic terms in the Einstein equation are small, their integral over this logarithmically long region contributes to the first order matching condition.
This allows us to vary the angle between the two meridians and hence prescribe the length of the limiting interval.

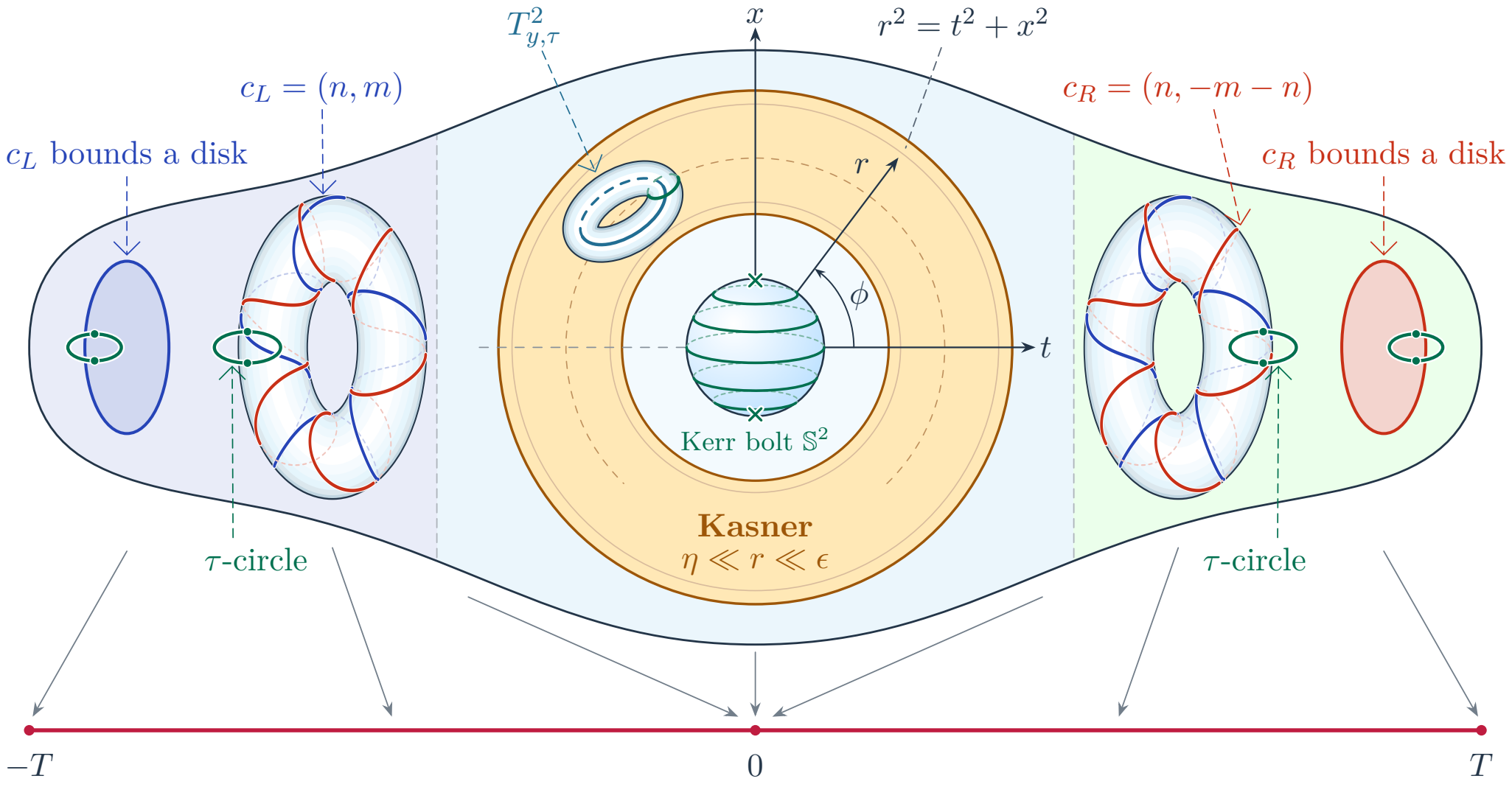
\begin{figure}[htbp]
\centering
\definecolor{kkLeft}{RGB}{38,68,183}%
\definecolor{kkRight}{RGB}{200,48,23}%
\definecolor{kkTau}{RGB}{0,112,79}%
\definecolor{kkInterval}{RGB}{191,28,64}%
\definecolor{kkInk}{RGB}{35,53,72}%
\definecolor{kkNeck}{RGB}{235,246,252}%
\definecolor{kkGold}{RGB}{157,86,8}%
\definecolor{kkAmber}{RGB}{255,232,182}%
\definecolor{kkWater}{RGB}{34,110,147}%
\newsavebox{\kkTorusBox}%
\sbox{\kkTorusBox}{%
\begin{tikzpicture}[line cap=round,line join=round]
  \path[use as bounding box] (-1.09,-1.42) rectangle (1.09,1.42);
  \foreach \wdth/\tone in {.802/kkInk,.77/kkWater!28,.718/kkWater!16,.62/cyan!9,.49/cyan!6,.34/cyan!3,.16/white}
    \draw[\tone,line width=\wdth cm] (0,0) ellipse (.68 and 1);
  \newcommand{\kkSlope}[3]{%
    \def\kkU{.68*(1+.385*cos(#2*\ang-65))*cos(\ang)-.28229*sin(#2*\ang-65)}%
    \def\kkV{(1+.385*cos(#2*\ang-65))*sin(\ang)}%
    \draw[#1!28,line width=.42pt,dash pattern=on 1.1pt off 1.2pt]
      plot[smooth,variable=\ang,domain=0:360,samples=361] ({\kkU},{\kkV});
    \foreach \first/\last/\pts in {#3}
      \draw[#1,line width=.88pt,preaction={draw=white,line width=1.36pt}]
        plot[smooth,variable=\ang,domain=\first:\last,samples=\pts] ({\kkU},{\kkV});
  }
  \kkSlope{kkLeft}{5}{3.580/41.189/62,83.637/127.677/72,166.265/201.999/59,235.308/265.885/51,295.948/328.482/54}
  \kkSlope{kkRight}{-6}{26.497/54.508/56,80.797/106.352/51,133.103/161.559/57,191.402/222.773/62,256.873/292.970/71,326.140/357.020/61}
\end{tikzpicture}}%
\resizebox{.85\linewidth}{!}{%
\begin{tikzpicture}[line cap=round,line join=round,text=kkInk,
  every node/.style={inner sep=1.2pt},
  guide/.style={densely dashed,line width=.42pt,-{Straight Barb[length=1.55mm]}},
  axis/.style={kkInk,line width=.56pt,-{Stealth[length=1.7mm]}},
  down/.style={kkInk!64,line width=.44pt,-{Stealth[length=1.68mm]}}]
  \def\kkOutline{(0,3.50)
    .. controls (2.15,3.50) and (3.20,2.53) .. (5.32,2.00)
    .. controls (6.85,1.61) and (8.55,1.73) .. (8.55,0)
    .. controls (8.55,-1.73) and (6.85,-1.61) .. (5.32,-2.00)
    .. controls (3.20,-2.53) and (2.15,-3.50) .. (0,-3.50)
    .. controls (-2.15,-3.50) and (-3.20,-2.53) .. (-5.32,-2.00)
    .. controls (-6.85,-1.61) and (-8.55,-1.73) .. (-8.55,0)
    .. controls (-8.55,1.73) and (-6.85,1.61) .. (-5.32,2.00)
    .. controls (-3.20,2.53) and (-2.15,3.50) .. (0,3.50) -- cycle}
  \begin{scope}
    \clip \kkOutline;
    \fill[kkNeck] (-8.6,-3.6) rectangle (8.6,3.6);
    \fill[kkLeft!10] (-8.6,-3.6) rectangle (-3.75,3.6);
    \fill[green!8!white] (3.75,-3.6) rectangle (8.6,3.6);
    \foreach \side in {-1,1}
      \draw[kkInk!37,densely dashed,line width=.45pt] (3.75*\side,-2.65)--(3.75*\side,2.65);
  \end{scope}
  \draw[kkInk,line width=.69pt] \kkOutline;
  \foreach \side/\tone/\idx in {-1/kkLeft/L,1/kkRight/R}{
    \node[inner sep=0pt] at (\side*4.98,0) {\resizebox{2.25cm}{3.64cm}{\usebox{\kkTorusBox}}};
    \begin{scope}[shift={(\side*7.40,0)}]
      \filldraw[draw=\tone,fill=\tone!21,line width=1pt] (0,0) ellipse (.495 and 1.015);
      \node[text=\tone] at (0,2.27) {$c_{\idx}$ bounds a disk};
      \draw[guide,\tone] (0,2.01)--(0,1.08);
    \end{scope}
    \begin{scope}[xscale=\side]
      \foreach \pos/\rx/\ry in {5.98/.39/.185,7.78/.315/.158}{
        \draw[kkTau,line width=1.08pt,preaction={draw=white,line width=2.24pt}]
          (\pos,0) ellipse [x radius=\rx cm,y radius=\ry cm];
        \foreach \zeta in {-\ry,\ry}
          \filldraw[draw=white,line width=.42pt,fill=kkTau] (\pos,\zeta) circle (.052);
      }
      \node[text=kkTau] at (5.88,-2.49) {$\tau$-circle};
      \draw[guide,kkTau] (6.15,-2.24)--(6.16,-.215);
    \end{scope}
  }
  \node[text=kkLeft] at (-5.10,3.05) {$c_L=(n,m)$};
  \node[text=kkRight] at (5.10,3.05) {$c_R=(n,-m-n)$};
  \draw[guide,kkLeft] (-5.10,2.80)--(-5.09,1.80);
  \draw[guide,kkRight] (5.40,2.80)--(5.715,1.435);
  \filldraw[fill=kkAmber,draw=kkGold,line width=.85pt] (0,0) circle (3.025);
  \draw[kkGold!40,line width=.4pt] (0,0) circle (2.865);
  \draw[kkGold!40,line width=.4pt] (0,0) circle (1.71);
  \draw[kkGold!65,dash pattern=on 2.4pt off 2.7pt,line width=.41pt]
    (-46:2.23) arc[start angle=-46,end angle=226,radius=2.23];
  \filldraw[fill=cyan!4,draw=kkGold,line width=.8pt] (0,0) circle (1.57);
  \node[text=kkGold,font=\bfseries] at (0,-2.09) {Kasner};
  \node[text=kkGold] at (0,-2.53) {$\eta\ll r\ll\epsilon$};
  \draw[kkInk!55,dashed,line width=.42pt] (-3.25,0)--(0,0);
  \draw[axis] (0,0)--(3.30,0) node[right] {$t$};
  \draw[axis] (0,0)--(0,3.77) node[above] {$x$};
  \draw[axis] (0,0)--(53:2.80);
  \node at (2.45,3.82) {$r^2=t^2+x^2$};
  \draw[kkInk!75,densely dashed,line width=.44pt] (2.19,3.53)--(53:2.94);
  \draw[kkInk,line width=.48pt,-{Stealth[length=1.28mm]}] (1.16,0)
    arc[start angle=0,end angle=53,radius=1.16];
  \node at (26.5:1.364) {$\phi$};
  \node at (59.5:2.48) {$r$};
  \begin{scope}[shift={(-1.56,1.60)},rotate=32]
    \foreach \wdth/\tone in {.426/kkInk,.39/kkWater!36,.34/kkWater!19,.28/cyan!9,.15/white}
      \draw[\tone,line width=\wdth cm] (0,0) ellipse (.56 and .30);
    \draw[kkWater,line width=.86pt,dashed] (-.56,0) arc[start angle=180,end angle=0,x radius=.56,y radius=.30];
    \draw[kkWater,line width=1.10pt] (-.56,0) arc[start angle=180,end angle=360,x radius=.56,y radius=.30];
    \draw[kkTau!62,line width=.62pt,dashed] (.56,0) ellipse (.205 and .11);
    \draw[kkTau,line width=1.10pt] (.355,0) arc[start angle=180,end angle=360,x radius=.205,y radius=.11];
  \end{scope}
  \node[text=kkWater] at (-2.60,3.77) {$T^2_{y,\tau}$};
  \draw[guide,kkWater] (-2.51,3.49)--(-1.88,2.06);
  \begin{scope}[rotate=90]
    \def\kkRadius{.81}
    \begin{scope}
      \clip (0,0) circle (\kkRadius);
      \shade[inner color=white,outer color=cyan!55!blue!28] (.28,.26) circle (1.29);
    \end{scope}
    \draw[kkInk,line width=.64pt] (0,0) circle (\kkRadius);
    \foreach \lat in {-52,-26,0,26,52}{
      \pgfmathsetmacro{\kkOff}{\kkRadius*sin(\lat)*cos(13)}
      \pgfmathsetmacro{\kkH}{\kkRadius*cos(\lat)}
      \pgfmathsetmacro{\kkW}{\kkH*sin(13)}
      \pgfmathsetmacro{\kkRim}{acos(-tan(\lat)*tan(13))}
      \begin{scope}[shift={(\kkOff,0)}]
        \draw[kkTau!52,line width=.49pt,dash pattern=on 1.3pt off 1.25pt]
          (0,0) ellipse [x radius=\kkW cm,y radius=\kkH cm];
        \draw[kkTau,line width=.88pt]
          ({-\kkW*cos(\kkRim)},{\kkH*sin(\kkRim)})
          arc[start angle={180-\kkRim},end angle={180+\kkRim},x radius=\kkW cm,y radius=\kkH cm];
      \end{scope}
    }
    \foreach \side in {-1,1}{
      \begin{scope}[shift={({\side*\kkRadius*cos(13)},0)}]
        \draw[kkTau,line width=.84pt,preaction={draw=white,line width=2.05pt}]
          (-.07,-.07)--(.07,.07) (-.07,.07)--(.07,-.07);
      \end{scope}
    }
  \end{scope}
  \node[font=\footnotesize,text=kkTau] at (0,-1.08) {Kerr bolt $\mathbb S^2$};
  \foreach \side in {-1,1}{
    \draw[down] (7.40*\side,-2.40)--(8.51*\side,-4.35);
    \draw[down] (4.98*\side,-2.36)--(4.28*\side,-4.35);
    \draw[down] (3.38*\side,-2.94)--(.20*\side,-4.35);
  }
  \draw[down] (0,-3.59)--(0,-4.35);
  \draw[kkInterval,line width=1.35pt] (-8.55,-4.51)--(8.55,-4.51);
  \foreach \pos/\sym in {-8.55/{-T},0/{0},8.55/{T}}{
    \fill[kkInterval] (\pos,-4.51) circle (.062);
    \node[anchor=base] at (\pos,-5.05) {$\sym$};
  }
\end{tikzpicture}}%
\caption{Collapsing behavior when $T<T_*$
}
\label{fig:kasner-collapse}
\end{figure}

\subsection{The  building blocks}
\label{subsec:building blocks for second construction}

We fix $0<T<T_*$. As in Section \ref{subsec:building blocks for first construction}, we first describe the building blocks, leaving the parameters to be determined by the gluing construction. Throughout this section we write $z=x+iy$ and use $(s,\theta,y_j,\tau)$ in place of $(s,\theta,y,\tau)$ on the end $j=L,R$. All constants below may depend on $T$.

\secmark{(1). The Kerr space}
We use the same Kerr metric $g_*$ as in Section \ref{subsec:building blocks for first construction}, rescaled to $\ell^2g_*$. In terms of the unscaled Kerr coordinates $(t,z,\tau)$, we define
$$(\hat t,\hat x+i\hat y,\hat\tau)=\ell(t,z,\tau),\qquad \hat r=\sqrt{\hat t^2+\hat x^2+\hat y^2}=\ell R.$$
In these coordinates the generator of the quotient at infinity is
$$(\hat t,\hat x,\hat y,\hat\tau)\longmapsto(\hat t,-\hat x,-\hat y,\hat\tau+L\ell),$$
and the asymptotic expansion of the rescaled Kerr metric is given by
$$\ell^2g_*=\hat g_0+\frac{2\ell}{\hat r}\hat Q+O_\infty(\ell^2\hat r^{-2}),$$
where
\begin{equation}\label{eqn:hat g_0 and hat Q}
\hat g_0=d\hat t^2+d\hat x^2+d\hat y^2+d\hat\tau^2,\qquad \hat Q=d\hat t^2+d\hat x^2+d\hat y^2-d\hat\tau^2.
\end{equation}

\secmark{(2). The two ends}
For $j=L,R$, we take a copy of $D_T^2\times\R^2$ with coordinates $(s,\theta,y_j,\tau)$ and the positive Einstein metric
\begin{equation}\label{eqn:short-end-metric}
    g_{\mathcal E}=ds^2+a(s)^2d\theta^2+b(s)^2(dy_j^2+d\tau^2),
\end{equation}
where $a,b$ are given by \eqref{eqn:a and b} for the prescribed value of $T$. In particular, $b(T)=1$. As in Section \ref{subsec:building blocks for first construction}, we denote by $B=2\pi a(T)$ the length of a meridian at $s=T$. We will choose the quotients of the two copies so that under the gluing maps the two meridians correspond to primitive vectors of $\Gamma$ of length $B$.

\secmark{(3). The neck}
As in Section \ref{subsec:building blocks for first construction}, we work on $\R\times(\R^2/\Gamma)\times S^1$ with coordinates $(t,x,y,\tau)$ and the flat metric $g_0$ given by \eqref{eqn:g_0 and Q}. The period of $\tau$ will be determined by the gluing with Kerr. We replace the square lattice $\eps\Z^2$ by
\begin{equation}\label{eqn:short-lattice}
\Gamma=\Z(\eps,\eta/2)+\Z(0,\eta),
\end{equation}
where $0<\eta\ll\eps$ are parameters to be determined below. In particular, $x$ is well defined modulo $\eps\Z$ and the period in the $y$ direction is $\eta$. We denote by $r$ the distance with respect to $g_0$ to the two-torus $\{t=x=0\}$. Thus $r^2=t^2+x^2$ for each point in $\R\times(\R^2/\Gamma)\times S^1$, where we take the shortest representative of $x$ modulo $\eps\Z$.

We divide the neck into three regions. In the inner and outer regions we perturb the flat metric using two different Green functions. Both Green functions have logarithmic behavior for $\eta\ll r\ll\eps$, where we match the two perturbations using a  Kasner metric.

\smallskip
\noindent\emph{The inner region.}
For $r<\eps/2$ we can take the unique lift of $x$ with $|x|<\eps/2$, so the only remaining identification in the $z$-plane is $y\mapsto y+\eta$. To glue in Kerr, we introduce new coordinates on the neck by
\begin{equation}\label{eqn:short-rescaled-coordinates}
\hat t=e^{f_-}t,\qquad \hat x=e^{f_-}x,\qquad \hat y=e^{u_-}y,\qquad \hat\tau=e^{v_-}\tau,
\end{equation}
where the constants $f_-,u_-,v_-$ will be determined later in  \eqref{eqn:short-scaling-factors}. Thus the period of $\hat y$ is $\hat\eta=e^{u_-}\eta$. Since the period of $\hat\tau$ on the rescaled Kerr space is $2L\ell$, we take the period of $\tau$ on the neck to be $2L\ell e^{-v_-}$. We will identify the neck with the rescaled Kerr space on their overlap by the identity map in the hatted coordinates. 

On $\R^2\times(\R/\hat\eta\Z)$ with coordinates $(\hat t,\hat x,\hat y)$ we take a Green function $U$ satisfying
$$\Delta U=-8\pi\ell\delta_0$$
with pole at the origin $(0,0,0)$ and at most logarithmic growth at infinity. Such a function is unique up to an additive constant, which will be determined by matching with the Kasner metric. Near the origin $U$ has singularity $2\ell/\hat r$, where $\hat r$ is the distance to the origin and we use the shortest representative of $\hat y$ in defining $\hat r$. Averaging the equation in $\hat y$, we obtain
\begin{equation}\label{eqn:short-inner-average}
\frac1{\hat\eta}\int_0^{\hat\eta}U d\hat y=-\frac{4\ell}{\hat\eta}\log\sqrt{\hat t^2+\hat x^2}+C
\end{equation}
where $C$ is a constant. All nonconstant Fourier modes decay exponentially in $\sqrt{\hat t^2+\hat x^2}/\hat\eta$. Taking the product of $\R^2\times(\R/\hat\eta\Z)$ with the $\hat\tau$-circle of period $2L\ell$, we define
\begin{equation}\label{eqn:short-inner-metric}
g_{\rm in}:=\hat g_0+U\hat Q.
\end{equation}

\smallskip
\noindent\emph{The outer region.}  Since the metrics on the two ends are independent of $y$ in the neck coordinates, we seek a perturbation of $g_0$ with the same property. The quotient of $\R^2/\Gamma$ by the $y$-circle is $\R/\eps\Z$. We take the Green function on $\R\times(\R/\eps\Z)$ given by
$$U_{\rm out}=-\frac{\eps}{\pi}\log\left|2\sinh\frac{\pi(t+ix)}{\eps}\right|.$$
Its average in $x$ is $-|t|$, and for $r\ll\eps$ we have
\begin{equation}\label{eqn:short-outer-expansion}
U_{\rm out}=-\frac{\eps}{\pi}\log\frac{2\pi r}{\eps}+O_\infty(r^2/\eps).
\end{equation}
Since the two meridian directions will be chosen to be symmetric about the $x$-axis (see \eqref{eqn:short-meridian-directions}), we expect the first order terms in the diagonal components are proportional to $|t|$, while the $xy$-component is proportional to $t$.
Thus we only need to replace $-|t|$ by a suitable harmonic function. 
We therefore seek a metric of the form
\begin{equation}\label{eqn:short-outer-metric}
g_{\rm out}=g_0+U_{\rm out}M+tN,
\end{equation}
where $M$ is a constant diagonal matrix and $N$ is a constant multiple of $dx\otimes dy+dy\otimes dx$.  Since
$$B_{g_0}(U_{\rm out}M+tN)=\left(\frac12(\tr M)\Id-M\right)dU_{\rm out},$$
the Bianchi gauge condition $B_{g_0}(U_{\rm out}M+tN)=0$ is equivalent to
$$M_{tt}=M_{xx}=\frac12\tr M.$$
Thus in the coordinate order $(t,x,y,\tau)$ we write
\begin{equation}\label{eqn:M}
    M=\diag(\gamma,\gamma,\alpha,-\alpha),
\end{equation}
where $\alpha$ and $\gamma$ are constants to be determined in \eqref{eqn:short-parameters} by matching with the two ends. Away from the poles of $U$ and $U_{\rm out}$, respectively, we have
$$D\Ric_{\hat g_0}(U\hat Q)=0,\qquad D\Ric_{g_0}(U_{\rm out}M+tN)=0.$$
On the neck we take the quotient by the free involution
\begin{equation}\label{eqn:short-neck-involution}
    (t,x,y,\tau)\longmapsto(t,-x,-y,\tau+L\ell e^{-v_-}).
\end{equation}
By \eqref{eqn:short-rescaled-coordinates}, in the hatted coordinates this involution is given by
$$(\hat t,\hat x,\hat y,\hat\tau)\longmapsto(\hat t,-\hat x,-\hat y,\hat\tau+L\ell),$$
which agrees with the identification on the rescaled Kerr space. Both $g_{\rm in}$ and $g_{\rm out}$ are invariant under this involution and hence descend to the quotient.

\

\noindent\emph{The Kasner region.}
On the intermediate scales $\eta\ll r\ll\eps$, the leading terms of both the inner and outer metrics depend only on $r$.
Thus we expect an additional approximate rotational symmetry in the $(t,x)$-plane.
Writing $(r,\phi)$ for the polar coordinates on this plane, we are led to seek a Ricci-flat metric invariant under translations in $\phi,y,\tau$.
Such metrics belong to the Kasner family (see \cite[(5.11)--(5.12)]{LSsurvey}).

On the annulus $\eta\le r\le\eps/4$, we introduce the coordinates
    $$\sigma=\log\frac{2\pi r}{\eps},\qquad t+ix=re^{i\phi}.$$
We seek a Ricci-flat metric of the form
\begin{equation}\label{eqn:short-kasner-metric}
    g_{\rm rad}=e^{2f}(dt^2+dx^2)+e^{2u}dy^2+e^{2v}d\tau^2,
\end{equation}
where $f,u,v$ are functions of $\sigma$. This is a Kasner metric which is radial in $r$, angular in $\phi,y,\tau$. Since
    $$e^{2f}(dt^2+dx^2)=\left(\frac{\eps}{2\pi}\right)^2e^{2(f+\sigma)}(d\sigma^2+d\phi^2),$$
we set
    $$F=(f+\sigma,u,v),\qquad p=e^{u+v}.$$
The Ricci-flat equation for \eqref{eqn:short-kasner-metric} is equivalent to
\begin{align}
&(pF')'=0, \label{eqn:short-kasner-ode-1}\\
&(f'+1)(u'+v')+u'v'=0.\label{eqn:short-kasner-ode-2}
\end{align}
We impose the initial conditions
$$F(0)=0,\qquad F'(0)=(k_1,k_2,k_3),$$
where $k_1,k_2,k_3$ are constants. The condition $F(0)=0$ gives $g_{\rm rad}=g_0$ at $r=\eps/(2\pi)$. The equation \eqref{eqn:short-kasner-ode-1} gives
$$pF'=(k_1,k_2,k_3),\qquad p'=p(u'+v')=k_2+k_3,$$
and \eqref{eqn:short-kasner-ode-2} is equivalent to
$$k_1(k_2+k_3)+k_2k_3=0.$$
We assume $k_1+k_2>0$ and $k_2\ne0$. Then $k_3$ is determined by $k_1,k_2$, and we set
\begin{equation}\label{eqn:short-kasner-delta}
\delta=k_2+k_3=\frac{k_2^2}{k_1+k_2}.
\end{equation}
Since $p(0)=1$, integrating gives
\begin{equation}\label{eqn:short-kasner-solution}
p=1+\delta\sigma,\qquad F=\frac{\log(1+\delta\sigma)}{\delta}(k_1,k_2,k_3).
\end{equation}
We will determine $k_1,k_2$ by matching with $g_{\rm out}$.
Notice that in the geodesic coordinate $s=re^fp/(k_1+\delta)$, the metric $g_{\rm rad}$ is locally given by the standard Kasner metric with exponents $(k_1,k_2,k_3)/(k_1+\delta)$ (see \cite[(5.11)--(5.12)]{LSsurvey}).

\subsection{The gluing construction}
\label{subsec:gluing construction for second construction}

We now determine the parameters left unspecified in Section~\ref{subsec:building blocks for second construction} by matching the metrics on the overlap regions. This will in particular determine the asymptotic relation between $\eps$ and $\eta$, which we will use to choose the lattice $\Gamma$ and the quotients of the two ends.
    The following diagram illustrates the gluing construction along the $t$-axis.

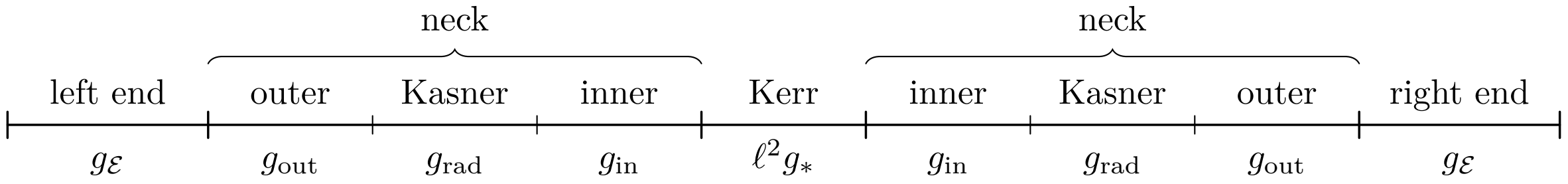
\begin{center}
\begin{tikzpicture}[x=.103\linewidth,y=1cm,line cap=round,font=\small]
  \draw[line width=.65pt] (-4.72,0) -- (4.72,0);
  \foreach \x in {-4.72,-3.5,-.5,.5,3.5,4.72}
    \draw[line width=.65pt] (\x,-.13) -- (\x,.13);
  \foreach \x in {-2.5,-1.5,1.5,2.5}
    \draw (\x,-.09) -- (\x,.09);
  \foreach \x/\region/\metric in {
    -4.11/{left end}/{g_{\mathcal E}},
    -3/outer/{g_{\rm out}},
    -2/Kasner/{g_{\rm rad}},
    -1/inner/{g_{\rm in}},
     0/Kerr/{\ell^2g_*},
     1/inner/{g_{\rm in}},
     2/Kasner/{g_{\rm rad}},
     3/outer/{g_{\rm out}},
     4.11/{right end}/{g_{\mathcal E}}}{
    \node[anchor=base] at (\x,.21) {\region};
    \node[anchor=base] at (\x,-.43) {$\metric$};
  }
  \foreach \x in {-2,2}{
    \draw[decorate,decoration={brace,amplitude=4pt}]
      (\x-1.5,.61) -- (\x+1.5,.61);
    \node[anchor=base] at (\x,.94) {neck};
  }
\end{tikzpicture}
\end{center}

\secmark{Gluing the two ends to the outer region}
We match $g_{\mathcal E}$ with $g_{\rm out}$ on the two overlap regions          
    $$\eps^{1/2}\le |t|\le 2\eps^{1/2},$$ 
where we take $t<0$ on the left and $t>0$ on the right. We choose the two meridian directions in the $(x,y)$-plane to be symmetric about the $x$-axis and denote by $2\vartheta$ the angle between them. Thus the corresponding unit vectors are
\begin{equation}\label{eqn:short-meridian-directions}
e_L=(\cos\vartheta,\sin\vartheta),\qquad e_R=(\cos\vartheta,-\sin\vartheta),
\end{equation}
where $\vartheta\in(0,\pi/2)$ will be determined in \eqref{eqn:short-parameters}.

For $|t|\gg\eps$ we have
$$U_{\rm out}=-|t|+O(\eps e^{-2\pi|t|/\eps}).$$
Hence by \eqref{eqn:short-outer-metric}, to match $g_{\mathcal E}$ with $g_{\rm out}$ to first order in $t$, we require
\begin{equation}\label{eqn:short-end-matching}
g_{\mathcal E}=g_0-|t|M+tN+O(t^2).
\end{equation}
We denote by $(y_j,\tau)$ the coordinates on the $\R^2$ factor of the $j$-th end, where $j=L,R$.
On the universal covers of the overlap regions we make the following identifications, keeping $\tau$ fixed, 
\begin{equation}\label{eqn:short-identification}
(x,y)=a(T)\theta e_j+y_je_j^\perp,\qquad s=T-|t|+\frac{\gamma}{4}t^2,
\end{equation}
where $j=L,R$ and $e_j^\perp$ is obtained by rotating $e_j$ by $\pi/2$. Notice that the term $\frac{\gamma}{4}t^2$ in \eqref{eqn:short-identification} is chosen so that
$$ds^2=\Big(1-\frac{\gamma}{2}|t|\Big)^2dt^2=(1-\gamma|t|+O(t^2))dt^2,$$
as required by \eqref{eqn:short-end-matching}.

As in Section \ref{subsec:building blocks for first construction}, we write $P_j=(e_j\cdot dz)^2$. By \eqref{eqn:short-identification}, we have $a(T)^2d\theta^2=P_j$ and $dy_j^2=dx^2+dy^2-P_j$. Thus
$$g_{\mathcal E}=ds^2+b(s)^2(dx^2+dy^2+d\tau^2)+\Big(\frac{a(s)^2}{a(T)^2}-b(s)^2\Big)P_j.$$
Setting
$$A=2\Big(\frac{a'}a-\frac{b'}b\Big)(T),$$
we obtain
$$g_{\mathcal E}=g_0-|t|\Big(\gamma dt^2+2\frac{b'(T)}{b(T)}(dx^2+dy^2+d\tau^2)+AP_j\Big)+O(t^2).$$
Comparing the coefficients of $d\tau^2,dx^2,dy^2$ with those in \eqref{eqn:short-end-matching}, respectively, we obtain
    $$-\alpha=2\frac{b'(T)}{b(T)},\qquad \gamma=-\alpha+A\cos^2\vartheta,\qquad \alpha=-\alpha+A\sin^2\vartheta.$$
It follows that $A=\gamma+3\alpha$. Using \eqref{eqn:a and b}, we obtain
\begin{equation}\label{eqn:short-parameters}
\alpha=2\tan(3T/2),\qquad
\gamma=2\Big(\frac{a'}a+2\frac{b'}b\Big)(T)=6\cot(3T),\qquad
\sin^2\vartheta=\frac{2\alpha}{\gamma+3\alpha}.
\end{equation}
Since $(P_L)_{xy}=-(P_R)_{xy}=\sin\vartheta\cos\vartheta$, comparing the mixed terms in \eqref{eqn:short-end-matching} gives
$$N=A\sin\vartheta\cos\vartheta(dx\otimes dy+dy\otimes dx).$$
Thus the $x$-average of $g_{\rm out}$ agrees to first order in $t$ with the corresponding end metric on each side.
Since the nonconstant Fourier modes of $U_{\rm out}$ decay exponentially in $|t|/\eps$, on the two overlap regions we obtain, for every integer $k\ge0$,
\begin{equation}\label{eqn:end and outer}
    |t|^k\bigl|\nabla_{g_0}^k(g_{\mathcal E}-g_{\rm out})\bigr|_{g_0}\le C_k\eps.
\end{equation}
When $T=T_*$, we recover $\gamma=\alpha$ and $\vartheta=\pi/4$, corresponding to the orthogonal meridian directions in the first construction.
For $0<T<T_*$, we have $\gamma>\alpha$ and $0<\vartheta<\pi/4$.

\secmark{Matching Kasner with outer regions}
We first determine $k_1,k_2$ by matching $g_{\rm rad}$ with $g_{\rm out}$ on the annulus
    $$\eps^{3/2}\le r\le 2\eps^{3/2}.$$
Since $r\ll\eps$ on this annulus, by \eqref{eqn:short-outer-expansion} and \eqref{eqn:short-outer-metric} we have
    $$g_{\rm out}=g_0-\frac{\eps}{\pi}\sigma M+tN+O_\infty(r^2/\eps).$$
As before, $O_\infty$ denotes estimates with all derivatives taken at scale $r$. On the other hand, by \eqref{eqn:short-kasner-solution},
    $$(f,u,v)(0)=0,\qquad (f',u',v')(0)=(k_1-1,k_2,k_3).$$
Thus by \eqref{eqn:short-kasner-metric}, the term linear in $\sigma$ in the expansion of $g_{\rm rad}$ at $\sigma=0$ is
    $$2\sigma\left((k_1-1)(dt^2+dx^2)+k_2dy^2+k_3d\tau^2\right).$$
Recalling that $M=\diag(\gamma,\gamma,\alpha,-\alpha)$ and comparing the coefficients of $\sigma(dt^2+dx^2)$ and $\sigma dy^2$, we obtain
\begin{equation}\label{eqn:short-kasner-parameters}
    k_1=1-\frac{\gamma\eps}{2\pi},\qquad k_2=-\frac{\alpha\eps}{2\pi}.
\end{equation}
By \eqref{eqn:short-kasner-delta}, we have
$$
k_3-\frac{\alpha\eps}{2\pi}=\delta=\frac{\alpha^2\eps^2}{4\pi^2}+O(\eps^3).
$$
Thus the coefficients of $\sigma d\tau^2$ also agree to first order in $\eps$.
On the annulus $\eps^{3/2}\le r\le 2\eps^{3/2}$ we have $\sigma=\frac12\log\eps+O(1)$. Since
$$\frac{\log(1+\delta\sigma)}{\delta}=\sigma+O_\infty(\eps^2\sigma^2),$$
by \eqref{eqn:short-kasner-solution} and \eqref{eqn:short-kasner-parameters}, in the coordinates $(t,x,y,\tau)$ we obtain
$$g_{\rm rad}=g_0-\frac{\eps}{\pi}\sigma M+O_\infty(\eps^2\log^2\eps).$$
Since $tN=O_\infty(r)$ and $r^2/\eps=O(\eps^2)$ on this annulus, we obtain
\begin{equation}\label{eqn:rad and out}
    r^k\bigl|\nabla_{g_0}^k(g_{\rm rad}-g_{\rm out})\bigr|_{g_0}
    \le C_k(\eps^{3/2}+\eps^2\log^2\eps).
\end{equation}

\secmark{Matching Kasner with outer and inner regions}
We next glue  $g_{\rm in}$ to $g_{\rm rad}$ on the annulus 
    $$\eta\eps^{-1/2}\le r\le 2\eta\eps^{-1/2}.$$ 
We will choose $\eps,\eta$ so that $\eps\log(\eps/\eta)$ converges to a positive constant to be determined in \eqref{eqn:short-periods}. Thus $|\sigma|=O(\eps^{-1})$ throughout the annulus $\eta\le r\le\eps/4$. Since $\delta=O(\eps^2)$, by \eqref{eqn:short-kasner-solution} we have
$$p=e^{u+v}=1+\delta\sigma=1+O(\eps)>0,\qquad (f',u',v')=\frac1p(k_1-p,k_2,k_3)=O(\eps).$$
Since $f(0)=u(0)=v(0)=0$, we see $f,u,v=O(1)$. We normalize $U$ so that its $\hat y$-average vanishes at $r=\eta$. Since $\sqrt{\hat t^2+\hat x^2}=e^{f_-}r$, by \eqref{eqn:short-inner-average} and \eqref{eqn:short-inner-metric} we obtain
$$\frac1{\hat\eta}\int_0^{\hat\eta}g_{\rm in}d\hat y=\hat g_0-\frac{4\ell}{\hat\eta}\bigl(\log\frac r\eta\bigr)\hat Q.$$
On the other hand, by \eqref{eqn:short-rescaled-coordinates}, in the hatted coordinates \eqref{eqn:short-kasner-metric} becomes
$$g_{\rm rad}=e^{2(f-f_-)}(d\hat t^2+d\hat x^2)+e^{2(u-u_-)}d\hat y^2+e^{2(v-v_-)}d\hat\tau^2.$$
To make $g_{\rm rad}$ agree with the $\hat y$-average of $g_{\rm in}$ at $r=\eta$, we set
\begin{equation}\label{eqn:short-scaling-factors}
(f_-,u_-,v_-)=(f,u,v)\big|_{r=\eta}.
\end{equation}
Since $f_-,u_-$ are uniformly bounded, on the gluing annulus $\eta\eps^{-1/2}\le r\le 2\eta\eps^{-1/2}$ we have
$$\frac{\sqrt{\hat t^2+\hat x^2}}{\hat\eta}=e^{f_--u_-}\frac r\eta\ge c\eps^{-1/2}.$$
Hence the nonconstant Fourier modes of $U$ in $\hat y$ are exponentially small on the gluing annulus, so it suffices to match $g_{\rm rad}$ with the $\hat y$-average of $g_{\rm in}$. Since $\sigma-\sigma|_{r=\eta}=\log(r/\eta)$ and $(f'',u'',v'')=-\delta(k_1,k_2,k_3)/p^2=O(\eps^2)$, Taylor expansion at $r=\eta$ gives
$$g_{\rm rad}=\hat g_0+2\log\frac r\eta\left[f'(d\hat t^2+d\hat x^2)+u'd\hat y^2+v'd\hat\tau^2\right]_{r=\eta}+O\bigl(\eps^2\log^2\frac r\eta\bigr).$$
Comparing the coefficients of $\log(r/\eta)$ in $g_{\rm rad}$ and the $\hat y$-average of $g_{\rm in}$ to first order in $\eps$, we require
\begin{equation}\label{eqn:short-inner-matching}
    (f',u',v')\big|_{r=\eta}=\frac{2\ell}{\hat\eta}(-1,-1,1)+O(\eps^2).
\end{equation}
The first two components of \eqref{eqn:short-inner-matching} require that
$$(f'-u')\big|_{r=\eta}=O(\eps^2),$$
independently of the Kerr scale $\ell$.
On the other hand, by \eqref{eqn:short-kasner-parameters}, at the outer reference radius we have
$$(f'-u')(0)=-\frac{(\gamma-\alpha)\eps}{2\pi}.$$
The key observation is that this discrepancy of order $\eps$ can be compensated by the nonlinear terms in the Ricci-flat equation over a sufficiently long Kasner annulus.
Indeed, by \eqref{eqn:short-kasner-ode-1} and \eqref{eqn:short-kasner-ode-2}, we have
$$f''=-(1+f')(u'+v')=u'v'.$$
By \eqref{eqn:short-kasner-solution}, uniformly on the Kasner annulus we have
$$f''=-\frac{k_1\delta}{p^2}=-\frac{\alpha^2\eps^2}{4\pi^2}+O(\eps^3),\qquad u'',v''=O(\eps^3).$$ 
Integrating $f''-u''$ from $\sigma=0$ to $\sigma=\log(2\pi\eta/\eps)$, we obtain
    $$(f'-u')\big|_{r=\eta}=-\frac{(\gamma-\alpha)\eps}{2\pi}+\frac{\alpha^2\eps^2}{4\pi^2}\log\frac{\eps}{\eta}+O(\eps^2).$$
To cancel the terms of order $\eps$, we impose the condition that  $\eps$ and $\eta$ in \eqref{eqn:short-lattice} satisfy
\begin{equation}\label{eqn:short-periods}
    \log\frac{\eps}{\eta}=\frac{\Lambda}{\eps}+o(1),\qquad \Lambda=\frac{2\pi(\gamma-\alpha)}{\alpha^2}.
\end{equation}
By \eqref{eqn:short-parameters}, $\Lambda>0$ precisely when $T<T_*$. With this choice we have $(f'-u')|_{r=\eta}=O(\eps^2)$. Since $u'',v''=O(\eps^3)$, integrating over the same interval gives
    $$(f',u',v')\big|_{r=\eta}=\frac{\alpha\eps}{2\pi}(-1,-1,1)+O(\eps^2).$$
Hence \eqref{eqn:short-inner-matching} is satisfied by taking
\begin{equation}\label{eqn:short-Kerr-scale}
    \ell=\frac{\alpha\eps\hat\eta}{4\pi}.
\end{equation}
The period of $\tau$ is then $2L\ell e^{-v_-}$. On the annulus $\eta\eps^{-1/2}\le r\le 2\eta\eps^{-1/2}$ we have $\log(r/\eta)=-\frac12\log\eps+O(1)$. By \eqref{eqn:short-kasner-solution}, \eqref{eqn:short-inner-matching} and \eqref{eqn:short-Kerr-scale}, in the hatted coordinates $(\hat t,\hat x,\hat y,\hat\tau)$ we obtain
$$g_{\rm rad}=\hat g_0-\frac{\alpha\eps}{\pi}\Bigl(\log\frac r\eta\Bigr)\hat Q+O_\infty(\eps^2\log^2\eps).$$
By \eqref{eqn:short-inner-metric}, \eqref{eqn:short-Kerr-scale} and the exponential decay of the nonconstant Fourier modes of $U$ in $\hat y$, we have
$$g_{\rm in}=\hat g_0-\frac{\alpha\eps}{\pi}\Bigl(\log\frac r\eta\Bigr)\hat Q+O_\infty(\eps e^{-c\eps^{-1/2}}).$$
 Consequently,
\begin{equation}\label{eqn:in and rad}
    r^k\bigl|\nabla_{\hat g_0}^k(g_{\rm in}-g_{\rm rad})\bigr|_{\hat g_0}\le C_k\eps^2\log^2\eps.
\end{equation}

\secmark{Gluing in Kerr}
We glue $\ell^2g_*$ to $g_{\rm in}$ on the overlap region
    $$\hat\eta\eps^{1/2}\le\hat r\le2\hat\eta\eps^{1/2}.$$
By \eqref{eqn:short-Kerr-scale}, we have $\ell\ll\hat r\ll\hat\eta$ on this region. Thus we can take the unique lift of $\hat y$ with $|\hat y|<\hat\eta/2$. Since the identifications on both sides are given by
$$(\hat t,\hat x,\hat y,\hat\tau)\longmapsto(\hat t,-\hat x,-\hat y,\hat\tau+L\ell),$$
the identity map in the hatted coordinates descends to a diffeomorphism of the overlap regions.

In the coordinates $(\hat t/\hat\eta,\hat x/\hat\eta,\hat y/\hat\eta)$, the function $(\hat\eta/\ell)U$ is a Green function on $\R^2\times(\R/\Z)$ with singularity $2\hat\eta/\hat r$ at the origin. By \eqref{eqn:short-inner-average} and our normalization of $U$, its average in $\hat y/\hat\eta$ is
    $$-4\log\frac{\sqrt{\hat t^2+\hat x^2}}{\hat\eta}+4(f_--u_-).$$
Since $f_-,u_-$ are uniformly bounded and the Green function is unique up to an additive constant, near the origin we have
    $$U=\frac{2\ell}{\hat r}+O_\infty(\ell/\hat\eta).$$
    Comparing this with the asymptotic expansion of the rescaled Kerr metric, we obtain on the overlap region
\begin{equation}\label{eqn:in and kerr}
\hat r^k\bigl|\nabla_{\hat g_0}^k(g_{\rm in}-\ell^2g_*)\bigr|_{\hat g_0}\le C_k\Bigl(\frac{\ell}{\hat\eta}+\frac{\ell^2}{\hat r^2}\Bigr)\le C_k'\eps.
\end{equation}

\secmark{Choice of the lattice and the quotients}
We now choose $\eps,\eta$ in \eqref{eqn:short-lattice} and specify the quotients of the two ends. Recall that $B=2\pi a(T)$ is the length of the meridian at $T$ in $D^2_T\times\mathbb R^2$. For odd integers $n\to\infty$, we set
\begin{equation}\label{eqn:choice of epi and eta}
    \eps=\frac{B\cos\vartheta}{n},\qquad \eta=\frac{B\sin\vartheta}{m+n/2},
\end{equation}
where $m$ is an integer congruent to $1$ modulo $n$ which is closest to $\frac{B\sin\vartheta}{\eps}e^{\Lambda/\eps}-\frac n2$. Then $\eps/\eta=e^{\Lambda/\eps}+O(1)$, which implies \eqref{eqn:short-periods}. In the basis $(\eps,\eta/2),(0,\eta)$ of $\Gamma$, the lattice coordinates of $Be_L,Be_R$ are respectively
    $$c_L=(n,m),\qquad c_R=(n,-m-n).$$
Note that both are primitive since $m\equiv 1\pmod n$, and $\det(c_L,c_R)=-n(2m+n)$ is odd.

For each $j=L,R$, since $Be_j$ is primitive in $\Gamma$, we can choose constants $\theta_0,y_0$ with $y_0\ne0$ such that $Be_j$ and $a(T)\theta_0e_j+y_0e_j^\perp$ form a basis of $\Gamma$. We take the quotient of $D_T^2\times\R^2$ by the group generated by
\begin{align} 
        &(s,\theta,y_j,\tau)\longmapsto(s,\theta+\theta_0,y_j+y_0,\tau),\label{eqn:end quotient 1}\\
        &(s,\theta,y_j,\tau)\longmapsto(s,-\theta,-y_j,\tau+L\ell e^{-v_-}).\label{eqn:end quotient 2}
\end{align}
Under \eqref{eqn:short-identification}, translations in $(\theta,y_j)$ by $(2\pi,0)$ and $(\theta_0,y_0)$ correspond to translations by the chosen basis of $\Gamma$, while \eqref{eqn:end quotient 2} induces the involution \eqref{eqn:short-neck-involution}. Thus \eqref{eqn:short-identification} descends to a diffeomorphism of the overlap regions. In the coordinate $\theta-\theta_0y_j/y_0$, the first generator translates $y_j$ alone and the second still reverses both signs. Since $c_L,c_R$ form a basis modulo two, the computation of $\pi_1(M_n)$ and the pairing of the four arcs are the same as in the proof of Proposition \ref{prop:topology}, after relabeling the arcs by this basis. The remainder of the proof applies without change, giving an equivariant diffeomorphism between $M_n$ and $\mathbb S^4$.

\secmark{Construction of the approximate metric}
We now construct the approximate metric $\bar g=\bar g_n$ on $M_n$ using the cutoff function $\chi$ in Section \ref{subsec:gluing construction for first construction}. On the annulus $\hat\eta\eps^{1/2}\le\hat r\le2\hat\eta\eps^{1/2}$, we set
    $$\bar g=\biggl(1-\chi\Bigl(\frac{\hat r}{\hat\eta\eps^{1/2}}\Bigr)\biggr)\ell^2g_*+\chi\Bigl(\frac{\hat r}{\hat\eta\eps^{1/2}}\Bigr)g_{\rm in}.$$
We interpolate similarly on the other three overlap regions in the order indicated in the table below, using the cutoff functions
    $$\chi\Bigl(\frac r{\eta\eps^{-1/2}}\Bigr),\qquad \chi\Bigl(\frac r{\eps^{3/2}}\Bigr),\qquad \chi\Bigl(\frac{|t|}{\eps^{1/2}}\Bigr),$$
respectively. Writing $H_\eps=1+|\log\eps|$, we summarize the estimates \eqref{eqn:in and kerr}, \eqref{eqn:in and rad}, \eqref{eqn:rad and out} and \eqref{eqn:end and outer} in the rescaled $C^{k,\beta}$ norms for each fixed $k$. Here we compute the norms on local covers with respect to $\hat g_0$ in the first two rows and $g_0$ in the last two rows, rescaling lengths by the reciprocal of the lower bound in the second column.
\begin{center}
\begin{tabular}{lcc}
Metrics & Gluing region & Difference \\ \hline
$\ell^2g_*,g_{\rm in}$
& $\hat\eta\eps^{1/2}\le\hat r\le2\hat\eta\eps^{1/2}$
& $O(\eps)$ \\
$g_{\rm in},g_{\rm rad}$
& $\eta\eps^{-1/2}\le r\le2\eta\eps^{-1/2}$
& $O(\eps^2H_\eps^2)$ \\
$g_{\rm rad},g_{\rm out}$
& $\eps^{3/2}\le r\le2\eps^{3/2}$
& $O(\eps^{3/2}+\eps^2H_\eps^2)$ \\
$g_{\rm out},g_{\mathcal E}$
& $\eps^{1/2}\le|t|\le2\eps^{1/2}$
& $O(\eps)$
\end{tabular}
\end{center}
The metric $\bar g$ is invariant under the $\tau$-circle and the involution
$$J(t,x,y,\tau)=(-t,x,-y,-\tau).$$
By \eqref{eqn:short-identification}, it interchanges the two ends by
$$(s,\theta,y_L,\tau)\longmapsto(s,\theta,-y_L,-\tau).$$
Moreover, $J$ extends to an isometry of Kerr by \eqref{eqn:g_*}. We again denote by $G$ the group generated by the $\tau$-circle and $J$.

By the uniform boundedness of $f,u,v$ and the preceding estimates for $g_{\rm in}$ and $g_{\rm out}$, the metric $\bar g$ on the neck is uniformly equivalent to $g_0$. Moreover, the Kerr space truncated at $\hat r=2\hat\eta\eps^{1/2}$ has diameter $O(\hat\eta\eps^{1/2})$ with respect to $\ell^2g_*$. Thus the part of the neck with $|t|\le2\eps^{1/2}$, together with the truncated Kerr space, has diameter $O(\eps^{1/2})$. By the choice of $\Gamma$ and the period $2L\ell e^{-v_-}$ of $\tau$, each level set of $s$ on either end has diameter $O(\eps)$. By \eqref{eqn:short-identification}, at $|t|=2\eps^{1/2}$ we have
$$s=T-2\eps^{1/2}+\gamma\eps.$$
Since the radial part of $g_{\mathcal E}$ is $ds^2$, it follows that $(M_n,\bar g_n)$ converges in the Gromov--Hausdorff sense to $[-T,T]$.

\subsection{The uniform estimate}
\label{subsec:uniform estimate for second construction}

In this subsection we deduce Theorem \ref{thm:main} in the case $T<T_*$ from the uniform estimate for $L_{\bar g_n}$ in Proposition \ref{prop:short-linear}, which we prove in the next subsection. As in Section \ref{subsec:analytic technicals}, we work with $G$-invariant symmetric two-tensors on $M_n$ and consider the gauged Einstein equation $\mathcal F_n(h)=0$. We first explain how to modify the weighted H\"older norms to account for the presence of the Kasner region.

\secmark{The weighted H\"older norms}
As in Section \ref{subsec:analytic technicals}, we fix $R_0$ sufficiently large and $t_1>0$ sufficiently small, independently of $n$. We extend the neck coordinates $(t,x,y,\tau)$ to the Kerr side by \eqref{eqn:short-rescaled-coordinates} and into the two ends up to $|t|=t_1$ by \eqref{eqn:short-identification}. The \emph{fixed regions} are $\{R\le 2R_0\}$ on Kerr and the parts of the two ends from $s=0$ to $|t|=t_1/2$. On these regions we set $w=1$ and take $\rho=\ell$ on Kerr and $\rho=1$ on the two ends.

We denote by $\mathcal I$ the region bounded by $\hat r=R_0\ell$ on Kerr and $t=\pm t_1$ on the two ends. We cover $\mathcal I$ by the five intermediate regions below. For each region we list the metrics used to construct $\bar g$, the regularity scale $\rho$ and the weight $w$.
\begin{center}
\renewcommand{\arraystretch}{1.25}
\setlength{\tabcolsep}{10pt}
\begin{tabular}{llcc}
\hline
Intermediate region & Model metrics & Scale $\rho$ & Weight $w$ \\
\hline
$R_0\ell\le\hat r\le\hat\eta/4$
& $\ell^2g_*,g_{\rm in}$ & $\hat r$ & $\ell/\hat r$ \\
$\hat r\ge\hat\eta/8,\quad r\le2\eta$
& $g_{\rm in}$ & $\eta$ & $\eps$ \\
$\eta\le r\le\eps/4$
& $g_{\rm in},g_{\rm rad},g_{\rm out}$ & $r$ & $\eps$ \\
$r\ge\eps/8,\quad |t|\le2\eps$
& $g_{\rm out}$ & $\eps$ & $\eps$ \\
$\eps\le |t|\le t_1$
& $g_{\rm out},g_{\mathcal E}$ & $|t|$ & $|t|$ \\
\hline
\end{tabular}
\end{center}
On the overlaps we may use either choice of $\rho$ and $w$, since the corresponding values are uniformly comparable independently of $n$.

We shall use the local norms $|\cdot|_{k,\beta;p}$ defined in Section \ref{subsec:analytic technicals}. For $p\in\mathcal I$, we work before taking the quotient by the involution \eqref{eqn:short-neck-involution} and lift $(x,y)\in\R^2/\Gamma$ to $\R^2$ and $\tau\in\R/(2L\ell e^{-v_-}\Z)$ to $\R$. To define $|h|_{k,\beta;p}$, we will work on the $g_0$-ball of radius $c\rho(p)$ centered at a lift of $p$, and take derivatives of the components of $h$ in $(t,x,y,\tau)$. Throughout this section, $\partial$ will denots the ordinary derivatives of tensor components in the flat coordinates $(t,x,y,\tau)$ before rescaling, and we suppress $p$ in the notation. On $\mathcal I$ the matrices $\bar g$ and $\bar g^{-1}$ are uniformly bounded in these coordinates, and for every integer $j\ge1$ we have
$$\rho^j|\partial^j\bar g|_{0,\beta}\le C_jw.$$
We now modify the norms $\|\cdot\|_X$ and $\|\cdot\|_Y$ in Section \ref{subsec:analytic technicals}. On the annulus
\begin{equation}\label{eqn:Kasner region}
    \mathcal A=\{r_-\le r\le r_+\},\qquad r_-=2\eta\eps^{-1/2},\qquad r_+=\eps^{3/2},
\end{equation}    
we have $\bar g=g_{\rm rad}$. This is the region where our approximate metric is precisely Kasner. By \eqref{eqn:short-periods},
    $$\eps\log\frac{r_+}{r_-}=\eps\log\frac{\eps}{\eta}+\eps\log\frac{\eps}{2}\to\Lambda>0.$$
Recall that in \eqref{eqn:weighted norm X in part 1} we subtracted a constant matrix $D_n(h)$ in the definition of the $X$-norm. Consequently, for a sequence $h_n$ with uniformly bounded $X$-norm, after passing to a subsequence, $h_n(p_n)$ converges to the same constant matrix for every sequence of points $p_n$ in the intermediate regions with $w(p_n)\to0$. Here, however, the bound $|\partial h|\le C\eps r^{-1}$ on $\mathcal A$ implies that the oscillation of $h$ on each ball of radius $c\rho(p)$ is at most $C\eps$, while integration from $r_-$ to $r_+$ allows an order-one variation of $h$. Thus the limiting constant matrix may depend on the choice of the base points $p_n$. We therefore impose an unweighted $C^0$-bound on $h$ and weighted bounds on its derivatives on $\mathcal I$.

We denote by $X$ and $Y$ the spaces of $G$-invariant symmetric two-tensors on $M_n$ of class $C^{2,\beta}$ and $C^{0,\beta}$, respectively. To define the $Y$-norm, we write the double cover of $\mathcal I$ with deck transformation \eqref{eqn:short-neck-involution} as $\Omega\times S^1_\tau$, where
$$\Omega=\bigl([-t_1,t_1]\times(\R^2/\Gamma)\bigr)\setminus\{\hat r<R_0\ell\},\qquad \Omega_d=\{(t,x,y)\in\Omega:r_-\le r\le d\}$$
for $r_-\le d\le r_+$. For $F\in Y$, we denote by $\widetilde F$ the matrix of its lift in the coordinates $(t,x,y,\tau)$. By the $\tau$-invariance, $\widetilde F$ is a matrix-valued function on $\Omega$. Writing $dV_0=dt dx dy$ and using the Euclidean norm on matrices, we equip $X$ and $Y$ with the norms
\begin{align}
    &\|h\|_X=\sup_{M_n}|h|_{\bar g}+\sup_{\rm fixed}|h|_{2,\beta}+\sup_{\mathcal I}w^{-1}\bigl(\rho|\partial h|_{0,\beta}+\rho^2|\partial^2h|_{0,\beta}\bigr),\label{eqn:short-norm-X}\\
    &\|F\|_Y=\sup_{M_n}\frac{\rho^2}{w}|F|_{0,\beta}+\frac1{\eps\eta}\biggl(\int_{\Omega\setminus\Omega_{r_+}}|\widetilde F|dV_0+\sup_{r_-\le d\le r_+}\biggl|\int_{\Omega_d}\widetilde F dV_0\biggr|\biggr).\label{eqn:short-norm-Y}
\end{align}
In the definition of the $Y$-norm \eqref{eqn:short-norm-Y}, we take the norm after integration over $\Omega_d$ to exploit cancellation in the divergence terms. Since $\rho=r$ and $w=\eps$ on $\mathcal A$, a uniform bound on the first term in \eqref{eqn:short-norm-Y} gives $|\widetilde F|\le C\eps r^{-2}$ on $\Omega_{r_+}$, which only implies
    $$\frac1{\eps\eta}\int_{\Omega_{r_+}}|\widetilde F|dV_0\le C\log\frac{r_+}{r_-}=O(\eps^{-1}).$$
However, if $\widetilde F_{ij}=\operatorname{div}_{g_0}V$ for a vector field $V$ on $\Omega_{r_+}$ satisfying $|V|\le C\eps r^{-1}$, then the divergence theorem gives
    $$\frac1{\eps\eta}\biggl|\int_{\Omega_d}\widetilde F_{ij}dV_0\biggr|\le\frac1{\eps\eta}\int_{\partial\Omega_d}|V|dA_0\le C$$
uniformly for $r_-\le d\le r_+$, since the  area of the $(\phi,y)$-torus (with respect to the flat metric) at radius $r$ is $2\pi r\eta$. This cancellation will be necessary later below when we estimate the nonlinear terms.

Our main analytic result is the following

\begin{proposition}\label{prop:short-linear}
For each $T\in(0,T_*)$ outside a discrete subset, there exists a constant $C_T>0$ such that for all sufficiently large odd $n$, the operator $L_{\bar g_n}\colon X\to Y$ is an isomorphism and
    $$\|h\|_X\le C_T\|L_{\bar g_n}h\|_Y,\qquad h\in X.$$
\end{proposition}

\begin{proof}[Proof of Theorem \ref{thm:main} for $0<T<T_*$ assuming Proposition \ref{prop:short-linear}]
Fix $T$ outside the discrete set in Proposition \ref{prop:short-linear}. We mainly follow the argument in Section \ref{subsec:analytic technicals}, with two new ingredients.

First, set $E=\Ric_{\bar g}-3\bar g$. Since $E=-3\bar g$ on $\mathcal A$, a direct integration gives
$$\frac1{\eps\eta}\int_{\Omega\setminus\Omega_{r_+}}w\rho^{-2}dV_0\le CH_\eps,\qquad \frac1{\eps\eta}\int_{\Omega_{r_+}}|\widetilde E|dV_0\le C\frac{r_+^2}{\eps}=C\eps^2.$$
By the estimates on the four gluing regions and on the linearized Ricci-flat equations for $g_{\rm in}-\hat g_0$ and $g_{\rm out}-g_0$, we see that  $\rho^2|E|_{0,\beta}\le C\eps^{1/2}w$. Hence
$$\|E\|_Y+\|D\mathcal F_n(0)-\tfrac12 L_{\bar g_n}\|\le C\eps^{1/2}H_\eps.$$

Second, for $\|h\|_X$ sufficiently small, we claim that
    $$\|D^2\mathcal F_n(h)[h_1,h_2]\|_Y\le CH_\eps\|h_1\|_X\|h_2\|_X.$$
To prove the claim, we may assume $\|h_1\|_X=\|h_2\|_X=1$. On the fixed regions, \eqref{eqn:short-norm-X} directly implies 
    $$\rho^2|D^2\mathcal F_n(h)[h_1,h_2]|_{0,\beta}\le C.$$
On the double cover $\Omega\times S^1_\tau$ of $\mathcal I$, each component of $D^2\mathcal F_n(h)[h_1,h_2]$ in the coordinates $(t,x,y,\tau)$ is a sum of terms of the form
    $$a\partial_i\partial_j b,\qquad a\partial_i b\partial_j c,$$
where $a$ depends smoothly on the components of $\bar g,h,h_1,h_2$ and $b,c$ are components of these tensors. By \eqref{eqn:short-norm-X} and the derivative estimates for $\bar g$, we have
    $$|a\partial_i\partial_j b|_{0,\beta}+|a\partial_i b\partial_j c|_{0,\beta}\le Cw\rho^{-2}.$$ 
Denote $F=D^2\mathcal F_n(h)[h_1,h_2]$, we have
$$\frac1{\eps\eta}\int_{\Omega\setminus\Omega_{r_+}}|\widetilde F|dV_0\le\frac{C}{\eps\eta}\int_{\Omega\setminus\Omega_{r_+}}w\rho^{-2}dV_0\le CH_\eps.$$
It remains to estimate the last term in \eqref{eqn:short-norm-Y}. Since $\rho=r$ and $w=\eps$ on $\Omega_{r_+}$, by \eqref{eqn:short-norm-X} and the derivative estimates for $\bar g$, we have
$$|a|+|b|+|c|\le C,\qquad |\partial a|+|\partial b|+|\partial c|\le C\eps r^{-1}.$$
Writing
$$a\partial_i\partial_j b=\partial_i(a\partial_j b)-\partial_i a\partial_j b,$$
then we obtain by the divergence theorem
$$\biggl|\int_{\Omega_d}\partial_i(a\partial_j b)dV_0\biggr|\le C\eps\int_{\partial\Omega_d}r^{-1}dA_0\le C\eps\eta.$$
 Moreover,
$$\int_{\Omega_d}\bigl(|\partial_i a\partial_j b|+|a\partial_i b\partial_j c|\bigr)dV_0\le C\eps^2\eta\int_{r_-}^d\frac{dr}{r}\le C\eps\eta.$$
Consequently,
$$\frac1{\eps\eta}\sup_{r_-\le d\le r_+}\biggl|\int_{\Omega_d}\widetilde F dV_0\biggr|\le C.$$
This proves the claim.

Since $\eps^{1/2}H_\eps^2\to0$, by Proposition \ref{prop:short-linear} and the above estimates, using the contraction argument in Section \ref{subsec:analytic technicals} we get a smooth solution $g=\bar g+h$ of $\mathcal F_n(h)=0$ with $\|h\|_X\le C_T\eps^{1/2}H_\eps$. Repeating the gauge removal argument in that section, using the integration by parts on $\Omega_d$ above, we obtain $$\|E_g\|_X\le C_T H_\eps\|h\|_X\|E_g\|_X,$$ so $E_g=0$ for large $n$.

The geometric conclusions follow as in Section \ref{subsec:multiscale collapsing}. The conclusion for $T$ in the discrete set follows by a diagonal argument, taking $T_j\to T$ outside the discrete set and then choosing sufficiently large odd integers $n_j\to\infty$.
\end{proof}

\subsection{Proof of Proposition \ref{prop:short-linear}}
\label{subsec:proof of uniform estimate for second construction}

Again it suffices to prove the uniform estimate. Suppose the estimate fails for some fixed $T\in(0,T_*)$. Then along a sequence $n\to\infty$ there exist $h_n\in X$ such that
    $$\|h_n\|_X=1,\qquad F_n=L_{\bar g_n}h_n,\qquad \|F_n\|_Y\to0.$$

Recall that the Kasner region $\mathcal A$ is defined by \eqref{eqn:Kasner region}. By \eqref{eqn:short-periods}, we have $\eta\ll r_-\ll r_+\ll\eps$ as $n\to\infty$. On the double cover $\Omega\times S^1_\tau$ of $\mathcal I$, denote by $\widehat h_n$ and $\widetilde h_n$ the matrices of $h_n$ in the coordinates $(\hat t,\hat x,\hat y,\hat\tau)$ and $(t,x,y,\tau)$, respectively. By \eqref{eqn:short-rescaled-coordinates},
    $$\widehat h_n=B_-^{-1}\widetilde h_n B_-^{-1},\qquad B_-=\diag(e^{f_-},e^{f_-},e^{u_-},e^{v_-}).$$
Writing $t+ix=re^{i\phi}$, we set
    $$D_{-,n}=\frac1{2\pi\eta}\int_0^{2\pi}\int_0^\eta\widehat h_n\big|_{r=\eta}dy d\phi,\qquad D_{+,n}=\frac1{2\pi\eta}\int_0^{2\pi}\int_0^\eta\widetilde h_n\big|_{r=\eps/4}dy d\phi.$$
By invariance under \eqref{eqn:short-neck-involution} and $J$, both matrices belong to the space $\mathcal D$ of symmetric matrices of the form
\begin{equation}\label{eqn:mathcal D}
    \begin{pmatrix}
                d_0&0&0&d_{03}\\
                0&d_1&0&0\\
                0&0&d_2&0\\
                d_{03}&0&0&d_3
    \end{pmatrix}
\end{equation}
Passing to a subsequence, we may assume $D_{\pm,n}\to D_\pm$.

On $\mathcal I\setminus\mathcal A$, set
    $$(g_{\rm flat},H_n,D_n^0)=
\begin{cases}
(\hat g_0,\widehat h_n,D_{-,n}) & r<r_-,\\
(g_0,\widetilde h_n,D_{+,n}) & r>r_+.
\end{cases}$$
By \eqref{eqn:short-norm-X}, we have $|\partial h_n|\le Cw/\rho$. Integrating this inequality from the tori $r=\eta$ and $r=\eps/4$, respectively, and using the estimates for $\bar g$, we obtain
\begin{equation}\label{eqn:short-collars}
    |\bar g-g_{\rm flat}|_{2,\beta}+|H_n-D_n^0|_{2,\beta}
    \le C\begin{cases}
    w & r\le\eta\ \text{or}\ r\ge\eps/4,\\
    \eps H_\eps & \text{otherwise}.
    \end{cases}
\end{equation}

As in Section \ref{subsec:analytic technicals}, after passing to a subsequence, the rescaled tensors $\ell^{-2}h_n$ converge in $C^2_{\rm loc}$ on Kerr to a smooth $G$-invariant tensor $k$. Since $w=\ell/\hat r=R^{-1}$ for $R_0\ell\le\hat r\le\hat\eta/4$, by \eqref{eqn:short-collars} and elliptic regularity we have
    $$L_{g_*}k=0,\qquad k-D_-=O_\infty(R^{-1}).$$
On the universal covers of the two ends, $h_n$ converge in $C^2_{\rm loc}$ on $\{s<T\}$ to smooth solutions $h_L,h_R$ of \eqref{eqn:L limit equation}, interchanged by $J$. Since both $\eps,\eta\to0$ and $h_n$ is $\tau$-invariant, the components of $h_L,h_R$ depend only on $s$. In the coordinates \eqref{eqn:short-identification}, passing to the limit in \eqref{eqn:short-collars} gives $|h_j(s)-D_+|\le C(T-s)$ for $s$ sufficiently close to $T$. In particular,
    $$h_L(T)=h_R(T)=D_+.$$

The main difference from Proposition \ref{prop:analytic-match} is that now $D_-$ and $D_+$ need not agree. By studying the $(\phi,y)$-average of $h_n$ across the Kasner region $\mathcal A$ defined in \eqref{eqn:Kasner region}, we will show that $D_-$ determines both $D_+$ and $h'_L(T)+h'_R(T)$. Here $h'_j=\nabla^{g_{\mathcal E}}_{\partial_s}h_j$, where $\partial_s$ points toward the neck on both ends. As before, we set $S=2dt^2-Q$.

\begin{lemma}\label{lem:short-match}
There exists a family of linear maps
    $$\mathcal M_T=(A_T,B_T)\colon\mathcal D\to\mathcal D\oplus\mathcal D,$$
which are real analytic in $T$ up to $T_*$, such that for any sequence $h_n$ as above, the limiting tensors satisfy
    $$D_+=A_TD_-,\qquad h'_L(T)+h'_R(T)=B_TD_-.$$
Moreover, for any $D\in\mathcal D$, we have
    $$A_{T_*}D=D,\qquad B_{T_*}D=-\alpha(T_*)\langle S,D\rangle S.$$
\end{lemma}

We first use Lemma \ref{lem:short-match} to show that $k=h_L=h_R=0$ for $T$ outside a discrete subset of $(0,T_*)$. Since $h_L(T)=h_R(T)=D_+$, eliminating $D_+$ gives
\begin{equation}\label{eqn:short-end-conditions}
    h_L(T)=h_R(T)=A_TD_-,\qquad h'_L(T)+h'_R(T)=B_TD_-.
\end{equation}
On each end $j=L,R$, consider the $g_{\mathcal E}$-orthonormal frame
    $$E_0=\partial_s,\qquad E_1=a^{-1}\partial_\theta,\qquad E_2=b^{-1}\partial_{y_j},\qquad E_3=b^{-1}\partial_\tau,$$
which satisfies $\nabla^{g_{\mathcal E}}_{\partial_s}E_i=0$ for $0\le i\le3$. In this frame, the coefficients of the ODE \eqref{eqn:L limit equation} depend only on $a'/a,b'/b$ and their derivatives, which are independent of $T$ by \eqref{eqn:a and b}. Thus the solutions depending only on $s$ and smooth at $s=0$ form a fixed finite-dimensional vector space. Choose a basis $\Psi_1,\ldots,\Psi_q$ of this space on the left end and write
    $$h_L=\sum_{i=1}^q c_i\Psi_i,\qquad h_R=\sum_{i=1}^q c_iJ^*\Psi_i.$$
To impose \eqref{eqn:short-end-conditions}, we express all the tensors at $s=T$ in the common coordinates $(t,x,y,\tau)$. By \eqref{eqn:short-identification}, at $s=T$ we have
    $$(E_0,E_1,E_2,E_3)=(\pm\partial_t,e_j,e_j^\perp,\partial_\tau),$$
where the positive sign corresponds to the left end and the negative sign to the right end. Substituting into \eqref{eqn:short-end-conditions}, we obtain
\begin{equation}\label{eqn:short-linear-system}
\begin{aligned}
    &\sum_{i=1}^q c_i\Psi_i(T)=\sum_{i=1}^q c_i(J^*\Psi_i)(T)=A_TD_-,\\
    &\sum_{i=1}^q c_i\big(\Psi_i'(T)+(J^*\Psi_i)'(T)\big)=B_TD_-.
\end{aligned}
\end{equation}
For each fixed $T$, this is a homogeneous linear system in the $q+5$ unknowns 
    $$c_1,\ldots,c_q,d_0,d_1,d_2,d_3,d_{03},$$ 
where the last five are the independent entries of $D_-\in\mathcal D$. Since the coefficients of the ODE are real analytic for $s>0$, the values and first derivatives of the basis elements at $s=T$ depend real analytically on $T$. By \eqref{eqn:short-parameters}, so does the angle $\vartheta$ determining the change of frame. Hence by Lemma \ref{lem:short-match}, the coefficient matrix of \eqref{eqn:short-linear-system} depends real analytically on $T$ up to $T_*$.

At $T=T_*$, by Lemma \ref{lem:short-match}, the equations \eqref{eqn:short-end-conditions} reduce to
    $$h_L(T_*)=h_R(T_*)=D_-,\qquad h'_L(T_*)+h'_R(T_*)=-\alpha(T_*)\langle S,D_-\rangle S.$$
Thus we recover the matching condition \eqref{eqn:matching}. The trace argument and the integral identities \eqref{eqn:DtoN non-negative} and \eqref{eqn:sum of square} in the proof of Proposition \ref{prop:analytic-ends} apply equally well when $(D_-)_{t\tau}\ne0$. Hence $h'_L=h'_R=0$ and $D_-$ annihilates $\partial_t$ and both meridian directions $e_L,e_R$. Since $e_L,e_R$ span the $z$-plane and $\tr_{g_0}D_-=0$, we obtain $D_-=0$ and consequently $h_L=h_R=0$.

Since $\Psi_1,\ldots,\Psi_q$ are linearly independent, $h_L=0$ implies $c_1=\cdots=c_q=0$. Together with $D_-=0$, this shows that \eqref{eqn:short-linear-system} admits only the trivial solution at $T=T_*$. Hence its coefficient matrix has rank $q+5$ at $T=T_*$. Thus some maximal minor is nonzero at $T_*$ and, by real analyticity, has only isolated zeros in $(0,T_*)$. For $T$ outside this discrete set, \eqref{eqn:short-linear-system} admits only the trivial solution, so
    $$h_L=h_R=0,\qquad D_-=D_+=0.$$
By Proposition \ref{prop:analytic-kerr} with zero constant term, $k$ is a multiple of $\nabla^2_{g_*}t$. Since $J^*t=-t$ and $J^*k=k$, we obtain $k=0$. It remains to prove Lemma \ref{lem:short-match} and to rule out concentration in the intermediate regions.

\begin{proof}[Proof of Lemma \ref{lem:short-match}]
We first show that the $(\phi,y)$-averages of the components of $h_n$ in a $g_{\rm rad}$-orthonormal frame specified in \textbf{Step 1} converge along a subsequence to a solution of a second-order linear ODE with endpoint values $D_-$ and $D_+$. We then apply the flux argument of Proposition \ref{prop:analytic-match} separately on the two sides of the Kasner region $\mathcal A$. The flux from Kerr determines the initial derivative in terms of $D_-$. Solving the ODE then gives $D_+$ and the derivative at the outer endpoint, from which we determine $h'_L(T)+h'_R(T)$ by computing the flux from the two ends.

\secmark{Step 1. Average on the Kasner annulus}
Recall that $t+ix=re^{i\phi}$, $\sigma=\log(2\pi r/\eps)$ and, by \eqref{eqn:short-kasner-delta} and \eqref{eqn:short-kasner-solution},
    $$p=e^{u+v}=1+\delta\sigma,\qquad \delta=k_2+k_3=\frac{k_2^2}{k_1+k_2}.$$
For a function $\psi$ of $r$ alone, \eqref{eqn:short-kasner-metric} gives
    $$(pre^f)^2\Delta_{g_{\rm rad}}\psi=(p\partial_\sigma)^2\psi.$$
To simplify the radial part of the Laplacian, we introduce a new coordinate $\widetilde\sigma$ by
\begin{equation}\label{eqn:short-radial-coordinate}
    \widetilde\sigma=\frac{\eps}{\delta}\log p,\qquad \widetilde\sigma_\pm=\widetilde\sigma(r_\pm),\qquad pr\partial_r=p\partial_\sigma=\eps\partial_{\widetilde\sigma}.
\end{equation}
Since $\delta=O(\eps^2)$ and $|\sigma|\le C\eps^{-1}$ on $\mathcal A$, we have $\widetilde\sigma=\eps\sigma+O(\eps)$ uniformly on $\mathcal A$. Thus \eqref{eqn:Kasner region} and \eqref{eqn:short-periods} give $\widetilde\sigma_-\to-\Lambda$ and $\widetilde\sigma_+\to0$. On the double cover $\Omega_{r_+}\times S^1_\tau$ of $\mathcal A$, denote by $h_n^o$ and $F_n^o$ the matrices of the lifts of $h_n$ and $F_n$ in the $g_{\rm rad}$-orthonormal frame
\begin{equation}\label{eqn:short-kasner-frame}
    (e_t^o,e_x^o,e_y^o,e_\tau^o)=(e^{-f}\partial_t,e^{-f}\partial_x,e^{-u}\partial_y,e^{-v}\partial_\tau).
\end{equation}
By $\tau$-invariance, these matrices depend only on $(\widetilde\sigma,\phi,y)$. Denote by $\Pi$ the average over $(\phi,y)$ at fixed $\widetilde\sigma$. We set
\begin{equation}\label{eqn:short-torus-average}
    \bar h_n(\widetilde\sigma)=(\Pi h_n^o)(\widetilde\sigma)=\frac1{2\pi\eta}\int_0^{2\pi}\int_0^\eta h_n^o(\widetilde\sigma,\phi,y)dy d\phi.
\end{equation}
By invariance under \eqref{eqn:short-neck-involution} and $J$, we have $\bar h_n(\widetilde\sigma)\in\mathcal D$. Since $\widetilde\sigma_-\to-\Lambda$ and $\widetilde\sigma_+\to0$, we identify $[\widetilde\sigma_-,\widetilde\sigma_+]$ with $[-\Lambda,0]$ by an affine map sending $\widetilde\sigma_-$ to $-\Lambda$ and $\widetilde\sigma_+$ to $0$. We will show that a subsequence of $\bar h_n$ converges in $C^1([-\Lambda,0])$ to a solution $\bar h$ of a second-order linear ODE satisfying $\bar h(-\Lambda)=D_-$ and $\bar h(0)=D_+$.

Let $\nabla$ denote the Levi-Civita connection of $g_{\rm rad}$. In the frame \eqref{eqn:short-kasner-frame}, the equation $L_{g_{\rm rad}}h_n=F_n$ reads
\begin{equation}\label{eqn:Kasner under frame equation}
    (\nabla^*\nabla h_n)^o-2(\mathring R_{g_{\rm rad}}h_n)^o=F_n^o.
\end{equation}
To compute $(\nabla^*\nabla h_n)^o$, we set
    $$e_r^o=\cos\phi e_t^o+\sin\phi e_x^o,\qquad e_\phi^o=-\sin\phi e_t^o+\cos\phi e_x^o.$$
For $(i,j)=(t,x),(r,y),(r,\tau)$, let $A_{ij}$ be the skew-symmetric endomorphism sending $e_i^o$ to $e_j^o$, $e_j^o$ to $-e_i^o$ and vanishing on their orthogonal complement. Define $C_{ij}$ on symmetric matrices by $C_{ij}H=[A_{ij},H]$. By \eqref{eqn:short-kasner-metric} and \eqref{eqn:short-kasner-solution}, the Levi-Civita connection $\nabla$ of $g_{\rm rad}$ satisfies
    $$\begin{aligned}
    (\nabla_{e_r^o}h_n)^o&=e_r^o(h_n^o),&
    (\nabla_{e_\phi^o}h_n)^o&=e_\phi^o(h_n^o)+\frac{k_1-p}{pre^f}C_{tx}h_n^o,\\
    (\nabla_{e_y^o}h_n)^o&=e_y^o(h_n^o)+\frac{k_2}{pre^f}C_{ry}h_n^o,&
    (\nabla_{e_\tau^o}h_n)^o&=\frac{k_3}{pre^f}C_{r\tau}h_n^o,
    \end{aligned}$$
where we used $\partial_\tau h_n^o=0$. Differentiating once more, multiplying \eqref{eqn:Kasner under frame equation} by $-(pre^f)^2$ and using \eqref{eqn:short-radial-coordinate}, we obtain
\begin{equation}\label{eqn:short-annulus}
\begin{aligned}
    &\eps^2\partial_{\widetilde\sigma}^2h_n^o+p^2\partial_\phi^2h_n^o+2p(k_1-p)C_{tx}\partial_\phi h_n^o+Wh_n^o\\
    &\qquad+\partial_y\Big((pre^{f-u})^2\partial_y h_n^o+2k_2pre^{f-u}C_{ry}h_n^o\Big)=-(pre^f)^2F_n^o,
\end{aligned}
\end{equation}
where
    $$W=(k_1-p)^2C_{tx}^2+k_2^2C_{ry}^2+k_3^2C_{r\tau}^2+2(pre^f)^2\mathring R_{g_{\rm rad}}.$$
By periodicity in $\phi$ and $y$, applying $\Pi$ to \eqref{eqn:short-annulus} gives
\begin{equation}\label{eqn:short-averaged-equation}
    \eps^2\partial_{\widetilde\sigma}^2\bar h_n+\Pi(Wh_n^o)=-(pre^f)^2\Pi F_n^o.
\end{equation}
Since $\rho=r$, $w=\eps$ and $\eta\le r$ on $\mathcal A$, by \eqref{eqn:short-norm-X} and the first term in \eqref{eqn:short-norm-Y} we have uniformly on $\mathcal A$
    $$|h_n^o-\bar h_n|+|\partial_\phi h_n^o|+\eps|\partial_{\widetilde\sigma}h_n^o|\le C\eps,\qquad (pre^f)^2|F_n^o|=o(\eps).$$

To derive the limiting ODE, we will divide \eqref{eqn:short-averaged-equation} by $\eps^2$ then pass to limit. Since the pointwise estimate $(pre^f)^2|F_n^o|=o(\eps)$ is insufficient to pass to the limit, we first integrate in $\widetilde\sigma$. Using $d\widetilde\sigma=\eps dr/(pr)$ and $dV_0=rdr d\phi dy$, we obtain
    $$\int_{\widetilde\sigma_-}^{\widetilde\sigma(d)}(pre^f)^2\Pi F_n^o d\widetilde\sigma=\frac{\eps}{2\pi\eta}\int_{\Omega_d}pe^{2f}F_n^o dV_0.$$
Recall that $\widetilde F_n$ denotes the matrix of $F_n$ in the coordinates $(t,x,y,\tau)$. By \eqref{eqn:short-kasner-frame}, each entry of $F_n^o$ is the corresponding entry of $\widetilde F_n$ multiplied by two factors from $\{e^{-f},e^{-u},e^{-v}\}$. Since
    $$\partial_{\widetilde\sigma}(f,u,v)=\eps^{-1}(k_1-p,k_2,k_3)=O(1),$$
these factors and $pe^{2f}$ are uniformly bounded in $C^1$ on $[\widetilde\sigma_-,\widetilde\sigma_+]$. Integrating by parts in $\widetilde\sigma$ in each entry and using the last term in \eqref{eqn:short-norm-Y}, we obtain
\begin{equation}\label{eqn:short-averaged-source}
    \sup_{r_-\le d\le r_+}\biggl|\int_{\widetilde\sigma_-}^{\widetilde\sigma(d)}(pre^f)^2\Pi F_n^o d\widetilde\sigma\biggr|
    \le\frac{C\eps}{\eta}\sup_{r_-\le d\le r_+}\biggl|\int_{\Omega_d}\widetilde F_n dV_0\biggr|=o(\eps^2).
\end{equation}
We next compute $\Pi(Wh_n^o)$ to second order in $\eps$. By \eqref{eqn:short-kasner-delta}, \eqref{eqn:short-kasner-parameters} and $p=e^{\delta\widetilde\sigma/\eps}$, we can write
\begin{equation}\label{eqn:short-W-expansion}
    W=\eps W_1+\eps^2W_2+O(\eps^3),
\end{equation}
where $W_1,W_2$ depend real analytically on $(\widetilde\sigma,T)$ up to $T=T_*$. Since $k_1-p,k_2,k_3=O(\eps)$, the only contribution to $W_1$ comes from $2(pre^f)^2\mathring R_{g_{\rm rad}}$. Denote by $K_{ij}$ the sectional curvature of the plane spanned by $e_i^o,e_j^o$, where $i,j\in\{r,\phi,y,\tau\}$. The curvature operator is diagonal in the basis of two-vectors induced by $(e_r^o,e_\phi^o,e_y^o,e_\tau^o)$. Since the hypersurfaces of constant $r$ are flat with principal curvatures $k_1/(pre^f),k_2/(pre^f),k_3/(pre^f)$, the Gauss equation and the Ricci-flatness of $g_{\rm rad}$ give
    $$\begin{aligned}
    (pre^f)^2K_{r\phi}&=(pre^f)^2K_{y\tau}=-k_2k_3=O(\eps^2),\\
    (pre^f)^2K_{ry}&=(pre^f)^2K_{\phi\tau}=-k_1k_3=-\frac{\alpha\eps}{2\pi}+O(\eps^2),\\
    (pre^f)^2K_{r\tau}&=(pre^f)^2K_{\phi y}=-k_1k_2=\frac{\alpha\eps}{2\pi}+O(\eps^2).
    \end{aligned}$$
Thus $W_1$ is independent of $\widetilde\sigma$ and depends linearly on $e_r^o\otimes e_r^o-e_\phi^o\otimes e_\phi^o$. In the frame \eqref{eqn:short-kasner-frame}, we have
    $$e_r^o\otimes e_r^o-e_\phi^o\otimes e_\phi^o
    =\cos(2\phi)(e_t^o\otimes e_t^o-e_x^o\otimes e_x^o)
    +\sin(2\phi)(e_t^o\otimes e_x^o+e_x^o\otimes e_t^o).$$
Consequently, each entry of the matrix representing $W_1$ is a linear combination of $\cos(2\phi)$ and $\sin(2\phi)$ with coefficients independent of $\phi$. In particular,
\begin{equation}\label{eqn:short-W1}
    \Pi W_1=0,\qquad \partial_\phi^2W_1=-4W_1.
\end{equation}
Since $h_n^o-\bar h_n=O(\eps)$, by \eqref{eqn:short-W-expansion} and \eqref{eqn:short-W1} we have
    $$\Pi(Wh_n^o)=\eps\Pi\big(W_1(h_n^o-\bar h_n)\big)+\eps^2(\Pi W_2)\bar h_n+O(\eps^3).$$
We will only need the real analytic dependence of $\Pi W_2$ on $(\widetilde\sigma,T)$. It remains to determine the contribution of the first term after division by $\eps^2$.
To do this, we need to determine the contribution of $\eps^{-1}\Pi(W_1h_n^o)$, for which we only have a uniform bound. By \eqref{eqn:short-W1}, integrating twice by parts in $\phi$ gives
    $$\Pi(W_1\partial_\phi^2h_n^o)=-4\Pi(W_1h_n^o).$$
We therefore multiply \eqref{eqn:short-annulus} by $\frac{\eps}{4}W_1$, apply $\Pi$ and add the resulting equation to \eqref{eqn:short-averaged-equation}. Since $p=1+O(\eps)$, the angular derivative term cancels $\eps\Pi(W_1h_n^o)$ up to $O(\eps^3)$. Using \eqref{eqn:short-W-expansion} and dividing by $\eps^2$, we obtain
    $$\partial_{\widetilde\sigma}^2\left(\bar h_n+\frac{\eps}{4}\Pi(W_1h_n^o)\right)
    +\left[\Pi\left(W_2+\frac14W_1^2\right)\right]\bar h_n
    =-\frac{(pre^f)^2}{\eps^2}\Pi F_n^o+o(1).$$
The uniform bound on $\partial_{\widetilde\sigma}h_n^o$ implies that $\frac{\eps}{4}\Pi(W_1h_n^o)\to0$ in $C^1$. Integrating once in $\widetilde\sigma$ and using \eqref{eqn:short-averaged-source}, we obtain, after passing to a subsequence, $\bar h_n\to\bar h$ in $C^1([-\Lambda,0])$, where
\begin{equation}\label{eqn:short-transfer}
    \partial_{\widetilde\sigma}^2\bar h+\left[\Pi\left(W_2+\frac14W_1^2\right)\right]\bar h=0.
\end{equation}
We write the endpoint data for \eqref{eqn:short-transfer} as
\begin{equation}\label{eqn:short-endpoint-data}
\begin{aligned}
    D_-&=\bar h(-\Lambda),\qquad &V_-&=\partial_{\widetilde\sigma}\bar h(-\Lambda),\\
    D_+&=\bar h(0),\qquad &V_+&=\partial_{\widetilde\sigma}\bar h(0),
\end{aligned}
\end{equation}
where the identities for $D_\pm$ follow from \eqref{eqn:short-collars}. Since the coefficients of \eqref{eqn:short-transfer} and $\Lambda$ depend real analytically on $T$, so does the linear map $(D_-,V_-)\mapsto(D_+,V_+)$. At $T=T_*$ this map is the identity since $\Lambda=0$.

\secmark{Step 2. The boundary fluxes}
To determine $V_-$ from $D_-$, we compare the flux at $r=r_-$ with the flux from Kerr. To determine $h'_L(T)+h'_R(T)$ from $(D_+,V_+)$, we compare the flux at $r=r_+$ with the sum of the fluxes from the two ends. Fix $R_1\ge R_0$ and $0<d<t_1$. We integrate $L_{\bar g_n}h_n=F_n$ over the two subregions of $\Omega$
    $$\{\hat r\ge R_1\ell,\ r\le r_-\},\qquad
    \{r\ge r_+,\ |t|\le d\}.$$
On the first region we use $(\hat t,\hat x,\hat y)$ and divide by $\eps\hat\eta$, and on the second we use $(t,x,y)$ and divide by $\eps\eta$.

To compare the boundary fluxes, we write each component of $L_{\bar g_n}h_n=F_n$ in divergence form up to a quadratic error. With the notation of \eqref{eqn:short-collars}, set $b=\bar g_n-g_{\rm flat}$. As in \textbf{Step 1} of the proof of Proposition \ref{prop:analytic-match}, denote by $h_n^o,F_n^o$ the matrices of $h_n,F_n$ in the orthonormal frame obtained by applying $\bar g_n^{-1/2}$ to the coordinate frame on each side. Since $D_n^0$ may have a nonzero $t\tau$ entry, we expand all components of the equation around $(g_{\rm flat},D_n^0)$. Writing $(\Omega_a)_{ij}=\frac12(\partial_jb_{ai}-\partial_i b_{aj})$, we obtain
\begin{equation}\label{eqn:equation step 2}
    F_n^o=-\Delta_0h_n^o-[\partial_a\Omega_a,D_n^0]-2\mathring R'_0(b)D_n^0
    +O\big(\rho^{-2}(|b|_{2,\beta}+|H_n-D_n^0|_{2,\beta})^2\big),
\end{equation}
where $\mathring R'_0$ denotes the linearization of the curvature action at $g_{\rm flat}$. Since $D_n^0$ is constant, each component of the first three terms is a linear combination of second derivatives of $h_n^o$ and $b$ with constant coefficients and hence can be written in divergence form. We normalize all volume and boundary integrals by dividing by $\eps\hat\eta$ on the first region and by $\eps\eta$ on the second. By \eqref{eqn:short-norm-Y} and \eqref{eqn:short-collars}, the normalized integrals of $|F_n^o|$ and the absolute value of the quadratic error over any subregion are bounded by
    $$C\big(\|F_n\|_Y+R_1^{-1}+d+\eps H_\eps^3\big).$$
The last term comes from integrating $O(\eps^2H_\eps^2r^{-2})$ over $\eta\le r\le r_-$ and $r_+\le r\le\eps/4$, both of logarithmic length $O(H_\eps)$. By the divergence theorem, the sum of the normalized outward fluxes over the boundary components of each region tends to zero as $n\to\infty$ followed by $R_1\to\infty$ and $d\to0$.

We now compute the boundary contributions of the three divergence terms in \eqref{eqn:equation step 2} on the tori $r=r_\pm$. Let $\nu=e_r=(\cos\phi,\sin\phi,0,0)$ be the flat unit normal pointing toward increasing $r$. By \eqref{eqn:short-kasner-metric}, $b$ is radial and diagonal with equal first two entries. Thus, setting $A=\partial_\nu b$, we have $\partial_a b=\nu_a A$ and $A\nu=A_{tt}\nu$. The Laplacian contributes $-\partial_\nu h_n^o$, while the commutator contributes nothing since $\sum_a\nu_a(\Omega_a)_{ij}=\frac12(\nu_j(A\nu)_i-\nu_i(A\nu)_j)=0$. For the curvature term, recall that for any constant symmetric matrix $D$,
    $$-2(\mathring R'_0(b)D)_{ij}
    =\sum_{k,l}D_{kl}\big(\partial_k\partial_l b_{ij}+\partial_i\partial_j b_{kl}
    -\partial_i\partial_k b_{jl}-\partial_j\partial_k b_{il}\big).$$
By the divergence theorem, each term $\partial_a\partial_c b_{ij}$ contributes $\nu_a\partial_c b_{ij}=\nu_a\nu_c A_{ij}$ to the boundary integrand. Thus the total normal flux is $-\partial_\nu h_n^o+\mathcal C_A(D_n^0;\nu)$, where
\begin{equation}\label{eqn:short-curvature-flux}
    \mathcal C_A(D;\nu)=D(\nu,\nu)A+\langle A,D\rangle\nu\otimes\nu-\nu\otimes AD\nu-AD\nu\otimes\nu.
\end{equation}

We now express the limiting fluxes in terms of the endpoint data \eqref{eqn:short-endpoint-data}. The normal $e_r$ points out of the first region at $r_-$ and into the second at $r_+$. By \eqref{eqn:short-radial-coordinate} and \eqref{eqn:short-torus-average}, the normalized flux is
    $$\frac{2\pi}{\eps}\Pi\big(-r\partial_r h_n^o+\mathcal C_{r\partial_r b}(D_n^0;e_r)\big)
    =-\frac{2\pi}{p}\partial_{\widetilde\sigma}\bar h_n+\frac{2\pi}{\eps}\Pi\mathcal C_{r\partial_r b}(D_n^0;e_r).$$
By \eqref{eqn:in and rad} and \eqref{eqn:rad and out}, $-(\pi/\eps)r\partial_r b$ tends to $\alpha Q$ at $r_-$ and $M$ at $r_+$, where we recall that $M$ is given by \eqref{eqn:M}. Since $p\to1$, \textbf{Step 1} gives the limiting fluxes $\mathcal B_{\alpha Q}(D_-,V_-)$ and $\mathcal B_M(D_+,V_+)$, respectively, where
\begin{equation}\label{eqn:short-kasner-flux}
    \mathcal B_A(D,V)=-2\pi V-2\Pi\mathcal C_A(D;e_r).
\end{equation}

\secmark{Step 3. The flux from Kerr}
We compute the flux through $\hat r=R_1\ell$ toward increasing $\hat r$. In the unscaled Kerr coordinates $(t,x,y,\tau)$, write $\nu=(t,x,y)/R\in\R^3\subset\R^4$ and denote by $k^o$ the matrix of $k$ in the frame $(g_*^{-1/2}\partial_a)_{a=0}^3$. Under $\hat r=\ell R$ the flux integral scales by $\ell$, with $\ell/(\eps\hat\eta)=\alpha/(4\pi)$ by \eqref{eqn:short-Kerr-scale}. Since $g_*-g_0=2Q/R+O_\infty(R^{-2})$ and $Q\nu=\nu$, \eqref{eqn:short-curvature-flux} and $\ell^{-2}h_n\to k$ give the limiting normalized flux
\begin{equation}\label{eqn:short-Kerr-integral}
    \mathcal K(D_-)=\frac{\alpha}{4\pi}\lim_{R\to\infty}\int_{S^2}\big(-R^2\partial_R k^o-2\mathcal C_Q(D_-;\nu)\big)dS.
\end{equation}

To evaluate \eqref{eqn:short-Kerr-integral}, we need the $R^{-1}$ term of $k^o$. By $\tau$-invariance the flat Laplacian reduces to $\Delta_{\R^3}=\partial_t^2+\partial_x^2+\partial_y^2$. For $b=2Q/R$, $R^2\Omega_a=\nu\otimes Q\partial_a-Q\partial_a\otimes\nu$, so $\sum_a\partial_a\Omega_a=0$. Using $2\partial_i\partial_j(R^{-1})=-\Delta_{\R^3}(\nu_i\nu_j/R)$ in the curvature term of \eqref{eqn:equation step 2}, we deduce from $L_{g_*}k=0$ that
    $$\Delta_{\R^3}\left(k^o-D_-+\frac{\mathcal C_Q(D_-;\nu)}{R}\right)=O_\infty(R^{-4}).$$
Since the matrix in parentheses is $O_\infty(R^{-1})$, the expansion on $\R^3$ used in \textbf{Step 2} of the proof of Proposition \ref{prop:analytic-kerr} gives, for a constant symmetric matrix $A_0$,
\begin{equation}\label{eqn:short-Kerr-expansion}
    k^o=D_-+\frac{A_0-\mathcal C_Q(D_-;\nu)}{R}+O_\infty(R^{-7/4}).
\end{equation}

To determine $A_0$, we use the trace and divergence equations. For $D_-$ as in \eqref{eqn:mathcal D}, set $D_s=\diag(d_0,d_1,d_2)$, $v_0=d_{03}e_t$ and $c=\langle Q,D_-\rangle$. The maximum principle argument in the same proof gives $\tr_{g_*}k=\tr D_-$ and $\operatorname{div}_{g_*}k=0$. Substituting \eqref{eqn:short-Kerr-expansion} yields $\tr A_0=c$ and
    $$A_0\nu=R^2\left(\sum_{a=0}^3[\Omega_a,D_-]_{a\cdot}-\operatorname{div}_{g_0}\frac{\mathcal C_Q(D_-;\nu)}{R}\right)
    =(\tr D_s)\nu-2D_s\nu-(v_0\cdot\nu)e_\tau.$$
This fixes the first three columns of $A_0$. Symmetry and the trace fix the last. Thus, in $\R^3\oplus\R e_\tau$,
    $$D_-=\begin{pmatrix}D_s&v_0\\v_0^t&d_3\end{pmatrix},\qquad
    A_0=\begin{pmatrix}(\tr D_s)\Id-2D_s&-v_0\\-v_0^t&-d_3\end{pmatrix}.$$

Substituting \eqref{eqn:short-Kerr-expansion} into \eqref{eqn:short-Kerr-integral} and using $\int_{S^2}\nu_i\nu_j dS=\frac{4\pi}{3}\delta_{ij}$ for $0\le i,j\le2$, we obtain
\begin{equation}\label{eqn:short-Kerr-flux}
    \mathcal K(D_-)=\frac{\alpha}{4\pi}\int_{S^2}\big(A_0-3\mathcal C_Q(D_-;\nu)\big)dS
    =-\alpha cQ-2\alpha(v_0\otimes e_\tau+e_\tau\otimes v_0).
\end{equation}

\secmark{Step 4. Matching the fluxes}
At $t=\pm d$, the outward normal $\nu=\pm e_t$ satisfies $-\partial_\nu=(1-\gamma d/2)\partial_s$ and $\partial_\nu b=-M\pm N+O(d)$ by \eqref{eqn:short-identification} and \eqref{eqn:short-end-matching}. The orthonormal frame of \textbf{Step 2} is parallel along $\partial_s$. Since $\mathcal C_A(D;\nu)$ is linear in $A$ and even in $\nu$, the $N$-terms cancel. Letting $n\to\infty$ and then $R_1\to\infty$ and $d\to0$, we match the fluxes on each side of $\mathcal A$ and obtain
\begin{equation}\label{eqn:short-match}
\begin{aligned}
    \mathcal B_{\alpha Q}(D_-,V_-)&=\mathcal K(D_-),\\
    h'_L(T)+h'_R(T)&=\mathcal B_M(D_+,V_+)+2\mathcal C_M(D_+;e_t).
\end{aligned}
\end{equation}

By \eqref{eqn:short-kasner-flux}, the coefficient of $V_-$ in \eqref{eqn:short-match} is $-2\pi\Id$, so each $D_-\in\mathcal D$ determines $V_-$. Solving \eqref{eqn:short-transfer} with initial data $(D_-,V_-)$ gives $(D_+,V_+)$. We set
    $$A_TD_-=D_+,\qquad B_TD_-=\mathcal B_M(D_+,V_+)+2\mathcal C_M(D_+;e_t).$$
The symmetries \eqref{eqn:short-neck-involution} and $J$ ensure that both maps preserve $\mathcal D$. By \textbf{Step 1} and \eqref{eqn:short-parameters}, these linear maps depend real analytically on $T$ up to $T_*$.

At $T=T_*$, $M=\alpha Q$ and $\Lambda=0$, so $(D_+,V_+)=(D_-,V_-)$ and $A_{T_*}=\Id$. For $D\in\mathcal D$, $QDe_t=d_0e_t-d_{03}e_\tau$. Hence the $d_{03}$-terms cancel when we substitute \eqref{eqn:short-curvature-flux} and \eqref{eqn:short-Kerr-flux} into \eqref{eqn:short-match}, giving
\begin{equation*}
    B_{T_*}D=\mathcal K(D)+2\alpha\mathcal C_Q(D;e_t)
    =\alpha(2d_0-\langle Q,D\rangle)(Q-2dt^2)=-\alpha\langle S,D\rangle S.\qedhere
\end{equation*}
\end{proof}

\secmark{Conclusion of the proof of Proposition \ref{prop:short-linear}}
For $T$ outside the discrete exceptional set, we have $k=h_L=h_R=0$ and $D_-=D_+=0$. Hence $V_-=0$ by \eqref{eqn:short-match}, so $\bar h\equiv0$. By \textbf{Step 1} of the proof of Lemma \ref{lem:short-match}, we know $\bar h_n\to0$ in $C^1$ and $h_n^o-\bar h_n=O(\eps)$ on $\mathcal A$. Together with \eqref{eqn:short-collars} and the local convergence on Kerr and the ends, this implies that $\sup_{M_n}|h_n|_{\bar g}\to0$.

We claim that $\sup_{\mathcal I}(\rho/w)|\partial h_n|\to0$. If this fails, we can pass to a subsequence and choose $p_n\in\mathcal I$ and a component $u_n$ of $\widetilde h_n$ with $\rho_n|\partial u_n(p_n)|/w_n\ge c>0$, where $\rho_n=\rho(p_n)$ and $w_n=w(p_n)$. Then $\ell\ll\rho_n\ll1$. As in the proof of Proposition \ref{prop:analytic-scales}, we rescale distances by $\rho_n^{-1}$ on local covers. Then a subsequence of $(u_n-u_n(p_n))/w_n$ converges in $C^2_{\rm loc}$ to a nonconstant harmonic function on one of the domains
    $$\R^3\setminus\{0\},\quad (\R^2\times\mathbb S^1)\setminus\{0\},\quad \R^2\setminus\{0\},\quad (\R\times\mathbb S^1)\setminus\{0\},\quad \R_+,$$
according to the limiting behavior of $\rho_n/\eta$ and $\rho_n/\eps$. We use $(\hat t,\hat x,\hat y)$ as coordinates  in the first two cases. 

To exclude fundamental solutions and linear terms in $t$, we show that for $d=d_n$,
\begin{equation}\label{eqn:short-vanishing-flux}
\begin{aligned}
    \frac1{\eps\hat\eta}\int_{\hat r=d}\partial_{\hat r}\widehat h_n d\hat A_0&\to0 &&(\ell\ll d\le\hat\eta/4),\\
    \frac1{\eps\eta}\int_{r=d}\partial_r\widetilde h_n dA_0&\to0 &&(\eta\le d\le\eps/4),\\
    \frac1{\eps\eta}\int_{t=\pm d}\partial_t\widetilde h_n dA_0&\to0 &&(\eps\le d\ll1),
\end{aligned}
\end{equation}
where we use the flat area elements in the respective coordinates on $\Omega$ and treat the two signs separately. On $\mathcal A$, since $\bar h_n\to0$ in $C^1$, \eqref{eqn:short-radial-coordinate} and \eqref{eqn:short-kasner-frame} give
    $$\frac1{\eps\eta}\int_{r=d}\partial_r\widetilde h_n dA_0
    =\left.\frac{2\pi}{p}\partial_{\widetilde\sigma}\big(g_{\rm rad}^{1/2}\bar h_n g_{\rm rad}^{1/2}\big)\right|_{r=d}\to0.$$

Outside $\mathcal A$, we compare fluxes as in \textbf{Step 2} of the proof of Lemma \ref{lem:short-match}, using $\hat r=R_1\ell$ for $r<r_-$ and $t=\pm t_0$ for $r>r_+$. The fluxes at fixed $R_1,t_0$ tend to zero since $k=h_L=h_R=0$ and $D_\pm=0$. By \eqref{eqn:short-collars} and the fact $D_{\pm,n}\to0$, the terms involving $D_n^0$ and the error in replacing $\partial h_n^o$ by $\partial H_n$ are $o(w/\rho)$ on the moving surfaces. Since their areas are $O(\eps\eta\rho/w)$, the estimates in \textbf{Step 2} now give  \eqref{eqn:short-vanishing-flux} by letting $n\to\infty$ and then $R_1\to\infty$ and $t_0\to0$. For $\eta\le r<r_-$ we use \eqref{eqn:short-rescaled-coordinates} to return to $(t,x,y,\tau)$.

At distance $d$ from a puncture in dimension $j=2,3$, we know the limit function  has gradient bounded by $O(d^{1-j})$. After rescaling, \eqref{eqn:short-vanishing-flux} implies the flux through each sufficiently small sphere is zero, so the puncture is removable. It follows that the limit function is affine. Now  by the decay at infinity and \eqref{eqn:short-vanishing-flux} we see the function must be a constant hence is zero. This contradicts the choice of $p_n$.

The interior Schauder estimates applied to $\widetilde h_n-\widetilde h_n(q)$ at scale $\rho(q)$ for $q\in\mathcal I$ and to $h_n$ on the fixed regions now imply that $\|h_n\|_X\to0$, contradicting our assumption that $\|h_n\|_X=1$.

\section{Discussion}
\label{subsec:discussion}

We conclude this paper by outlining some further directions for interested readers to explore.

\subsection{Geometric properties}
For both gluing constructions, we expect that for $n$  large there is a unique embedded minimal two-sphere $\mathcal S_n$ in $(\mathbb S^4,g_n)$ with area at most $\Vol_{g_n}(\mathbb S^4)$.
We expect $\mathcal S_n$ to be strictly stable and to converge smoothly with multiplicity one to the Kerr bolt after rescaling by $\ell^{-2}$.
Denoting by $N_n=|\det(c_L,c_R)|$ the intersection number of the two meridians, we would then have
$$\pi_1(\mathbb S^4\setminus\mathcal S_n)\simeq (\Z/N_n\Z)\rtimes_{-1}\Z,$$
where the generator of $\Z$ acts by inversion.
In particular, the integer $N_n$ could be recovered from the metric $g_n$.
Here $N_n=n^2+1$ in the first construction and $N_n=n(2m+n)$ in the second construction.

By \cite{BO}, the Kerr metric $g_*$ is linearly unstable. Using a compactly supported destabilizing tensor from the Kerr bubble, one can see that $g_n$ is also linearly unstable for sufficiently large $n$.

\subsection{More Kerrs}
We expect that by gluing in more copies of the Kerr space, as in the construction in \cite[Section~10]{HSVZ}, for each $k\geq 1$, it is possible to construct sequences of positive Einstein metrics on other manifolds, such as  $\sharp_k(\mathbb S^2\times\mathbb S^2)$ and $k \mathbb{CP}^2\mathbin{\sharp}k \overline{\mathbb{CP}}^{ 2}$, which collapse to an interval. These metrics would be different from the toric Einstein metrics constructed in \cite{LSb, Ozuch, BL, ChuStern}

\subsection{Irrational Kerr}
We expect that Kerr metrics of type $\AF_\beta$ with $\beta\notin\mathbb Q$ can also arise as bubbles of compact Einstein four-manifolds. For example, using a suitable quotient of the Kottler metric, it is possible that positive Einstein metrics on $\mathbb S^2\times\mathbb S^2$  can collapse to an interval, with an irrational Kerr bubble at one endpoint and a periodic Myers--Korotkin--Nicolai bubble as in \cite[Theorem 7.5]{Ozuch} at the other.

\subsection{Beyond Kerr}

Theorem \ref{thm:main} gives an affirmative answer to the Type II case of \cite[Question 27]{LSsurvey}. It gives the first example of a Type II gravitational instanton bubbling off from singularity formation of Einstein metrics on a fixed compact four-manifold. More generally one can expect that the family of $\AFa$ gravitational instantons constructed in \cite{LiSun2025} may also arise from similar collapsing situation, which in particular includes Chen-Teo.

\subsection{Moduli spaces}
Due to the examples produced by Theorem \ref{thm:main} and the above discussion, it now becomes an interesting question to make a \emph{quantitative} study on the (compactified) moduli space of Einstein metrics on $\mathbb S^4$, or other spaces with small Euler number.  This is closely related to studying collapse of Einstein metrics, which has been extensively studied for hyperk\"ahler metrics on the K3 manifolds (see  \cite{SZ24}). 

For positive Einstein metrics on $\mathbb S^4$ collapsing to an interval, it is natural to ask which interval lengths and normalized limit measures can arise (compare the hyperk\"ahler case studied in \cite{HSZ}). 
    In particular, is $2T_*$ the maximal possible length, and is the normalized limit measure uniquely determined by the length of the interval?

For positive Einstein metrics on $\mathbb S^4$ collapsing to a point, it would be natural to study the Gromov-Hausdorff limits at the diameter scale. For example, one expects that variations of the gluing construction when $T<T_*$ could lead to two-dimensional limits in the diameter scale.

\subsection{Non-positive Einstein}
We expect that Kerr spaces can be used to produce compact negative Einstein four-manifolds with Kerr bubbles. More precisely, one can do surgery along short closed geodesics in closed hyperbolic four-manifolds by replacing tubular neighborhoods $S^1\times D^3$ with AdS Kerr. This can lead to more than one negative Einstein metrics on the same manifold. In particular, in view of \cite{BO}, this would give examples of linearly unstable negative Einstein four-manifolds.

It is also natural to explore whether related collapsing ideas can lead to the construction of compact Ricci-flat metrics with generic holonomy.

\bibliographystyle{amsalpha}
\bibliography{S4}

\end{document}